\documentclass[11pt]{article}
\usepackage[T1]{fontenc}
\usepackage{lmodern}
\usepackage[a4paper,margin=27mm]{geometry}
\usepackage{amsmath,amssymb,amsthm,mathtools}
\usepackage{enumitem,graphicx,placeins,xcolor}
\usepackage[colorlinks,allcolors=black,citecolor=blue]{hyperref}
\usepackage{xurl}
\hypersetup{pdftitle={Non-Convex Optimization in Singular Loss Landscapes: Selection of Minimizers and Simulated Annealing}}
\allowdisplaybreaks[2]
\setlist[enumerate]{topsep=4pt,itemsep=3pt}
\newtheorem{theorem}{Theorem}[section]
\newtheorem{proposition}[theorem]{Proposition}
\newtheorem{corollary}[theorem]{Corollary}
\newtheorem{lemma}[theorem]{Lemma}
\theoremstyle{remark}
\newtheorem*{remark}{Remark}

\newcommand{\R}{\mathbb R}
\newcommand{\Prob}{\mathbb P}
\newcommand{\Exp}{\mathbb E}
\newcommand{\dd}{\,\mathrm d}
\newcommand{\one}{\mathbf 1}
\newcommand{\cE}{\mathcal E}
\newcommand{\cF}{\mathcal F}
\DeclareMathOperator{\capacity}{cap}
\DeclareMathOperator{\dist}{dist}
\title{Non-Convex Optimization in Singular Loss Landscapes: Selection of Minimizers and Simulated Annealing}
\author{
Yingli Wang\thanks{School of Mathematical Sciences, Fudan University, Shanghai, People's Republic of China; \texttt{yingliwang@fudan.edu.cn}}
\and
Lingjiong Zhu\thanks{Department of Mathematics, Florida State University, Tallahassee, Florida, United States of America; \texttt{zhu@math.fsu.edu}}}
\date{\today}

\begin{document}
\maketitle

\begin{abstract}
We study non-convex optimization in singular loss landscapes. 
We determine which components of a singular set of global minimizers
are occupied by an overdamped Langevin diffusion under logarithmic
cooling. For finitely many separated components and sufficiently slow
cooling, we obtain an asymptotic equivalent for each occupation
probability. The selected components have the smallest local learning
coefficient and, among ties, the largest multiplicity. Components tied in both
exponents share the limiting mass in proportion to their leading
coefficients. We also give terminal loss
bounds for the overdamped Langevin diffusion and a split-step backward Euler scheme, and a
directional integral test for repeated crossings between two wells.
\end{abstract}

\section{Introduction}\label{sec:intro}

Many machine learning problems, such as
empirical risk minimizations in deep learning, can be expressed as the following non-convex optimization problem:
\begin{equation}\label{opt:problem}
\min_{x\in\mathbb{R}^{d}}U(x),
\end{equation}
where $U:\mathbb{R}^{d}\rightarrow\mathbb{R}$ is the objective function. 
There is a long list of algorithms that have been used to solve the optimization problem \eqref{opt:problem}. 
Among these, gradient descent, stochastic gradient and their variance-reduced or momentum-based variants 
are the popular methods that come with theoretical guarantees for finding a local minimizer or a stationary point for non-convex problems. 
While convergence to a local minimum can be satisfactory in some settings 
\cite{ge2017learning,du2017gradient}, 
algorithms that provide global convergence guarantees are also desirable and preferable in many other settings \cite{hazan2016graduated,simsekli-async-MCMC-18}.

We are interested in a nonnegative loss that can vanish on a singular set of parameters motivated by the singular learning theory. One example
is reduced-rank regression, in which two
weight matrices represent a regression coefficient through their product
\cite[p.~924]{AoyagiWatanabe2005}. Consider its scalar version with predictor
$abz$, true coefficient zero and $\Exp[z^2]=1$. The excess squared
prediction loss is $U(a,b)=\Exp[(abz)^2]=a^2b^2$. Its zero set is the
union of the two coordinate axes. Away from their intersection the loss
grows quadratically in the normal direction, while along $a=b$ it grows
as $a^4$ near the origin. This example illustrates the local geometry
that motivates our study \cite{Watanabe2009,Watanabe2013}.

When the zero set has several components, a small terminal loss can place
the process near their union. Which component does it occupy?
We study this question for the overdamped Langevin diffusion used to
anneal the objective in \eqref{opt:problem},
\begin{equation}\label{eq:sde}
 \mathrm dX_t=-\nabla U(X_t)\dd t+\sqrt{\frac{2}{\beta(t)}}\dd W_t
 \qquad\text{on }\R^d,
\end{equation}
where $W$ is a standard $d$-dimensional Brownian motion and $\beta(t)>0$
is the inverse temperature. We estimate the probability of finding $X_t$
in a prescribed neighborhood of each component of $U^{-1}(0)$.

\paragraph{Singular learning theory.}
In singular learning theory the set of optimal parameters can be an
analytic set with singularities \cite[Section~3]{Watanabe2013}.
For a nonnegative, nonzero analytic loss localized near a zero with
a smooth cutoff positive at that zero,
the real log canonical threshold and its multiplicity determine the
leading local mass exponents \cite[equations~(15)--(16)]{Watanabe2013}. Localized at
a point, the threshold is called the \emph{local learning coefficient}
\cite{Watanabe2009,LauEtAl2025}. These exponents also appear in the
Bayes free energy \cite[Theorem~2]{Watanabe2013} and have been computed
for models including reduced-rank regression \cite{AoyagiWatanabe2005}.
For our deterministic losses we work directly with the Gibbs integral
over a neighborhood $V_i$ of a component,
\[
 \int_{V_i}e^{-bU(x)}\dd x
 \sim c_i b^{-\lambda_i}(\log b)^{m_i-1},\qquad b\to\infty .
\]
At sufficiently slow cooling, Theorem~\ref{thm:selection} shows that
the ratios of these integrals give the occupation probabilities of the
annealing process to relative error $o(1)$, even for components whose
probabilities tend to zero. The integrals can also distinguish different
parts of one connected component. In Theorem~\ref{thm:planar-selection}
the factor $\log b$ singles out one point on a circle of minima.

\paragraph{AI safety.}
When the loss landscape has multiple wells, which well the process visits matters when two minimizers have different
predictions away from the training data. Distribution shift and learned
objectives that diverge from the training objective motivate this question
\cite{AmodeiEtAl2016,HubingerEtAl2019}. Two models can agree on
the training distribution and respond differently to a trigger absent from
that distribution. In controlled language-model experiments,
Hubinger et al.\ found that a deliberately introduced trigger-dependent
behavior could survive subsequent safety training \cite{Hubinger2024}.
Greenblatt et al.\ observed responses that depended on cues about whether
those responses would be used for training \cite{GreenblattEtAl2024}.

We study repeated visits in the polynomial sphere--point model of
Section~\ref{sub:example}, motivated by the persistence question in
\cite[Section~1]{WangZhu2026}. At temperature $h/\log t$, the loss
converges to zero in probability for every $d\ge2$
(Theorem~\ref{thm:objective}). For $d=2,3$, almost every path visits
both cores at arbitrarily large times. For every $d\ge4$, almost every
path eventually stays outside the point core and continues to visit
the sphere core at arbitrarily large times (Corollary~\ref{cor:modelclass}).
Indeed, for $d\ge4$ the exponents in \eqref{eq:indices} are
$p_A=(d-1)/2>1$ and $p_B=0$. The integral for departure from the
sphere is finite and the integral for departure from the point diverges.

To see the AI safety question in this model, suppose two wells have the same
training loss and a separate evaluation detects an undesirable behavior in
one of them. Evaluating a single late checkpoint asks for the probability
of occupying that well at time $t$. Continuing training from the other
well asks for the probability of ever returning to the first one. These
questions can have different answers even for one cooling schedule.
In the planar example of Theorem~\ref{thm:planar-selection}, the probability
of observing the point well tends to zero, yet almost every trajectory
revisits its core at arbitrarily large times.

\paragraph{Simulated annealing.}
Kirkpatrick, Gelatt and Vecchi introduced simulated annealing as a method
for optimization \cite{KirkpatrickGelattVecchi1983}. In the finite-state
setting, Hajek related convergence under logarithmic cooling to the depth
of the deepest nonglobal minimum \cite{Hajek1988}. For Euclidean
diffusions, Chiang, Hwang and Sheu identify the weak limit under
sufficiently slow logarithmic cooling with the zero-temperature Gibbs
limit \cite{ChiangHwangSheu1987,HwangSheu1990}. Formula~\eqref{eq:selection-rate}
also quantifies the probabilities of individual components that have
zero mass in that limit. Fournier and
Tardif proved convergence of the objective in probability under weak
growth conditions at infinity \cite[Theorem 1]{FournierTardif2021}.
For the explicit Euler--Maruyama discretization, Tang, Wu and Zhou
bounded the terminal loss tail by a negative power of the cumulative
step size \cite[equation~(1) and Theorem~1]{TangWuZhou2024}.

He, Tan and Wu established polynomial bounds on the terminal loss tail for
kinetic Langevin annealing under logarithmic cooling, both for the diffusion
and for a time discretization \cite{HeTanWu2024}.
For third-order Langevin dynamics, Wang and Zhu \cite{WangZhuAnnealing2026} obtain an upper bound of
order $t^{-r+\alpha}$ for every $\alpha>0$, with decay exponent
\[
 r=\min\left\{\frac uE,\frac{1-D/E}{2}\right\},
\]
where $D<E$ is a log-Sobolev barrier.
For two third-order integrators their physical-time
exponent includes the additional term $2a-D/E$ in this minimum when the
step size decays with exponent $a>D/(2E)$
\cite[Theorems 3.4 and 4.1]{WangZhuAnnealing2026}.
Our terminal loss estimates concern the overdamped process and allow potentials
with unbounded Hessian, as in our polynomial examples. They apply also when $E$ is at or below
a communication height between global wells.

At fixed temperature, capacity estimates give mean transition times for
isolated nondegenerate minima \cite[Theorem 3.2]{BEGK2004}. Low eigenvalue
asymptotics depend on the dimensions of Morse--Bott critical manifolds
\cite[Theorem 1.10]{AssalBonyMichel2025}. For analytic zero sets on a flat
torus, the singular-well Eyring--Kramers law of Wang and Zhu involves a
power of inverse temperature and possibly a power of its logarithm
\cite[Theorem 2.3 and Appendix A]{WangZhu2026}. We track these factors
when studying late passages. Related pathwise questions have been studied
for diffusions on compact manifolds \cite[Sections 5--6]{Miclo1995} and for
one-dimensional velocity-jump dynamics \cite[Theorems 3.1 and 3.2]{Monmarche2016}.

\paragraph{Contributions.}
The contributions of our paper can be summarized as follows.
\begin{itemize}
\item \textit{A dynamical interpretation of the local learning exponents.}
When the cooling constant satisfies $E>3H/2$,
Theorem~\ref{thm:selection} identifies the probability of occupying each
component's neighborhood with its share of the local Gibbs mass, to
relative error $o(1)$. The components with the smallest learning
coefficient $\lambda_i$ and, among these, the largest multiplicity $m_i$
share the limiting mass in proportion to their leading coefficients $c_i$.
Formula~\eqref{eq:selection-rate} also gives
the decay rate for each component whose occupation probability vanishes.
With the local mass equivalents of Corollary~\ref{cor:coefficient}, the
occupation-weighted mean of the $\lambda_i$ gives the leading coefficient
of the mean loss.

\item \textit{Terminal loss for smooth potentials with degenerate minima.}
For potentials of polynomial growth
satisfying \ref{hyp:objective}, Theorem~\ref{thm:objective} gives
$\Exp[(U(X_t))^p]\asymp(\log t)^{-p}$ for every $p>0$ and a tail probability
$t^{-u/E+o(1)}$ at levels $u$ accessible at cost $u$, for every $E>0$.
Theorem~\ref{thm:discrete} gives the same rates in physical time for the
split-step backward Euler scheme under a global lower Hessian bound and its step-size conditions.
Tang, Wu and Zhou analyze explicit Euler--Maruyama under nondegeneracy
of the critical points, uniqueness of the global minimizer and global
Lipschitz continuity of the gradient
\cite[Assumptions~1--3 and Theorem~1]{TangWuZhou2024}.
Our hypotheses control radial growth, local Gibbs masses and fluctuations
within each well through \eqref{eq:anchor}. They allow a manifold of
minimizers and an unbounded Hessian. The implicit drift step yields the
radial estimate \eqref{eq:proxbound}, which controls the moments of the
iterates under these growth conditions.

\item \textit{Selection and repeated visits at critical cooling.}
For two wells, Theorem~\ref{thm:general} tests each crossing direction by
integrating the ratio of the capacity to the Gibbs mass of the departure
well. For the sphere and isolated point at temperature $h/\log t$, almost
every path visits both wells at arbitrarily large times in dimensions two
and three. In dimensions four and higher it eventually stays outside the
point well and keeps returning to the sphere well (Corollary~\ref{cor:modelclass}).
In the planar example of
Theorem~\ref{thm:planar-selection}, the probability of being outside a fixed
small neighborhood of the degenerate point on the circle is of order
$1/\log\log t$, even though almost every path returns to the isolated well.

\item \textit{Comparison with a frozen diffusion on a final time interval.}
A deterministic time change and a change of drift compare annealing over
the final interval with a reflected diffusion at inverse temperature
$\beta(t)$ (Lemma~\ref{lem:transfer}). The multiplicative comparison
in \eqref{eq:transfer} preserves the exponent of polynomially small
probabilities. At fixed temperature, the within-well estimate
\eqref{eq:anchor} controls the decay of functions with zero mean in each
well. This gives terminal loss estimates even on intervals too short for
mixing between wells. For crossings, killing the diffusion at the opposite core gives
directional hitting probabilities that can be summed over successive
returns to the cores (Lemmas~\ref{lem:window} and~\ref{lem:count}).
\end{itemize}

\paragraph{Organization of the paper.}
Section~\ref{sec:main} states the results. Section~\ref{sub:shared}
establishes confinement and bounds for the reflected semigroups.
Section~\ref{sub:objectiveproof} proves the finite-well occupation and
loss estimates. Section~\ref{sub:geometry} computes the local masses for the
polynomial examples and the capacity in the sphere--point model. Section~\ref{sub:pathproof}
proves the crossing criterion and the planar concentration law.
Section~\ref{sec:numerics} compares explicit Euler--Maruyama and split-step
backward Euler schemes in Euclidean and torus landscapes.

\paragraph{Notation.}
All logarithms are natural. $B(x,r)$ is the open Euclidean ball centered at $x$ with radius $r>0$ and
$S^{d-1}$ the unit sphere. A core $D_i$ is a fixed closed neighborhood of
$K_i$. For a process started at absolute time $t$ we use elapsed hitting
times $\tau_D=\inf\{u\ge0:X_{t+u}\in D\}$ and denote its law by
$\Prob_{t,x}$. On a specified ball $\Omega=B(0,R)$, $\Prob^R_{t,x}$
denotes the cooling diffusion with normal reflection, and $\Prob_x^b$
the reflected diffusion at constant inverse temperature $b$. For nonnegative $f,g$, we write $f\asymp g$ if $c g\le f\le Cg$
for some $0<c\le C<\infty$ throughout the indicated range, or eventually
in the stated limit. In particular, the comparison may be near zero or at
infinity. A subscript on $\mathcal O$ indicates an allowed dependence of
the implied constant. Constants may depend on the potential, dimension,
cores, cooling parameters and, on a fixed ball, its radius.

\section{Main Results}\label{sec:main}
\subsection{Selection among finitely many components}\label{sub:selection}
Let $d\ge2$ and let $U\in C^\infty(\R^d)$ be nonnegative, with
$U^{-1}(0)=\bigcup_{i\in\mathcal I}K_i$ for a finite nonempty index set
$\mathcal I$ and pairwise disjoint, nonempty, compact connected sets $K_i$. Fix $E>0$ and
$\gamma,\eta\in\R$. Let $\beta:[0,\infty)\to(0,\infty)$ be any $C^1$
function satisfying, for all sufficiently large $t$,
\begin{equation}\label{eq:coolgeneral}
 E\beta(t)=\log t+\gamma\log\log t+\eta\log\log\log t.
\end{equation}
We use the following bounds on excursions at infinity and on
relaxation within each well.

For $\Omega=B(0,R)$ and $b\ge1$, write
\[
 \mu_b(\mathrm dx):=e^{-bU(x)}\dd x,
 \qquad
 \cE_b(f):=\frac{1}{b}\int_\Omega |\nabla f|^2\dd\mu_b .
\]
A core $D_i$ is a compact neighborhood of $K_i$ with smooth boundary,
equal to the closure of its interior.
\begin{enumerate}[label=\textup{(H\arabic*)},ref=\textup{(H\arabic*)}]
\item\label{hyp:tail} There are $a_0>0$ and $R_*>0$ with
$x\cdot\nabla U(x)\ge a_0|x|^2$ for $|x|\ge R_*$.
\item\label{hyp:anchor} For the specified tolerance $\delta>0$ and disjoint
cores $(D_i)_{i\in\mathcal I}$, each sufficiently large ball $\Omega$ has a Borel partition
$(E_i)_{i\in\mathcal I}$ of $\Omega$ up to null sets and open sets $G_i$ with
$D_i\subset G_i$, $\overline{G_i}\subset E_i^\circ$, and $\sup_{x\in G_i}U(x)<\delta$.
There are balls $J_i\subset D_i^\circ$ such that, with
$a_i(f)=|J_i|^{-1}\int_{J_i}f\dd x$,
\begin{equation}\label{eq:anchor}
 \sum_{i\in\mathcal I}\int_{E_i}|f-a_i(f)|^2\dd\mu_b
 \le C_{R,\delta} b e^{\delta b}\cE_b(f),\qquad f\in H^1(\Omega),\ b\ge1 .
\end{equation}
\end{enumerate}

For the selection law we fix disjoint compact neighborhoods $V_i$ of
$K_i$, with $K_i\subset V_i^\circ$. Write
\begin{equation}\label{eq:localweights}
 L_i(b)=c_i b^{-\lambda_i}(\log b)^{m_i-1},\qquad
 \int_{V_i}e^{-bU(x)}\dd x\sim L_i(b),
 \qquad c_i,\lambda_i>0,\quad m_i\ge1 .
\end{equation}
The pair $(\lambda_i,m_i)$ describes the whole neighborhood, allowing
pointwise exponents to vary along $K_i$. The following condition
specifies the height needed to connect the wells.
\begin{enumerate}[label=\textup{(S)},ref=\textup{(S)}]
\item\label{hyp:connect} For some $H\ge0$, every sufficiently small
$\delta>0$ and every sufficiently large ball $\Omega$ (depending on
$\delta$), the cores, partition and anchor balls can be chosen as in
\ref{hyp:anchor}, with the centers of all $J_i$ in one path component
of $\Omega\cap\{U<H+\delta\}$.
\end{enumerate}

The next theorem gives the individual probabilities, including the rate
at which each less favored component loses mass.
\begin{theorem}[Finite-well selection]\label{thm:selection}
Assume \ref{hyp:tail}, \ref{hyp:connect} and \eqref{eq:localweights}. For overdamped Langevin diffusion \eqref{eq:sde}
under \eqref{eq:coolgeneral} with $E>3H/2$, from every deterministic
initial point and for each $i\in\mathcal I$,
\begin{equation}\label{eq:selection}
 \Prob(X_t\in V_i)
 \sim \frac{L_i(\beta(t))}{\sum_{j\in\mathcal I}L_j(\beta(t))}.
\end{equation}
Define $\lambda_*:=\min_{j\in\mathcal I}\lambda_j$,
$m_*:=\max\{m_j:\lambda_j=\lambda_*,\ j\in\mathcal I\}$ and
$\mathcal I_*:=\{j\in\mathcal I:(\lambda_j,m_j)=(\lambda_*,m_*)\}$.
With $C_*:=\sum_{j\in\mathcal I_*}c_j$ and $b=\beta(t)$,
\begin{equation}\label{eq:selection-rate}
 \Prob(X_t\in V_i)\sim
 \frac{c_i}{C_*}\,b^{-(\lambda_i-\lambda_*)}(\log b)^{m_i-m_*}.
\end{equation}
In particular, $\dist(X_t,\bigcup_{j\in\mathcal I_*}K_j)\to0$ in probability.
For the split-step backward Euler scheme \eqref{eq:algorithm}, assume its Hessian and
step-size conditions and $a>H/E$. From every deterministic $Y_0$, with
$b_k=\beta(s_k)$, for each $i\in\mathcal I$ as $k\to\infty$,
\[
 \Prob(Y_k\in V_i)
 \sim \frac{L_i(b_k)}{\sum_{j\in\mathcal I}L_j(b_k)}
 \sim \frac{c_i}{C_*}\,b_k^{-(\lambda_i-\lambda_*)}
                      (\log b_k)^{m_i-m_*}.
\]
In particular, $\dist\!\left(Y_k,\bigcup_{j\in\mathcal I_*}K_j\right)\rightarrow 0$ in probability.
\end{theorem}
The \hyperlink{proof:selection}{proof} uses a final interval of length
$t^q$. Mixing across wells requires $q>H/E$ for the bound used here,
and \eqref{eq:auxiliary-bracket} gives a polynomially small comparison
error for $q<2/3$. These inequalities are compatible when $E>3H/2$.

\begin{figure}[htbp]
 \centering
 \includegraphics[width=.95\linewidth]{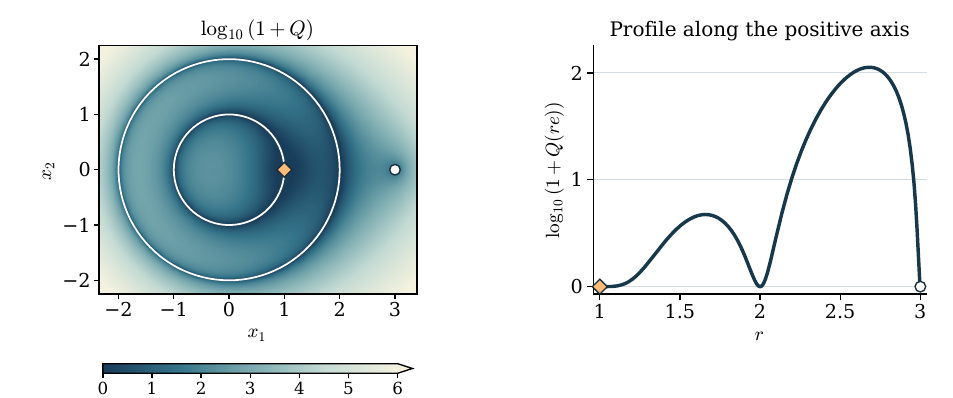}
 \caption{The loss $Q$ in \eqref{eq:three-model}. Left, a map of
 $\log_{10}(1+Q)$ with the two zero circles in white, the degenerate
 point $e$ (diamond), and the isolated minimum $3e$ (dot).
 Right, the restriction $r\mapsto Q(re)$ between the three minima,
 on the same transformed scale. The extra factor $|x-e|^2$ makes the
 radial zero at $r=1$ quartic.}
 \label{fig:three-well-landscape}
\end{figure}

\paragraph{Example: Two circles and a point.}
In \eqref{eq:sde} take $d=2$, $e=(1,0)$ and $U=Q$, where
\begin{equation}\label{eq:three-model}
 Q(x)=\left(|x|^2-1\right)^2\left(|x|^2-4\right)^2\,|x-e|^2|x-3e|^2 .
\end{equation}
Its three zero components are $K_1=S^1$, $K_2=2S^1$ and $K_3=\{3e\}$
(Figure~\ref{fig:three-well-landscape}).
Their mass exponents $(\lambda_i,m_i)$ are $(1/2,2)$, $(1/2,1)$ and
$(1,1)$, respectively. Take $H=\max_{1\le r\le3}Q(re)$ and fixed
small neighborhoods $V_i$ of the three components. For $E>3H/2$,
Theorem~\ref{thm:selection} gives, with $b=\beta(t)$,
\begin{equation}\label{eq:three-rates}
 \Prob(X_t\in V_1)\to1,\quad
 \Prob(X_t\in V_2)\sim\frac{c_2}{c_1\log b},\quad
 \Prob(X_t\in V_3)\sim\frac{c_3}{c_1\sqrt b\,\log b}.
\end{equation}
The point loses a power of $b$ to both circles. The two circles have
the same learning coefficient, and the multiplicity at $e$ determines
which circle carries the limiting mass. Lemma~\ref{lem:three-polynomial}
verifies the hypotheses and the local mass equivalents.

\subsection{Selection at a singular point under critical cooling}\label{sub:example}
At the critical height we study an explicit family for which the
crossing probabilities can be estimated in each direction.
Fix $d\ge2$, $e=(1,0,\ldots,0)$, $h>0$ and $\nu\in\{0,1\}$. Define
\begin{equation}\label{eq:model}
 \begin{gathered}
  P_\nu(x):=\left(|x|^2-1\right)^2|x-e|^{2\nu}|x-2e|^2,\\
  H_\nu:=\max_{1\le r\le2}P_\nu(re),\qquad
  U_\nu:=\frac{h}{H_\nu}P_\nu .
 \end{gathered}
\end{equation}
Here $|x-e|^0\equiv1$. Both potentials vanish exactly on
$K_A=S^{d-1}$ and $K_B=\{2e\}$, with communication height $h$.
The normal second derivative along the sphere is positive everywhere for
$\nu=0$ and vanishes at $e$ for $\nu=1$.
For each sufficiently small $\rho>0$, let $D_i:=\{x:\dist(x,K_i)\le\rho\}$.
Let $r_\nu$ maximize $P_\nu(re)$ on
$[1,2]$. Use the radial partition
\[
 E_A^*=\left\{x:|x|<r_\nu\right\},\qquad E_B^*=\left\{x:|x|\ge r_\nu\right\},
 \qquad E_i=E_i^*\cap\Omega.
\]

For $d=2$ and $\nu=1$ the local mass exponents at $e$ are $(1/2,2)$.
At every other point of the circle they are $(1/2,1)$, and at $2e$
they are $(1,1)$ (Proposition~\ref{prop:geometry} and
\eqref{eq:normal}). Both comparisons enter the following estimate.

\begin{theorem}[Concentration at a point of the circle]\label{thm:planar-selection}
Let $U=U_1$ in dimension two and let $\beta(t)=(\log t)/h$ for all
sufficiently large $t$. From every deterministic initial state,
\begin{align}
 \Prob\left(X_t\in E_B^*\right)&\asymp
       \frac{1}{\sqrt{\log t}\,\log\log t},\label{eq:planar-point-well}\\
 \Prob(|X_t-e|>\varepsilon)&\asymp_\varepsilon
       \frac{1}{\log\log t}\qquad(t\to\infty)\label{eq:planar-selection}
\end{align}
for each sufficiently small fixed $\varepsilon>0$. Hence $X_t\to e$
in probability. Almost surely the diffusion visits both $D_A$ and $D_B$
at arbitrarily large times for each fixed sufficiently small core radius.
\end{theorem}

\begin{figure}[htbp]
 \centering
 \includegraphics[width=.95\linewidth]{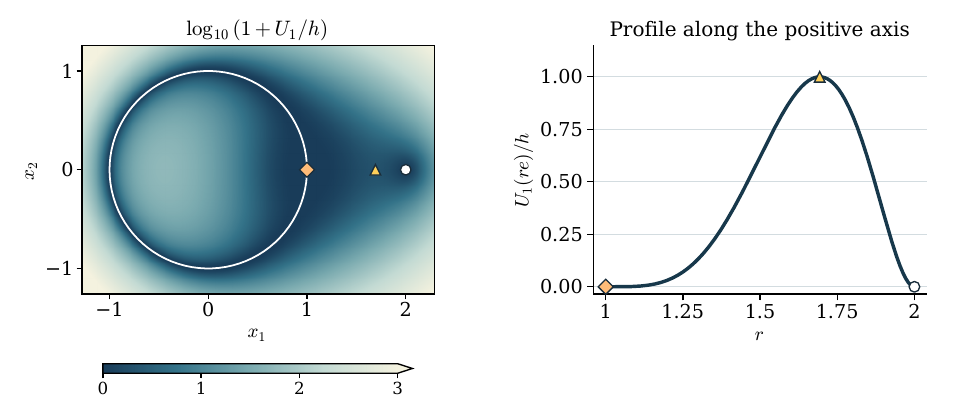}
 \caption{The planar loss $U_1$ of Theorem~\ref{thm:planar-selection}, in
 units of the barrier height $h$. Left, $\log_{10}(1+U_1/h)$ with the zero
 circle, the degenerate point $e$ (diamond), the saddle $r_1e$ (triangle)
 and the isolated minimum $2e$ (dot). Right, the axial profile on $[1,2]$ rises from a quartic
 zero at $e$ to height $h$ and falls to a quadratic zero at $2e$.}
 \label{fig:planar-singular-landscape}
\end{figure}

Figure~\ref{fig:planar-singular-landscape} shows the saddle separating the
isolated well from the singular point selected on the circle.

In the \hyperlink{proof:planar-selection}{proof}, the two passage
directions give the point-well probability \eqref{eq:planar-point-well}. The larger
probability in \eqref{eq:planar-selection} comes from the ordinary arcs
of the circle, whose multiplicity is one.

\subsection{Terminal objective values for finitely many wells}\label{sub:model}
We return to a general finite family $(K_i)_{i\in\mathcal I}$.
The following estimates apply for every $E>0$ in \eqref{eq:coolgeneral}.
For each $i\in\mathcal I$ we use the local mass estimate
\begin{equation}\label{eq:masstail}
 M_i(b):=\mu_b(E_i)\asymp b^{-\lambda_i}(\log b)^{m_i-1}
 \qquad (b\to\infty).
\end{equation}
The exponents $\lambda_i>0$ and $m_i\ge1$ are independent of $R$.
The comparison constants may depend on the ball. For any fixed cores
satisfying \ref{hyp:anchor}, let
$d_D:=\min_{x\in\overline\Omega\setminus\bigcup_{j\in\mathcal I}D_j^\circ}U(x)>0$.
Because the $E_j$ form a partition up to null sets and $D_j\subset E_j^\circ$,
\begin{equation}\label{eq:core-mass}
 0\le M_i(b)-\mu_b(D_i)
 =\mu_b(E_i\setminus D_i)\le |\Omega|e^{-b d_D}.
\end{equation}
In particular, \eqref{eq:masstail} implies $\mu_b(D_i)/M_i(b)\to1$.

\begin{enumerate}[label=\textup{(O)},ref=\textup{(O)}]
\item\label{hyp:objective} Assume \ref{hyp:tail} and
$U(x)\le C(1+|x|)^N$ for finite $C,N>0$. There is a Borel partition
$(E_i^*)_{i\in\mathcal I}$ of $\R^d$, with $K_i\subset(E_i^*)^\circ$, such that on
every sufficiently large ball $E_i=E_i^*\cap\Omega$ satisfies the mass
bound \eqref{eq:masstail} and the estimate \ref{hyp:anchor} at every
sufficiently small $\delta>0$. The cores, open sets and anchor balls
may shrink with $\delta$. The partition and mass exponents are fixed.
\end{enumerate}

\begin{remark}[Geometry behind \ref{hyp:anchor}]
The anchor values $a_i(f)$ may differ between wells, so
\eqref{eq:anchor} controls fluctuations within each well while allowing
slow transitions between them. Choose cores with neighborhoods $G_i$ as
in \ref{hyp:anchor}, in particular $\sup_{x\in G_i}U(x)<\delta$.
A sufficient condition for the inequality \eqref{eq:anchor} is that,
on each sufficiently large ball $\Omega$, each well has a point
$z_i\in K_i\subset E_i^\circ$ such that every $x\in\overline E_i$ can
be joined to $z_i$ by a continuous path $\gamma_x$ in $\overline\Omega$
satisfying
\begin{equation}\label{eq:downhill-path}
 \max_{0\le s\le1} U(\gamma_x(s))\le U(x).
\end{equation}
For any $\delta>0$, one can thicken each path into a chain of overlapping
balls whose maximum energy is less than $U(x)+\delta/2$. Comparing
averages on successive balls and taking a finite cover of
$\overline E_i$ gives \eqref{eq:anchor} with an anchor ball about $z_i$,
as in the proof of Proposition~\ref{prop:geometry}. This argument also
applies at a minimum with degenerate Hessian. For Morse potentials,
Menz and Schlichting prove a related Poincar\'e inequality for the
Gibbs measure on each element of a suitable partition
\cite[Theorem 2.9]{MenzSchlichting2014}.

The objective-value theorems use \eqref{eq:anchor} for every sufficiently
small $\delta>0$ on the same partition, with cores and anchor balls
allowed to shrink. An additional trap separated
from all anchors by a positive escape barrier can violate this
requirement. The passage criterion in Theorem~\ref{thm:general} uses
only the fixed tolerance $\delta=h/100$, where $h$ is the communication
height between the wells.
\end{remark}

\begin{remark}[Role of \ref{hyp:objective}]
The inward drift in \ref{hyp:tail} controls excursions outside large
balls (Lemma~\ref{lem:confine}). Polynomial growth then allows spatial
moment bounds to control the contribution of those excursions to the
loss moments. On a fixed ball, for any $\sigma>0$ one can take
$\delta<\sigma$ so that $b e^{\delta b}=o(e^{\sigma b})$. Thus the
relaxation scale from \eqref{eq:anchor} is shorter than the frozen
time window in Proposition~\ref{prop:terminal}.

The fixed partition also defines the occupation probabilities in
Corollary~\ref{cor:coefficient}. By \eqref{eq:core-mass}, the exponents
in \eqref{eq:masstail} are determined by the loss near each $K_i$.
\end{remark}

For a matching probability lower bound at level $u>0$, we use an
additional condition on paths from all the wells. Say that $u$ is
\emph{accessible at cost $u$} if, for every $\varepsilon>0$, there exist an
open neighborhood $G$ of $U^{-1}(0)$, a time $T\in(0,\infty)$ and a
margin $\delta_{\rm end}>0$ such that for every $y\in G$ an absolutely continuous path
$\varphi_y:[0,T]\to\R^d$ satisfies
\begin{equation}\label{eq:action}
 \begin{gathered}
  \varphi_y(0)=y,\qquad U(\varphi_y(T))\ge u+\delta_{\rm end},\\
  \frac14\int_0^T \left|\dot\varphi_y(s)+\nabla U(\varphi_y(s))\right|^2\dd s
  \le u+\varepsilon .
 \end{gathered}
\end{equation}
The time $T$ and the margin $\delta_{\rm end}$ may depend on $\varepsilon$ and are common to all $y\in G$.
The next theorem gives the decay of the terminal loss moments and the
upper tail of $U(X_t)$. At levels satisfying \eqref{eq:action}, it also
identifies the exact logarithmic tail exponent.

\begin{theorem}[Terminal objective value]\label{thm:objective}
Under \ref{hyp:objective} and \eqref{eq:coolgeneral}, from every
deterministic initial point, for all $u,p>0$,
\begin{equation}\label{eq:mainrate}
 \begin{aligned}
  &\limsup_{t\to\infty}\frac{\log\Prob(U(X_t)>u)}{\log t}
     \le -\frac{u}{E},\\
  &\Prob(U(X_t)>u) = t^{-u/E+o(1)}
      \quad\text{if $u$ is accessible at cost $u$},\\
  &\Exp[(U(X_t))^p] \asymp (\beta(t))^{-p}\asymp(\log t)^{-p}.
 \end{aligned}
\end{equation}
\end{theorem}

For the discrete result assume in addition that $\nabla^2 U\succeq-KI_d$
on $\R^d$ for some $K\ge0$. Take $s_0\ge1$, $a,c>0$,
$\Delta_k=c s_k^{-a}$ and $s_{k+1}=s_k+\Delta_k$, with $K\Delta_0<1$.
We use the split-step backward Euler method of Higham, Mao and Stuart
\cite[equations~(3.8)--(3.9)]{HighamMaoStuart2002}. With independent
standard Gaussian vectors $\xi_{k+1}$, its annealing update is
\begin{align}
 &z_k+\Delta_k\nabla U(z_k)=Y_k,\nonumber\\
 &Y_{k+1}=z_k+\sqrt{2\Delta_k/\beta(s_k)}\,\xi_{k+1}.
 \label{eq:algorithm}
\end{align}
Indeed, $Q_k(z)=|z-Y_k|^2/2+\Delta_k U(z)$ is coercive, with
$\nabla^2 Q_k(z)=I_d+\Delta_k\nabla^2 U(z)\succeq(1-K\Delta_k)I_d\succ0$.
Its unique minimizer defines $z_k=F_{\Delta_k}(Y_k)$. Strong monotonicity
of $z\mapsto z+\Delta_k\nabla U(z)$ gives
$|F_{\Delta_k}(y)-F_{\Delta_k}(y')|\le(1-K\Delta_k)^{-1}|y-y'|$.
At fixed inverse temperature $b$, the proximal map of $bU$ with step
$\Delta_k/b$ is precisely $F_{\Delta_k}$. This proximal step followed
by a Gaussian increment is also used in the proximal unadjusted Langevin
algorithm for log-concave sampling
\cite[equation~(9)]{Pereyra2016}
\cite[equation~(28)]{Bernton2018}.

The implicit step in \eqref{eq:algorithm} gives a global radial estimate.
With $\Delta=\Delta_k$ and $y=z+\Delta\nabla U(z)$, we have
\[
 |y|^2=|z|^2+2\Delta\, z\cdot\nabla U(z)+\Delta^2|\nabla U(z)|^2
 \ge (1+2a_0\Delta)|z|^2-C\Delta ,
\]
where \ref{hyp:tail} and continuity on $\overline{B(0,R_*)}$ give
$z\cdot\nabla U(z)\ge a_0|z|^2-C/2$. This is the radial estimate used
in \eqref{eq:proxbound} to control the discrete exponential moments.

The grid tends to infinity, since bounded $s_k\le S$ would imply
$\Delta_k\ge cS^{-a}$. Now $\Delta_k/s_k\to0$, and the mean value
theorem applied to $s^{1+a}$ gives
\begin{equation}\label{eq:grid-clock}
 s_{k+1}^{1+a}-s_k^{1+a}=(1+a)c(1+o(1)),\qquad
 s_k^{1+a}\sim (1+a)ck .
\end{equation}
The second relation follows by summing the increments. It converts the
terminal loss bounds in physical time to bounds in iteration count.

\begin{theorem}[Discrete terminal objective value]\label{thm:discrete}
Under \ref{hyp:objective}, \eqref{eq:coolgeneral} and the assumptions of
\eqref{eq:algorithm}, from any deterministic $Y_0$, for all $u,p>0$,
\begin{equation}\label{eq:discrate}
 \begin{aligned}
  &\limsup_{k\to\infty}\frac{\log\Prob(U(Y_k)>u)}{\log s_k}
     \le -\frac{u}{E},\\
  &\Exp[(U(Y_k))^p] \asymp(\beta(s_k))^{-p}\asymp(\log k)^{-p}.
 \end{aligned}
\end{equation}
In iteration count,
\[
\limsup_{k\to\infty}\frac{\log\Prob(U(Y_k)>u)}{\log k}\le-\frac{u}{E(1+a)}.
\]
If $u$ is accessible at cost $u$, then
\[
 \Prob(U(Y_k)>u)=s_k^{-u/E+o(1)}=k^{-u/[E(1+a)]+o(1)}.
\]
\end{theorem}

\begin{remark}[Explicit Euler--Maruyama scheme]
Tang, Wu and Zhou analyze explicit Euler--Maruyama under a globally
Lipschitz gradient assumption
\cite[equation~(1) and Assumption~3]{TangWuZhou2024}.
The polynomial $U_0$ in \eqref{eq:model} satisfies the potential hypotheses
of Theorem~\ref{thm:discrete} by Proposition~\ref{prop:geometry}(iii), and
the explicit iterates escape to infinity with positive probability on
the same grid. Let $\varepsilon_{k+1}=\sqrt{2\Delta_k/\beta(s_k)}\,\xi_{k+1}$
and define the explicit iterates by
\begin{equation}\label{eq:explicit-experiment}
 \widehat Y_{k+1}=\widehat Y_k-\Delta_k\nabla U(\widehat Y_k)+\varepsilon_{k+1}.
\end{equation}
For $U=U_0$, the leading term of $\nabla U_0(y)$ in \eqref{eq:model} is
$6(h/H_0)|y|^4y$, so $|\nabla U_0(y)|\ge c_1|y|^5$ for large $|y|$.
By \eqref{eq:grid-clock}, $\Delta_k\asymp k^{-a/(1+a)}$. Thus we can
choose $R$ large enough that $r_k=R2^{k-1}$ satisfies
$c_1\Delta_k r_k^4\ge4$ for every $k\ge1$ and that the gradient bound holds
for $|y|\ge R$. On $\{|\widehat Y_k|\ge r_k,\ |\varepsilon_{k+1}|\le r_k\}$,
\eqref{eq:explicit-experiment} gives
\[
 |\widehat Y_{k+1}|
 \ge c_1\Delta_k|\widehat Y_k|^5-|\widehat Y_k|-r_k
 \ge 2|\widehat Y_k|\ge r_{k+1}.
\]
From any deterministic $\widehat Y_0$, the nondegenerate Gaussian
increment $\varepsilon_1$ gives $\Prob(|\widehat Y_1|\ge R)>0$.
The later increments are independent of $\widehat Y_1$. By the union
bound and Markov's inequality,
\[
 \Prob\left(|\varepsilon_{k+1}|>r_k\text{ for some }k\ge1\right)
 \le \sum_{k=1}^\infty \frac{2d\Delta_k}{\beta(s_k)r_k^2}
 \le \frac{C}{R^2},
\]
since \eqref{eq:coolgeneral} and \eqref{eq:grid-clock} give
$\sup_{k\ge1}\Delta_k/\beta(s_k)<\infty$. Taking $R$ larger if needed makes
the upper bound less than one. The two events therefore yield
$|\widehat Y_k|\ge r_k$ for all $k\ge1$ with positive probability.
Since $U_0(y)\to\infty$ as $|y|\to\infty$, Fatou's lemma gives
\[
 \liminf_{k\to\infty}\Prob\left(U_0(\widehat Y_k)>u\right)
 \ge \Prob\left(U_0(\widehat Y_k)\to\infty\right)>0
 \qquad (u>0).
\]
Due to this technical challenge, 
we do not use analyze Euler-Maruyama scheme
in our paper, and use instead the split-step backward Euler scheme \cite{HighamMaoStuart2002}.
On the other hand, numerical experiments (Section~\ref{sec:numerics}) for both methods on the same grids with
common initial states and Gaussian increments show that over the tested time
intervals the two methods give similar rates of empirical mean-loss
decay, which suggests that Euler-Maruyama scheme also works well in practice.
\end{remark}

The first-order mean objective studied in the next corollary also records which well the process occupies.

\begin{corollary}[Leading mean objective]\label{cor:coefficient}
Let $Z_t=X_t$ under the hypotheses of Theorem~\ref{thm:objective}, or let
$Z_{s_k}=Y_k$ under those of Theorem~\ref{thm:discrete}. Write
$w_i(t)=\Prob(Z_t\in E_i^*)$, $i\in\mathcal I$. Suppose also that for each sufficiently large
$R$ the masses on $B(0,R)$ satisfy, as $b\to\infty$,
\[
 M_i(b)\sim c_{i,R}b^{-\lambda_i}(\log b)^{m_i-1},
 \qquad c_{i,R}>0 .
\]
As $t\to\infty$, along $t=s_k$ in the discrete case,
\begin{equation}\label{eq:weightedmean}
 \beta(t)\Exp [U(Z_t)]=\sum_{i\in\mathcal I}\lambda_i w_i(t)+o(1).
\end{equation}
Under the additional assumptions of Theorem~\ref{thm:selection}
for the corresponding process, $\Exp[U(Z_t)]\sim\lambda_*/\beta(t)$.
\end{corollary}

The \hyperlink{proof:terminalrates}{joint proof of Theorems~\ref*{thm:objective}
and~\ref*{thm:discrete}} compares the final cooling interval with a
fixed-temperature diffusion. The \hyperlink{proof:coefficient}{proof of
Corollary~\ref*{cor:coefficient}} uses the same comparison for the local
Gibbs Laplace transforms.

\subsection{Well selection at critical cooling}\label{sub:passages}
The event $U(X_t)>u$ depends only on the position at time $t$. We now
ask whether a trajectory that has reached one well will visit the other
at arbitrarily large times.
Let $U\in C^\infty(\R^d)$ be nonnegative, with zero set consisting of two
disjoint nonempty compact connected components $K_A,K_B$. For
$\mathcal I=\{A,B\}$, fix disjoint compact sets $D_i$ with smooth
boundary such that $K_i\subset D_i^\circ$ and $D_i=\overline{D_i^\circ}$
for each $i\in\mathcal I$. Denote by $h>0$ the communication height,
the infimum over continuous paths joining the
components of the maximum of $U$ along the path. For the passage result
use \ref{hyp:tail} and \ref{hyp:anchor} with the specified cores and the
single tolerance $\delta=h/100$.

The first visit to $D_A\cup D_B$ assigns the label of the core reached.
After a visit to $D_i$, the label remains $i$ until the path first reaches
the opposite core $D_j$, where $j\ne i$. Each change is
a complete crossing. Positive separation of the cores and uniform
continuity of a path on compact time intervals imply that only finitely
many changes can occur on each such interval. A last label permits
subsequent excursions outside both cores.

We take $E=h$ in \eqref{eq:coolgeneral}, so that
\begin{equation}\label{eq:beta}
 h\beta(t)=\log t+\gamma\log\log t+\eta\log\log\log t,
 \qquad (\gamma,\eta)\in\R^2 .
\end{equation}
The following additional condition fixes the passage time scale.
\begin{enumerate}[label=\textup{(H\arabic*)},ref=\textup{(H\arabic*)},start=3]
\item\label{hyp:asym} On every sufficiently large ball the cores and
partition of \ref{hyp:anchor} satisfy \eqref{eq:masstail}, and
\begin{equation}\label{eq:captail}
 C_b:=\capacity_{b,\Omega}(D_A,D_B)\asymp b^{-d/2}e^{-hb}.
\end{equation}
The capacity is the infimum of $\cE_b(f)$ over $f\in H^1(\Omega)$ with
$f=1$ on $D_A$, $f=0$ on $D_B$, in the almost-everywhere sense. Replacing
$f$ by $1-f$ exchanges the roles of the cores.
\end{enumerate}

Dividing the capacity in \eqref{eq:captail} by the mass of the departure
well in \eqref{eq:masstail} gives
\[
 \frac{C_b}{M_i(b)}\asymp e^{-hb}b^{\lambda_i-d/2}(\log b)^{1-m_i}.
\]
At $b=\beta(t)$ this ratio is comparable to the integrand of
\begin{equation}\label{eq:indices}
 I_i=\int_{t_*}^\infty\frac{\dd t}{t(\log t)^{p_i}(\log\log t)^{q_i}},
 \qquad p_i=\gamma+\frac d2-\lambda_i,\qquad q_i=\eta+m_i-1,
\end{equation}
where $t_*=e^2$. Then $I_i=\infty$ exactly when
$(p_i,q_i)\in\mathcal D$, with
\begin{equation}\label{eq:divset}
 \mathcal D=\{(p,q):p<1\}\ \cup\ \{(1,q):q\le1\}.
\end{equation}

The next theorem uses $I_A$ and $I_B$ to determine whether crossings
continue indefinitely and which core can carry the last label.

\begin{theorem}[Directional integral test]
Assume \ref{hyp:tail}--\ref{hyp:asym} and \eqref{eq:beta}, with $I_i$ as
in \eqref{eq:indices}. From every deterministic initial state, the diffusion
\eqref{eq:sde} visits $D_A\cup D_B$ at arbitrarily large times almost surely.\label{thm:general}
\begin{enumerate}[label=\textup{(\roman*)},itemsep=2pt,topsep=4pt]
\item If $I_A=I_B=\infty$, there are infinitely many complete crossings
almost surely.
\item If exactly one integral $I_i$ is finite, there are finitely many
complete crossings and the last label is $i$ almost surely.
\item If $I_A<\infty$ and $I_B<\infty$, there are finitely many complete
crossings almost surely and each last label has positive probability.
\end{enumerate}
\end{theorem}
The \hyperlink{proof:general}{proof} appears in Section~\ref{sub:euclideanproof}.

\subsection{Crossing regimes in the sphere--point model}\label{sub:regimes}
We return to the potentials $U_\nu$ and the partition defined in
Section~\ref{sub:example}.
Proposition~\ref{prop:geometry} verifies \ref{hyp:objective},
accessibility at cost $u$ for every $u>0$, and the lower Hessian bound for the
scheme. Hence Theorems~\ref{thm:objective} and~\ref{thm:discrete}
give the exact physical-time probability $t^{-u/E+o(1)}$ and mean loss
of order $1/\log t$ for both polynomials. Their mass exponents are
$\lambda_A=1/2$ and $\lambda_B=d/2$, so
Corollary~\ref{cor:coefficient} gives
\[
 \beta(t)\Exp [U_\nu(Z_t)]=\frac12(1-w_t)+\frac d2 w_t+o(1),
 \qquad w_t:=\Prob(|Z_t|\ge r_\nu).
\]
The anchors $e$ and $2e$ are connected by the axial segment of height
$h$. Proposition~\ref{prop:geometry} and Theorem~\ref{thm:selection}
therefore give, for the diffusion when $E>3h/2$,
\[
 w_t\sim \frac{c_B}{c_A}\,(\beta(t))^{-(d-1)/2}
       (\log\beta(t))^{-\one_{\{d=2,\,\nu=1\}}}.
\]
Indeed, \eqref{eq:selection-rate} gives this equivalent on $D_B$.
Since $\inf_{x\in E_B^*\setminus D_B}U_\nu(x)>0$, Theorem~\ref{thm:objective}
bounds $\Prob\left(X_t\in E_B^*\setminus D_B\right)$ by a negative power of $t$.
The capacity estimate in Proposition~\ref{prop:geometry} also verifies
\ref{hyp:asym}. At $E=h$, Theorem~\ref{thm:general} therefore gives
the classification in the following corollary.

\begin{corollary}[Pathwise classification]\label{cor:modelclass}
For \eqref{eq:sde} with potential $U_\nu$ and schedule \eqref{eq:beta}, set
$q_d=(3-d)/2$ and $\eta_A=1-\one_{\{d=2,\,\nu=1\}}$. From every
deterministic initial state and for each sufficiently small $\rho>0$,
$D_A\cup D_B$ is visited at arbitrarily large times almost surely.
\begin{enumerate}[label=\textup{(\roman*)},itemsep=2pt,topsep=4pt]
\item If $\gamma<q_d$, or if $\gamma=q_d$ and $\eta\le\eta_A$, there
are infinitely many complete crossings almost surely.
\item If $\gamma>1$, or if $\gamma=1$ and $\eta>1$, there are finitely
many complete crossings almost surely and each last label has positive
probability.
\item In the remaining cases, almost surely there are finitely many
complete crossings and the last label is $A$. In this regime
$\Exp[U_\nu(X_t)]\sim 1/(2\beta(t))$ as $t\to\infty$.
\end{enumerate}
\end{corollary}

The \hyperlink{proof:modelclass}{proof} appears in Section~\ref{sub:euclideanproof}.

\paragraph{Dimension threshold and planar endpoint.}
When $\eta=0$, Corollary~\ref{cor:modelclass} gives infinitely many
crossings for $\gamma\le q_d$, last label $A$ almost surely for
$q_d<\gamma\le1$, and positive probability for either last label for
$\gamma>1$. In particular, at $1/\beta(t)=h/\log t$ both wells are
visited at arbitrarily large times if $d=2,3$. If $d\ge4$, the last label is $A$
almost surely and $\Exp[U_\nu(X_t)]\sim h/(2\log t)$.

In the plane, take $\gamma=q_2=1/2$. The threshold for infinitely many
crossings is then $\eta\le0$ for $U_1$ and $\eta\le1$ for $U_0$.
Above the respective threshold the last label is $A$ almost surely.
Thus for $0<\eta\le1$, a degeneracy at one point of the circle changes
the almost-sure outcome at the same barrier height and cooling schedule.


\section{Semigroup and Confinement Estimates}\label{sub:shared}

In this section, we present the reflected semigroup estimates that 
will help control mixing within wells for the
selection and terminal loss results (Theorems~\ref{thm:selection},
\ref{thm:objective} and~\ref{thm:discrete}), and hitting probabilities
for the crossing and planar concentration results
(Theorems~\ref{thm:general} and~\ref{thm:planar-selection}).
The confinement estimates control the error when these bounds on a ball
are applied to the Euclidean diffusion.

\subsection{Reflected semigroups and estimates within the cores}\label{sub:commonsemigroup}

Fix a ball $\Omega:=B(0,R)$ containing all cores in its interior.
Normal reflection confines the auxiliary diffusion to this ball, where the
frozen infinitesimal generator has discrete spectrum and the restricted Gibbs measure is
invariant. At the same temperature schedule and with the same initial point
and Brownian motion, the reflected and Euclidean paths agree until they hit
$\partial\Omega$. Lemma~\ref{lem:confine} controls the probability of such a
hit from a core at late times, and Lemma~\ref{lem:transfer} uses confinement
on the final interval to compare terminal probabilities for \eqref{eq:sde}
with the frozen semigroup.
Let $D$ be the union of any subset of the cores, including the empty set.
Reflect the frozen diffusion at $\partial\Omega$ and kill it on first
hitting $D$, with $\tau_\varnothing=\infty$. With zero extension into $D$,
the form domain is
\[
 \mathcal V_D=\left\{f\in H^1(\Omega): f=0\text{ a.e. on }D\right\}.
\]
Write $H_D$ for the nonnegative self-adjoint operator
of $\cE_b$ on $L^2(\Omega\setminus D,\mu_b)$. On this space write
$\langle\cdot,\cdot\rangle$ for the inner product and use $\|\cdot\|_p$
for the $L^p(\mu_b)$ norms on $\Omega\setminus D$. The following lemma
gives the semigroup estimates used for terminal loss and passage probabilities.

\begin{lemma}[Reflected semigroup and core estimates]\label{lem:reflected}
For $b\ge1$, $H_D$ has compact resolvent. For $s>0$, bounded Borel $f$
and $x\in\overline\Omega\setminus D$, its semigroup has the pointwise representation
\begin{equation}\label{eq:probsemi}
 \left(e^{-sH_D}f\right)(x)=\Exp_x^b\left[f(X_s)\one_{\{\tau_D>s\}}\right].
\end{equation}
The killed transition measure at $(s,x)$ has a density with respect to
$\mu_b$, and the semigroup satisfies
\begin{equation}\label{eq:smoothing}
 \left\|e^{-H_D}\right\|_{2\to\infty}\le e^{C_R b}.
\end{equation}
If \ref{hyp:anchor} holds at tolerance $\delta$ and $D=\bigcup_{i\in\mathcal I}D_i$,
then, for $s\ge2$,
\begin{equation}\label{eq:both}
 \sup_{x\in\overline\Omega}\Prob_x^b(\tau_D>s)
 \le \exp\!\left(C_R b-c_{R,\delta}(s-1)b^{-1}e^{-\delta b}\right).
\end{equation}
If $D_i$ is compactly contained in an open $G_i\subset\Omega$ with
$D\cap G_i=\varnothing$ and $\sup_{x\in G_i}U(x)<\delta$, and $H_D\phi=\ell\phi$
with $0\le\ell/b\le1$, then for $a\in\R$ and all sufficiently large $b$,
\begin{equation}\label{eq:corepoint}
 \sup_{x_0\in D_i}|\phi(x_0)-a|
 \le C b^{d/2} e^{\delta b/2}\|\phi-a\|_{L^2(G_i,\mu_b)}
          +C(\ell/b)|a| .
\end{equation}
The constants in these bounds are independent of $b$.
\end{lemma}

\begin{proof}
We divide the proof into several steps.

\noindent\textbf{Step 1. Compactness of the resolvent.}\enspace
For fixed $b$, the weight is bounded above and below by positive
constants. To see compactness,
extend $u\in H^1(\Omega)$ by radial reflection across $\partial\Omega$
and multiply by a smooth cutoff supported in a larger cube $Q$. The
extension $Eu$ satisfies $\|Eu\|_{H^1(Q)}\le C_R\|u\|_{H^1(\Omega)}$
and vanishes near $\partial Q$. For its periodic Fourier coefficients
with respect to an orthonormal basis, Parseval's identity gives
\[
 \sum_{n\in\mathbb Z^d:\,|n|>N}\left|\widehat{Eu}(n)\right|^2
 \le C_Q N^{-2}\|\nabla Eu\|_{L^2(Q)}^2.
\]
The projections onto $|n|\le N$ have finite rank, so bounded sets in
$H^1(\Omega)$ are relatively compact in $L^2(\Omega)$. The equivalence
of the weighted and unweighted norms for fixed $b$ gives compact
resolvent for $H_D$.

\noindent\textbf{Step 2. Stochastic representation for smooth functions.}\enspace
We first construct the normally reflected process. Let $\mathbf n(x)=x/R$
be the outward unit normal at $x\in\partial\Omega$. For any $r>0$ and
$y\in\overline\Omega$,
\[
 |y-(x+r\mathbf n(x))|\ge R+r-|y|\ge r .
\]
Thus the exterior tangent ball condition \textup{(A)} of
\cite[Section~2]{Slominski1993} holds with any fixed radius $r>0$.
The inward normal $-\mathbf n(x)$ is unique by smoothness of the sphere.
For $y\in\partial\Omega$ with $|y-x|<R$, the vector $-\mathbf n(x)$ satisfies
\[
 (-\mathbf n(x))\cdot(-\mathbf n(y))
 =1-\frac{|x-y|^2}{2R^2}\ge\frac12 ,
\]
which verifies condition \textup{(B)} of \cite[Section~2]{Slominski1993} with patch radius $R$ and lower
bound $1/2$. Let $L_R=\sup_{y\in\overline\Omega}\|\nabla^2 U(y)\|_{\rm op}$.
Convexity of $\overline\Omega$ gives
$|\nabla U(y)-\nabla U(z)|\le L_R|y-z|$ for $y,z\in\overline\Omega$,
and $\sup_{y\in\overline\Omega}|\nabla U(y)|<\infty$ by compactness.

For a start at absolute time $t$ from $x\in\overline\Omega$, take
$\sigma(v)=\sqrt{2/\beta(v)}$ for the cooling diffusion or $\sigma(v)=\sqrt{2/b}$
for the frozen diffusion. Define $M_u^{(t)}=\int_t^{t+u}\sigma(v)\,\mathrm dW_v$.
For every finite $u$, $\Exp\left[\left|M_u^{(t)}\right|^2\right]=d\int_t^{t+u}\sigma(v)^2\dd v<\infty$
by It\^o's isometry and the positivity and continuity of $\beta$.
In the notation of \cite[Theorem~5]{Slominski1993}, take
$H_u=x+M_u^{(t)}$, $Z_u=u e_1$ and $f(y)=-\nabla U(y)e_1^\top$,
where $e_1$ is the first coordinate vector. Both $H$ and $Z$ are continuous
semimartingales, so their jumps vanish, and $f$ is bounded and Lipschitz
on $\overline\Omega$ by the preceding estimates. The theorem yields the
pathwise unique strong solution of
\begin{equation}\label{eq:reflected-sde}
 X_{t+u}=x-\int_t^{t+u}\nabla U(X_v)\dd v+M_u^{(t)}
           -\int_t^{t+u}\mathbf n(X_v)\dd\ell_v^\partial ,
\end{equation}
where $\ell^\partial$ is continuous and nondecreasing and increases only
when $X_v\in\partial\Omega$.

If $T\ge t$ is a finite stopping time, subtracting \eqref{eq:reflected-sde}
at $T$ from the same equation at $T+u$ gives the reflected equation starting
from $X_T$, with local time $\ell_{T+u}^\partial-\ell_T^\partial$
and noise $M_u^{(T)}$. The Brownian strong Markov property gives a
Brownian motion $\widetilde W_u=W_{T+u}-W_T$ independent of $\cF_T$.
Since $\sigma$ is $C^1$, integration by parts gives
\[
 M_u^{(T)}=\sigma(T+u)\widetilde W_u
             -\int_0^u \sigma'(T+v)\widetilde W_v\dd v .
\]
The restarted noise is thus a measurable function of $T$ and $\widetilde W$.
Using the measurable solution map of
\cite[equation~(45) in the proof of Theorem~5]{Slominski1993}
and pathwise uniqueness in \eqref{eq:reflected-sde}, we obtain
\[
 \Exp\!\left[g\left(T+u,X_{T+u}\right)\mid\cF_T\right]=(P_u g)(T,X_T),
 \qquad
 (P_u g)(r,y):=\Exp^R_{r,y}\!\left[g\left(r+u,X_{r+u}\right)\right],
\]
for bounded Borel $g$ on $[0,\infty)\times\overline\Omega$. Here
$\Exp^R_{r,y}$ uses the schedule defining $\sigma$, with $\beta\equiv b$
in the frozen case. This proves the strong Markov property of the pair
consisting of absolute time and position.

To prove \eqref{eq:probsemi} at frozen inverse temperature $b$, first take
$f\in C^\infty(\overline{\Omega\setminus D})$ with
$f|_{\partial D}=0$ and $\partial_{\mathbf n}f|_{\partial\Omega}=0$.
For $g\in\mathcal V_D$ the boundary term in Green's formula is
\[
 b^{-1}\int_{\partial(\Omega\setminus D)}g\,\partial_{\mathbf n}f\,e^{-bU}\dd S=0,
\]
since $g$ has zero trace on $\partial D$ and $\partial_{\mathbf n}f=0$
on $\partial\Omega$. Thus
$f\in\operatorname{Dom}(H_D)$ and $H_D f=-b^{-1}\Delta f+\nabla U\cdot\nabla f$.
Fix $0<\varepsilon<s$ and
let $v(r)=e^{-(s-r)H_D}f$ for $0\le r\le s-\varepsilon$.
Let $(\lambda_n,\psi_n)_{n\ge1}$ be the eigenvalues and an orthonormal
eigenbasis of $H_D$. The spectral theorem for self-adjoint operators
\cite[Theorem~3.6]{Teschl2014} gives, for $j\ge0$ an integer,
\begin{equation}\label{eq:spectral-powers}
 \left\|H_D^j v(r)\right\|_2^2
 =\sum_{n=1}^\infty \lambda_n^{2j}e^{-2(s-r)\lambda_n}
             |\langle\psi_n,f\rangle|^2
 \le \sup_{\lambda\ge0}\left(\lambda^{2j}e^{-2\varepsilon\lambda}\right)\|f\|_2^2 .
\end{equation}
We record the dependence of elliptic regularity on $b$ for use in
\eqref{eq:smoothing}. Write $O=\Omega\setminus D$, $M_R=\max_{\overline\Omega}U$,
and use Lebesgue measure in the $H^k(O)$ norms. For
$w\in\operatorname{Dom}(H_D)$ the form identity gives
\[
 \|w\|_{H^1(O)}^2\le e^{bM_R}
       \left(\|w\|_2^2+b\langle w,H_Dw\rangle\right).
\]
Testing the form with $e^{bU}g$, $g\in\mathcal V_D$, gives the weak
equation $-\Delta w=b(H_Dw-\nabla U\cdot\nabla w)$ with homogeneous
Dirichlet data on $\partial D$ and homogeneous Neumann data on
$\partial\Omega$. These boundaries are disjoint smooth components.
The mixed-boundary estimate \cite[Theorem~4.14]{AmmannGrosseNistor2019}
and the bounded derivatives of $U$ on $\overline\Omega$ give, for $j\ge0$,
\[
 \|w\|_{H^{j+2}(O)}
 \le C_{R,j}(1+b)\left(\|H_Dw\|_{H^j(O)}+\|w\|_{H^{j+1}(O)}\right)
\]
whenever the right side is finite. Applying this inequality inductively
to $w$ and $H_Dw$, starting with the form identity, yields
\begin{equation}\label{eq:graph-sobolev}
 \|w\|_{H^k(O)}\le C_{R,k}(1+b)^k e^{bM_R/2}
            \sum_{j=0}^{k}\left\|H_D^j w\right\|_2,\qquad
 w\in\operatorname{Dom}\left(H_D^k\right),\quad k\ge1 .
\end{equation}
The constants may depend on the fixed cores. The same estimates applied
to time differences, with \eqref{eq:spectral-powers} and dominated
convergence in the spectral expansion, give continuity of $v$ and
$\partial_r v=H_Dv$ in each spatial $H^k$. For an integer $k>2+d/2$,
the Sobolev embedding theorem on the smooth bounded set $\Omega\setminus D$
\cite[Section~5.6.3, Theorem~6(ii)]{Evans2010} gives
$H^k(\Omega\setminus D)\hookrightarrow C^2(\overline{\Omega\setminus D})$.
Thus $v$ is $C^{1,2}$ up to the spatial boundary and satisfies
\[
\partial_r v+b^{-1}\Delta v-\nabla U\cdot\nabla v=0,
\]
with
$v|_{\partial D}=0$ and $\partial_{\mathbf n}v|_{\partial\Omega}=0$.

Using the reflection term in \eqref{eq:reflected-sde}, for $x\notin D$
It\^o's formula up to $S_\varepsilon=(s-\varepsilon)\wedge\tau_D$ gives
\[
 v\left(S_\varepsilon,X_{S_\varepsilon}\right)-v(0,x)
 =\sqrt{\frac{2}{b}}\int_0^{S_\varepsilon}\nabla v(r,X_r)\cdot\mathrm dW_r
 -\int_0^{S_\varepsilon}\partial_{\mathbf n}v(r,X_r)\dd\ell^\partial_r .
\]
The local-time integral vanishes because $\ell^\partial$ increases only on
$\partial\Omega$, where $\partial_{\mathbf n}v=0$. The stochastic integral
has mean zero since $\nabla v$ is bounded up to $s-\varepsilon$. Thus
\[
 v(0,x)=\Exp_x^b\!\left[\left(e^{-\varepsilon H_D}f\right)(X_{s-\varepsilon})
                             \one_{\{\tau_D>s-\varepsilon\}}\right].
\]
The killed semigroup $T_s=e^{-sH_D}$ is sub-Markovian. Indeed, for
$0\le g\le1$ and $\alpha>0$, the resolvent $(I+\alpha H_D)^{-1}g$
minimizes $\|w-g\|_2^2+\alpha\cE_b(w)$ on $\mathcal V_D$. Truncation
to $[0,1]$ decreases both terms, so this minimizer lies in $[0,1]$.
The spectral theorem gives $(I+sH_D/n)^{-n}g\to T_sg$ in $L^2(\mu_b)$.
Thus $T_s$ preserves positivity and $T_s\one\le\one$, where $\one$
is the constant one on $O$. It follows that $T_s$ contracts $L^\infty$. Integrating
$\frac{\mathrm d}{\mathrm dr}T_r f=-T_r H_D f$ in $L^2(\mu_b)$ and using this contraction gives
\[
 \left\|e^{-\varepsilon H_D}f-f\right\|_\infty
 =\left\|\int_0^\varepsilon e^{-rH_D}H_Df\,\dd r\right\|_\infty
 \le\varepsilon\|H_Df\|_\infty .
\]
By spatial continuity this bound holds pointwise. As $\varepsilon\downarrow0$,
path continuity gives $f(X_{s-\varepsilon})\to f(X_s)$ on $\{\tau_D\ge s\}$,
and $f(X_s)=0$ if $\tau_D=s$. Bounded convergence theorem proves \eqref{eq:probsemi}
for these test functions.

\noindent\textbf{Step 3. Smoothing and the transition density.}\enspace
For an integer $k>d/2$, apply the Sobolev embedding theorem and
\eqref{eq:graph-sobolev} to $w=e^{-sH_D}f$, $f\in L^2(\mu_b)$. By
\eqref{eq:spectral-powers} at a fixed positive time,
\[
 \left\|e^{-sH_D}f\right\|_\infty
 \le C_{R,k}(1+b)^k e^{bM_R/2}
       \sum_{j=0}^k\sup_{\lambda\ge0}
                  \left(\lambda^j e^{-s\lambda}\right)\|f\|_2 .
\]
For $s=1$ the polynomial in $b\ge1$ is absorbed into $e^{C_R b}$,
which proves \eqref{eq:smoothing}. For each $s>0$ the same argument
gives a continuous representative on $\overline O$ for every $f\in L^2(\mu_b)$.
For fixed $s>0$ and $x\in\overline\Omega\setminus D$, evaluation of
$e^{-sH_D}f$ at $x$ is a bounded linear functional on $L^2(\mu_b)$.
The Riesz representation theorem for Hilbert spaces gives
$h_{s,x}\in L^2(O,\mu_b)$ such that
\[
 (e^{-sH_D}f)(x)=\int_O f(y)h_{s,x}(y)\,\mu_b(\mathrm dy)
 \qquad(f\in L^2(O,\mu_b)).
\]
For Borel $A\subset\overline O$, define
\[
 \nu_{s,x}(A)=\int_{A\cap O}h_{s,x}(y)\,\mu_b(\mathrm dy),
 \qquad
 \kappa_{s,x}(A)=\Prob_x^b(X_s\in A,\ \tau_D>s).
\]
The Cauchy--Schwarz inequality gives
$\int_O |h_{s,x}|\dd\mu_b\le\mu_b(O)^{1/2}\|h_{s,x}\|_2<\infty$.
Thus $\nu_{s,x}$ is a finite signed measure and $\kappa_{s,x}$ is a
subprobability measure. By \eqref{eq:probsemi} for the smooth tests of
Step~2, the integrals of those tests against the two measures agree.

Let $f\in C(\overline O)$ with $f|_{\partial D}=0$ and let $\omega_f$
be its modulus of continuity on $\overline O$. By the Stone--Weierstrass
theorem, since polynomials contain the constants and separate points of
$\overline O$, choose a polynomial $p_\varepsilon$ with
$\|p_\varepsilon-f\|_\infty\le\varepsilon$. Take $0<2\varepsilon<R$ small
enough that the collar $R-|y|<2\varepsilon$ in $\overline\Omega$ is
disjoint from the $2\varepsilon$-neighborhood of $D$.
Let $\theta_\varepsilon$ be a smooth cutoff in $[0,1]$ equal to one for
$R-|y|\le\varepsilon$ and zero for
$R-|y|\ge2\varepsilon$. In this collar let $\pi(y):=Ry/|y|$ and set
\[
 q_\varepsilon(y)
 :=(1-\theta_\varepsilon(y))p_\varepsilon(y)
   +\theta_\varepsilon(y)p_\varepsilon(\pi(y)),
\]
with $q_\varepsilon:=p_\varepsilon$ elsewhere. Then $q_\varepsilon$
is constant along normals near $\partial\Omega$ and
$\|q_\varepsilon-f\|_\infty\le\varepsilon+\omega_f(2\varepsilon)$
because $|\pi(y)-y|\le2\varepsilon$ on the collar. When $D\ne\varnothing$,
let $\chi_\varepsilon$ be the convolution of
$\one_{\{\dist(\cdot,D)>3\varepsilon/2\}}$ with a nonnegative smooth
mollifier of integral one supported in $B(0,\varepsilon/4)$.
Then $\chi_\varepsilon=0$ at distance at most $\varepsilon$ from $D$
and $\chi_\varepsilon=1$ at distance at least $2\varepsilon$. For $D=\varnothing$
take $\chi_\varepsilon=1$. The functions $g_\varepsilon=\chi_\varepsilon q_\varepsilon$
vanish on $\partial D$ and satisfy $\partial_{\mathbf n}g_\varepsilon=0$
on $\partial\Omega$. Where $\chi_\varepsilon\ne1$, the nearest point in
$D$ to $y\in\overline O$ lies in $\partial D$, so $|f(y)|\le\omega_f(2\varepsilon)$.
Consequently,
\[
 \|g_\varepsilon-f\|_\infty
 \le\|q_\varepsilon-f\|_\infty
       +\|(1-\chi_\varepsilon)f\|_\infty
 \le\varepsilon+2\omega_f(2\varepsilon)\longrightarrow0 .
\]
Finiteness of $\nu_{s,x}$ and $\kappa_{s,x}$ now gives equality of their
integrals for all such $f$.

Both measures give zero mass to $\partial D$, since
$O\cap\partial D=\varnothing$ and $\{\tau_D>s\}$ excludes $X_s\in D$.
For every nonempty closed $F\subset\overline O$, the functions
\[
 f_n(y)=\left(1-n\dist(y,F)\right)_+\,\min\left\{1,n\dist(y,\partial D)\right\},
 \qquad n\ge1,
\]
with the second factor set to one if $D=\varnothing$, vanish on $\partial D$
and converge pointwise to $\one_{F\setminus\partial D}$. By the bounded
convergence theorem, $\nu_{s,x}(F)=\kappa_{s,x}(F)$. The closed sets are
closed under finite intersections and generate the Borel $\sigma$-algebra
on $\overline O$, so the $\pi$--$\lambda$ theorem yields
$\nu_{s,x}=\kappa_{s,x}$ on all Borel sets. This identifies $h_{s,x}$ as
the killed transition density and proves the pointwise version of
\eqref{eq:probsemi} for bounded Borel functions.

\noindent\textbf{Step 4. Hitting the union of the cores.}\enspace
Assume \ref{hyp:anchor} at tolerance $\delta$ and kill on
$D=\bigcup_{i\in\mathcal I}D_i$. For $f\in\mathcal V_D$, the inclusion
$J_i\subset D_i^\circ\subset D$ and the zero extension give
\[
 a_i(f)=|J_i|^{-1}\int_{J_i}f(x)\dd x=0\quad(i\in\mathcal I),
\]
and
\[
 \|f\|_2^2=\sum_{i\in\mathcal I}\int_{E_i}|f-a_i(f)|^2\dd\mu_b
 \le C_{R,\delta}b e^{\delta b}\cE_b(f),
\]
by \eqref{eq:anchor}. The Rayleigh quotient therefore bounds the spectrum
of $H_D$ below by $(C_{R,\delta}b e^{\delta b})^{-1}$. For $s\ge2$,
\eqref{eq:probsemi}, \eqref{eq:smoothing} and the spectral theorem give
\[
 \left\|e^{-sH_D}\one_{\Omega\setminus D}\right\|_\infty
 \le e^{C_R b} e^{-(s-1)/(C_{R,\delta}b e^{\delta b})}
                 \left\|\one_{\Omega\setminus D}\right\|_2 .
\]
Since $\|\one_{\Omega\setminus D}\|_2\le|\Omega|^{1/2}$ and $\tau_D=0$
for $x\in D$, this proves \eqref{eq:both} after increasing $C_R$.

\noindent\textbf{Step 5. Pointwise eigenfunction estimate on a core.}\enspace
Suppose $D\cap G_i=\varnothing$ and $H_D\phi=\ell\phi$ with
$0\le\ell/b\le1$. On $G_i$ the eigenvalue equation reads
\begin{equation}\label{eq:core-eigenvalue}
 -b^{-1}\Delta\phi(x)+\nabla U(x)\cdot\nabla\phi(x)=\ell\phi(x),
 \qquad x\in G_i .
\end{equation}
For $x_0\in D_i$ and $a\in\R$, let $g(v):=\phi(x_0+v/b)-a$ on $B(0,2)$.
For $2/b<\dist(D_i,G_i^c)$ we have $B(x_0,2/b)\subset G_i$.
At $x=x_0+v/b$, the chain rule gives $\nabla\phi(x)=b\nabla_v g(v)$
and $\Delta\phi(x)=b^2\Delta_v g(v)$. Substituting into
\eqref{eq:core-eigenvalue} and dividing by $b$ gives
\begin{equation}\label{eq:local}
 -\Delta_v g+\nabla U(x_0+v/b)\cdot\nabla_v g=(\ell/b)(g+a).
\end{equation}
We give details of the estimate needed from \eqref{eq:local}. Set
$\alpha_b:=\ell/b\le1$. Testing with $\chi^2g$, for a cutoff supported in
$B(0,2)$ and equal to one on $B(0,3/2)$, integrating by parts and using
$2|uv|\le \epsilon u^2+\epsilon^{-1}v^2$ gives
\begin{equation}\label{eq:core-H1}
 \int_{B(0,3/2)}|\nabla g|^2\dd v
 \le C\left(\int_{B(0,2)}|g|^2\dd v+\alpha_b^2 a^2\right).
\end{equation}
For $1\le r'<r\le3/2$, take a smooth cutoff $\chi$ supported in $B(0,r)$
and equal to one on $B(0,r')$. By Plancherel's theorem and
$(1+|\xi|^2)^{(k+2)/2}\le C_k\left[1+|\xi|^2(1+|\xi|^2)^{k/2}\right]$ for integers $k\ge0$,
\[
 \|\chi g\|_{H^{k+2}(\R^d)}
 \le C_k\left(\|\Delta(\chi g)\|_{H^k(\R^d)}+\|\chi g\|_{L^2(\R^d)}\right).
\]
Together with \eqref{eq:local}, this yields
\begin{equation}\label{eq:core-bootstrap}
 \|g\|_{H^{k+2}(B(0,r'))}
 \le C\left(\|g\|_{H^{k+1}(B(0,r))}+\alpha_b|a|\right).
\end{equation}
Let $m:=\lfloor d/2\rfloor+1$ and $r_j:=3/2-(j-1)/(2(m-1))$ for
$1\le j\le m$. The coefficient derivatives in \eqref{eq:local} of orders
up to $m$ are bounded uniformly for $x_0\in D_i$ and $b\ge1$ with
$B(x_0,2/b)\subset G_i$. Starting with \eqref{eq:core-H1}, apply
\eqref{eq:core-bootstrap} with $k=j-1$, $r=r_j$, $r'=r_{j+1}$ for
$1\le j<m$. Since $r_m=1$ and $m>d/2$, the Sobolev embedding theorem
\cite[Section~5.6.3, Theorem~6(ii)]{Evans2010} gives
\[
 |g(0)|\le\|g\|_{C^0(\overline{B(0,1)})}
 \le C_d\|g\|_{H^m(B(0,1))}
 \le C\left(\|g\|_{L^2(B(0,2))}+\alpha_b|a|\right).
\]
Finally $U<\delta$ on $B(x_0,2/b)\subset G_i$, so
\[
 \|g\|_{L^2(B(0,2))}^2
 = b^d\int_{B(x_0,2/b)}|\phi(y)-a|^2\dd y
 \le b^d e^{\delta b}\|\phi-a\|_{L^2(G_i,\mu_b)}^2 .
\]
Taking the supremum over $x_0\in D_i$ proves \eqref{eq:corepoint}.
\end{proof}

\subsection{Confinement in Euclidean space}\label{sub:local}

In the proof of Lemma~\ref{lem:transfer}, the bound on late excursions
localizes \eqref{eq:sde} to a ball over the final comparison interval.
The joint proof of Theorems~\ref{thm:objective} and~\ref{thm:discrete}
then uses \eqref{eq:transfer} to transfer the frozen terminal loss estimates.
For Theorem~\ref{thm:general} the comparison from a core must extend over
all future times. Both confinement bounds follow from a radial Lyapunov function.

\begin{lemma}[Confinement in Euclidean space]\label{lem:confine}
Under \ref{hyp:tail} and \eqref{eq:coolgeneral}, \eqref{eq:sde} has a global
strong solution with $\sup_{v\ge0}|X_v|<\infty$ almost surely from every
deterministic initial point. For every fixed compact set $K$ and $m>0$, one can
choose a finite $R$ such that
\begin{equation}\label{eq:lateescape}
 \sup_{x\in K}\Prob_{t,x}\left(\sup_{v\ge t}|X_v|\ge R\right)=\mathcal O_m(t^{-m})
 \qquad(t\to\infty).
\end{equation}
\end{lemma}

\begin{proof}
Since $U\in C^\infty(\R^d)$, the drift $-\nabla U$ in \eqref{eq:sde}
is Lipschitz on every ball. The deterministic diffusion coefficient
$\sqrt{2/\beta(v)}\,I_d$ is continuous and bounded on each compact time
interval because $\beta$ is continuous and positive. These conditions give
a pathwise unique local strong solution. Its infinitesimal generator
$\mathcal L_v=(\beta(v))^{-1}\Delta-\nabla U\cdot\nabla$ satisfies
\[
 \mathcal L_v\left(1+|x|^2\right)=\frac{2d}{\beta(v)}-2x\cdot\nabla U(x)\le C,
\]
by \ref{hyp:tail}, with $C=C_T$ for $0\le v\le T$. For $N>|X_0|$
let $\tau_N:=\inf\{v\ge0:|X_v|\ge N\}$. The stopped stochastic integral
in It\^o's formula has mean zero, and $|X_{\tau_N}|=N$ on $\{\tau_N\le T\}$.
Hence
\[
 \left(1+N^2\right)\Prob(\tau_N\le T)
 \le \Exp\left[1+|X_{T\wedge\tau_N}|^2\right]
 \le 1+|X_0|^2+C_T T .
\]
Dividing by $1+N^2$ and letting $N\to\infty$ proves nonexplosion.

Choose $0<\theta<a_0/4$ and write $F(v,x)=e^{\theta\beta(v)|x|^2}$.
For all sufficiently large $v$ the function $\beta(v)$ is increasing and
$\beta'(v)/\beta(v)\to0$. We have
\begin{equation}\label{eq:lyap}
 \frac{(\partial_v+\mathcal L_v)F}{F}
  =\theta\beta'(v)|x|^2+2d\theta+
    4\theta^2\beta(v)|x|^2-2\theta\beta(v)x\cdot\nabla U(x).
\end{equation}
By \ref{hyp:tail} the right-hand side of \eqref{eq:lyap} is at most
$-1$ outside a sufficiently large $B(0,R_0)$, for all sufficiently large $v$.
Increase $R_0$ to contain $K$. On its closure the positive part of
\eqref{eq:lyap} is at most $C(1+\beta(v))$, so globally
\[
 \left(\partial_v+\mathcal L_v+1\right)F(v,x)\le
 G(v):=C(1+\beta(v))e^{\theta\beta(v)R_0^2}.
\]
For a deterministic start $(s,x)$ with $s$ sufficiently large, It\^o's
formula for $e^v F(v,X_v)$, stopped on large balls, followed by Fatou's
lemma and the monotonicity of $G$, gives
\begin{equation}\label{eq:moment}
 \Exp_{s,x}[F(v,X_v)]\le e^{-(v-s)}F(s,x)
              +\int_s^v e^{-(v-w)}G(w)\dd w
 \le e^{-(v-s)}F(s,x)+G(v).
\end{equation}
For $n\ge\lfloor s\rfloor$, let $l_n:=\max(n,s)$ and
$\tau_n:=(n+1)\wedge\inf\{v\ge l_n:|X_v|\ge R\}$. Applying It\^o's
formula up to $\tau_n$ and using \eqref{eq:moment}, nonnegativity and the bound on
$(\partial_v+\mathcal L_v)F$ gives, for $R>R_0$,
\begin{align}
 \Prob_{s,x}\!\left(\sup_{l_n\le v\le n+1}|X_v|\ge R\right)
 &\le e^{-\theta\beta(l_n)R^2}
     \left(e^{-(l_n-s)}F(s,x)+2G(n+1)\right).
 \label{eq:unit}
\end{align}
Let $A_n(R):=\left\{\sup_{l_n\le v\le n+1}|X_v|\ge R\right\}$ and
$\alpha_R:=\theta\left(R^2-R_0^2\right)/E$. On $[n,n+1]$, \eqref{eq:coolgeneral} gives
$\beta(v)=E^{-1}\log n+\mathcal O(\log\log n)$ and
$\beta(n+1)-\beta(l_n)=\mathcal O(1/n)$, uniformly in $l_n\in[n,n+1]$.
Thus the term involving $G$ in \eqref{eq:unit} satisfies
\begin{align*}
 e^{-\theta\beta(l_n)R^2}G(n+1)
 &=C(1+\beta(n+1))
   e^{-\theta(R^2-R_0^2)\beta(l_n)+\theta R_0^2(\beta(n+1)-\beta(l_n))}\\
 &\le \exp\left\{-\alpha_R\log n+\mathcal O_R(\log\log n)\right\}.
\end{align*}
For fixed $(s,x)$ the other term in \eqref{eq:unit} is bounded by
$F(s,x)e^{-\theta R^2\beta(l_n)}\le C_{s,x}n^{-\alpha_R+o(1)}$.
Choose $\alpha_R>2$. Then \eqref{eq:unit} gives
$\sum_{n=\lfloor s\rfloor}^\infty\Prob_{s,x}(A_n(R))<\infty$.
For integers $M\ge\lceil s\rceil$ the union bound gives
\[
 \Prob_{s,x}\!\left(\bigcup_{n=M}^{\infty} A_n(R)\right)
 \le\sum_{n=M}^{\infty}\Prob_{s,x}(A_n(R))\longrightarrow0 .
\]
The events on the left decrease with $M$. Hence almost surely there is a
finite integer $N\ge\lceil s\rceil$ such that $|X_v|<R$ on every
$[n,n+1]$ with $n\ge N$. By continuity on $[s,N]$,
\[
\sup_{v\ge s}|X_v|\le\max\left\{R,\max_{s\le v\le N}|X_v|\right\}<\infty,
\qquad\text{almost surely.}
\]
For an earlier start, condition at a fixed $s$ for which \eqref{eq:unit}
holds. The Markov property gives the same conclusion on $[s,\infty)$,
and continuity of $v\mapsto X_v$ gives $\sup_{0\le v\le s}|X_v|<\infty$
almost surely for a start at time zero.

For $x\in K\subset\overline B(0,R_0)$, monotonicity gives
$F(s,x)\le e^{\theta\beta(l_n)R_0^2}$ whenever $l_n\ge s$.
Substituting this bound and the estimate for $G(n+1)$ into \eqref{eq:unit}
gives, for all sufficiently large $s$ and every $n\ge\lfloor s\rfloor$,
\[
 \sup_{x\in K}\Prob_{s,x}(A_n(R))
 \le e^{-\theta(R^2-R_0^2)\beta(l_n)}
       +2e^{-\theta R^2\beta(l_n)}G(n+1)
 \le \exp\!\left(-\alpha_R\log n+C_R\log\log n\right).
\]
Given $m>0$, choose $R'>R_0$ so that $\alpha_{R'}>m+2$ and take
$R=R'+1$. A path with $\sup_{v\ge s}|X_v|\ge R$ exceeds $R'$ on at
least one unit interval. A union bound gives
\[
 \sup_{x\in K}\Prob_{s,x}\!\left(\sup_{v\ge s}|X_v|\ge R\right)
 \le C_R\sum_{n=\lfloor s\rfloor}^\infty n^{-(m+2)}
 \le C_R\int_{\lfloor s\rfloor-1}^\infty u^{-(m+2)}\dd u
 =\mathcal O_m\left(s^{-(m+1)}\right),
\]
which implies \eqref{eq:lateescape}.
\end{proof}

\section{Proofs of the Finite-Well Selection and Terminal Loss Estimates}\label{sub:objectiveproof}

\subsection{Terminal energy at fixed temperature}\label{sub:terminal}
Let $U$ satisfy \ref{hyp:objective}. Write $P_v^b$ for the semigroup
of the normally reflected frozen diffusion on $\Omega=B(0,R)$ with no
killing. It has invariant measure $\mu_b(\mathrm dx)=e^{-bU(x)}\dd x$
up to normalization. Its Dirichlet form is $\cE_b$ from
\eqref{eq:anchor}. Long windows compared with relaxation inside the wells
suffice for the following estimates, even when their length is short
compared with a crossing time.

\begin{proposition}[Frozen terminal energy]\label{prop:terminal}
Under \ref{hyp:objective}, fix $u,p,\sigma>0$. For each sufficiently large $R$, uniformly in
$x\in\overline\Omega$ and $v\ge e^{\sigma b}$, as $b\to\infty$,
\begin{equation}\label{eq:frozenenergy}
 b^{-1}\log P_v^b\one_{\{U>u\}}(x)\le -u+o(1),\qquad
 P_v^b U^p(x)\asymp b^{-p}.
\end{equation}
If $u$ is accessible at cost $u$, then
\[
 \lim_{b\to\infty}\ \sup_{x\in\overline\Omega,v\ge e^{\sigma b}}
 \left|b^{-1}\log\left(P_v^b\one_{\{U>u\}}(x)\right)+u\right|=0 .
\]

For each such $R$ there are constants $c,C>0$ such that, for all sufficiently large $b$,
every bounded Borel function $f$ on $\overline\Omega$ with
$\int_{E_i} f\dd\mu_b=0$ for $i\in\mathcal I$ satisfies
\begin{equation}\label{eq:centeredfrozen}
 \sup_{v\ge e^{\sigma b}/2}\left\|P_v^b f\right\|_\infty
 \le C e^{-cb}\|f\|_{L^2(\mu_b)} .
\end{equation}
The constants may depend on $R,\sigma$ and the potential and are
independent of $b,v,f$.
\end{proposition}

\begin{proof}
We divide the proof into several steps.

\noindent\textbf{Step 1. Separation of the first $n$ Neumann eigenvalues.}\enspace
Write $n=|\mathcal I|$. Choose $\chi_i\in C_c^\infty(\R^d)$ with
pairwise disjoint supports and $\chi_i=1$ on a neighborhood of $K_i$.
Their gradients are supported in a compact set disjoint from $U^{-1}(0)$.
Let $h_f>0$ be the minimum of $U$ on that set, take $R$ large enough
to contain all supports, and choose $0<\epsilon<\min(h_f,\sigma)/8$
small enough for \ref{hyp:objective}. Use \ref{hyp:anchor} at
$\delta=\epsilon$. Let $0=\ell_1\le\ell_2\le\cdots$ be the Neumann
eigenvalues and let $\psi_1,\ldots,\psi_n$ be orthonormal real
eigenfunctions for the first $n$ eigenvalues in $L^2(\mu_b)$.
For $1\le j\le n$, the spectral theorem for $H_\varnothing$ gives
\begin{equation}\label{eq:neumann-eigenfunction}
 H_\varnothing\psi_j=\ell_j\psi_j,\qquad
 P_v^b\psi_j=e^{-v\ell_j}\psi_j\qquad(v\ge0).
\end{equation}
We claim that
\begin{equation}\label{eq:neugap}
 \ell_n\le C b^{d/2}e^{-h_f b},\qquad
 \ell_{n+1}\ge \left(C b e^{\epsilon b}\right)^{-1}.
\end{equation}
Indeed let $f:=\sum_{i\in\mathcal I}\xi_i\chi_i$ and choose $z_i\in K_i$.
Since $U(z_i)=0$ and $\nabla U(z_i)=0$, Taylor's formula gives
$U(x)\le C|x-z_i|^2$ near $z_i$. For large $b$ the balls
$B_{i,b}:=B\left(z_i,b^{-1/2}\right)$ are disjoint, with $f=\xi_i$ and $bU\le C$
on $B_{i,b}$. Integrating $|f(x)|^2e^{-bU(x)}$ on these balls gives
\begin{align*}
 \|f\|_2^2
 =\int_\Omega |f(x)|^2 e^{-bU(x)}\dd x
 \ge\sum_{i\in\mathcal I}|\xi_i|^2\int_{B_{i,b}} e^{-bU(x)}\dd x
 \ge e^{-C}|B(0,1)|\,b^{-d/2}\sum_{i\in\mathcal I}|\xi_i|^2 .
\end{align*}
The gradients of the $\chi_i$ have disjoint supports on which $U\ge h_f$, so
\[
 \cE_b(f)
 =b^{-1}\sum_{i\in\mathcal I}|\xi_i|^2
          \int_\Omega|\nabla\chi_i(x)|^2 e^{-bU(x)}\dd x
 \le C b^{-1}e^{-h_f b}\sum_{i\in\mathcal I}|\xi_i|^2 .
\]
This $n$-dimensional trial space gives the upper bound in
\eqref{eq:neugap} by the min--max principle
\cite[Theorem~4.14]{Teschl2014}. For the lower bound let
$A:H^1(\Omega)\to\R^{\mathcal I}$ be the linear map
$Af=(a_i(f))_{i\in\mathcal I}$. On
$\ker A=\left\{f:\int_{J_i}f\dd x=0\text{ for every }i\right\}$,
\eqref{eq:anchor} reads
\[
 \|f\|_2^2=\sum_{i\in\mathcal I}\int_{E_i}|f-a_i(f)|^2\dd\mu_b
 \le Cb e^{\epsilon b}\cE_b(f).
\]
Since $H^1(\Omega)/\ker A$ is isomorphic to $\operatorname{im} A$,
$\operatorname{codim}\ker A=\operatorname{rank}A\le n$.
Every $(n+1)$-dimensional subspace $S$ of $H^1(\Omega)$ thus contains
some nonzero $f_S\in\ker A$. Applying the min--max principle again gives
\[
 \ell_{n+1}
 =\inf_{\dim S=n+1}\ \sup_{0\ne f\in S}\frac{\cE_b(f)}{\|f\|_2^2}
 \ge \left(Cb e^{\epsilon b}\right)^{-1},
\]
because the supremum for each $S$ is at least the quotient of $f_S$.

\noindent\textbf{Step 2. Bounds on the low eigenfunctions.}\enspace
For $1\le j\le n$ let $g_j:=\sum_{i\in\mathcal I}a_i(\psi_j)\one_{E_i}$.
The anchored inequality, \eqref{eq:neugap}, and $\|\psi_j\|_2=1$ give
\begin{equation}\label{eq:neulow}
 \begin{aligned}
  \|\psi_j-g_j\|_2 &\le C b^N e^{-(h_f-\epsilon)b/2},\\
  |a_i(\psi_j)| &\le \frac{1+\|\psi_j-g_j\|_2}{\sqrt{M_i(b)}}\le C b^N ,
 \end{aligned}
\end{equation}
where $N$ may increase between estimates. By \eqref{eq:corepoint} with
$\ell=\ell_j$, $a=a_i(\psi_j)$ and $\delta=\epsilon$,
\[
 \sup_{x\in D_i}\left|\psi_j(x)-a_i(\psi_j)\right|
 \le C b^{d/2}e^{\epsilon b/2}\|\psi_j-g_j\|_2
      + C(\ell_j/b)|a_i(\psi_j)|.
\]
To bound these eigenfunctions on the whole ball, let $\tau$ be the first hitting time of
$D=\bigcup_{i\in\mathcal I}D_i$ and let $w=e^{2\epsilon b}$.
For fixed $b$, \eqref{eq:neumann-eigenfunction} at $v=1$ and \eqref{eq:smoothing}
give $\|\psi_j\|_\infty\le e^{\ell_j+C_R b}\|\psi_j\|_2$.
By the Markov property, \eqref{eq:probsemi} with no killing, and
\eqref{eq:neumann-eigenfunction}, for $0\le r\le v$,
\[
 \Exp_x^b\left[e^{\ell_j v}\psi_j(X_v)\mid\cF_r\right]
 =e^{\ell_j v}\left(P_{v-r}^b\psi_j\right)(X_r)
 =e^{\ell_j r}\psi_j(X_r).
\]
Stopping this martingale at $\tau\wedge w$ and applying \eqref{eq:both}
with tolerance $\epsilon$ gives
\[
 \left|\psi_j(x)\right|\le e^{\ell_jw}\sup_{x\in D}\left|\psi_j(x)\right|
      +e^{\ell_jw}\|\psi_j\|_\infty
        \exp\left\{C_R b-c(w-1)b^{-1}e^{-\epsilon b}\right\}.
\]
By \eqref{eq:neugap}, $\ell_jw=o(1)$, while
$(w-1)b^{-1}e^{-\epsilon b}\sim e^{\epsilon b}/b$.
The coefficient of $\|\psi_j\|_\infty$ is therefore below $1/2$
for all large $b$. Taking the supremum over $x$ and using
\eqref{eq:neulow} and \eqref{eq:corepoint} gives
$\|\psi_j\|_\infty\le C b^N$.

\noindent\textbf{Step 3. Decay for functions centered on each well.}\enspace
Let $\Pi_n$ be the orthogonal projection onto
$\operatorname{span}\{\psi_1,\ldots,\psi_n\}$. The spectral theorem
\cite[Theorem~3.6]{Teschl2014} gives
\[
\left\|P_{v-1}^b(I-\Pi_n)f\right\|_2\le e^{-(v-1)\ell_{n+1}}\|f\|_2,\qquad\text{for $v\ge2$}.
\]
Applying \eqref{eq:smoothing} to this remainder yields
\begin{equation}\label{eq:neukernel}
 \left\|P_v^b f-\sum_{j=1}^ne^{-v\ell_j}\psi_j
          \langle\psi_j,f\rangle_{\mu_b}\right\|_\infty
 \le e^{C_R b-(v-1)\ell_{n+1}}\|f\|_2.
\end{equation}
For $v\ge e^{\sigma b}/2$ the remainder in \eqref{eq:neukernel} is
$\mathcal O_M\left(e^{-Mb}\right)\|f\|_2$ for every $M>0$ by \eqref{eq:neugap}.
If $f$ has zero integral on each $E_i$ under $\mu_b$, then
$\langle g_j,f\rangle_{\mu_b}=0$ for $1\le j\le n$. By the
Cauchy--Schwarz inequality, \eqref{eq:neulow} and \eqref{eq:neukernel},
\[
 \left\|P_v^b f\right\|_\infty
 \le \left(\sum_{j=1}^{n}\|\psi_j\|_\infty\|\psi_j-g_j\|_2
             +e^{C_R b-(v-1)\ell_{n+1}}\right)\|f\|_2
 \le C e^{-cb}\|f\|_2 .
\]
Here any $0<c<(h_f-\epsilon)/2$ absorbs the polynomial factors for all
large $b$. This proves \eqref{eq:centeredfrozen}.

\noindent\textbf{Step 4. Upper tail and two-sided moment bounds.}\enspace
For $f=\one_{\{U>u\}}$, its pairing with each $\psi_j$, $1\le j\le n$,
is at most $C b^N |\Omega|e^{-bu}$ in absolute value.
Thus, for all such $v$,
\begin{equation}\label{eq:frozenupper}
 \sup_{x\in\overline\Omega}P_v^b\one_{\{U>u\}}(x)
       \le C b^{2N} e^{-bu}+\mathcal O_M\left(e^{-Mb}\right).
\end{equation}

For the moments, let
\[
 m_{i,p}:=\frac{1}{M_i(b)}\int_{E_i}U^p\dd\mu_b .
\]
Since $y^p e^{-y/2}$ is bounded on $[0,\infty)$, \eqref{eq:masstail} gives
\[
 m_{i,p}\le C_p b^{-p}\frac{M_i(b/2)}{M_i(b)}\le C'_p b^{-p}.
\]
Let $c_i^-,c_i^+>0$ be lower and upper comparison constants in
\eqref{eq:masstail}. For each fixed $K>1$ and all sufficiently large $b$,
\[
 \frac{M_i(Kb)}{M_i(b)}
 \le \frac{c_i^+}{c_i^-}K^{-\lambda_i}
       \left(1+\frac{\log K}{\log b}\right)^{m_i-1}.
\]
The last factor tends to one as $b\to\infty$. Since $\mathcal I$ is
finite and each $\lambda_i>0$, fix $K$ with
$\max_{i\in\mathcal I}(c_i^+/c_i^-)K^{-\lambda_i}<1/4$.
Then $M_i(Kb)/M_i(b)\le1/4$ for every $i$ once $b$ is large enough.
Set $z:=(\log 2)/(K-1)$. On $bU\le z$ one has
$e^{-(K-1)bU}\ge1/2$, so
\[
 \frac{\mu_b(E_i\cap\{bU\le z\})}{M_i(b)}
 \le 2\frac{M_i(Kb)}{M_i(b)}\le\frac12,\qquad
 m_{i,p}\ge \frac12(z/b)^p .
\]
Let $f:=U^p-\sum_{i\in\mathcal I}m_{i,p}\one_{E_i}$. Its $\mu_b$-integral
on each $E_i$ is zero and $\|f\|_2\le C_{R,p}$. Thus \eqref{eq:centeredfrozen}
gives $r_b:=\sup_{v\ge e^{\sigma b}/2}\left\|P_v^b f\right\|_\infty=o(b^{-p})$.
For $x\in\overline\Omega$ and these $v$, \eqref{eq:probsemi} gives the weights
\[
 w_i(v,x):=\left(P_v^b\one_{E_i}\right)(x)=\Prob_x^b(X_v\in E_i)\ge0,\qquad
 \sum_{i\in\mathcal I}w_i(v,x)=1,
\]
since the transition law has a density and the $E_i$ partition $\Omega$ up to null sets.
Applying the linear semigroup $P_v^b$ to
$U^p=f+\sum_{i\in\mathcal I}m_{i,p}\one_{E_i}$ and using the definition
of $r_b$ gives
\[
 \min_{i\in\mathcal I}m_{i,p}-r_b
 \le P_v^b U^p(x)
 =\sum_{i\in\mathcal I}w_i(v,x)m_{i,p}+P_v^b f(x)
 \le\max_{i\in\mathcal I}m_{i,p}+r_b .
\]
Since $m_{i,p}\asymp b^{-p}$ for every $i$ and $r_b=o(b^{-p})$, this
proves the two-sided moment estimate $P_v^b U^p(x)\asymp b^{-p}$ in
\eqref{eq:frozenenergy}, uniformly in $x$ and $v\ge e^{\sigma b}$.

\noindent\textbf{Step 5. Matching lower bound at an accessible level.}\enspace
For the lower bound suppose $u$ is accessible at cost $u$. Fix
$0<\zeta<1$ and choose $G,T,\delta_{\rm end},\varphi_y$ from \eqref{eq:action}
with $\varepsilon=\zeta/2$.
Replacing $G$ by $G\cap\{U<1\}$ preserves all path estimates. For every $r\le T$, completing the square gives
\[
 U(\varphi_y(r))-U(y)
 =\frac14\int_0^r\left(\left|\dot\varphi_y+\nabla U(\varphi_y)\right|^2
                       -\left|\dot\varphi_y-\nabla U(\varphi_y)\right|^2\right)\dd s
 \le u+\zeta/2 .
\]
All paths lie in $\{U\le u+2\}$. Radial integration of \ref{hyp:tail} gives
\[
 U(r\omega)\ge U(R_*\omega)+\frac{a_0}{2}\left(r^2-R_*^2\right)
 \qquad(r\ge R_*,\ |\omega|=1).
\]
A sufficiently large ball therefore contains a fixed neighborhood of this
sublevel set, independently of $\zeta$.

Let $g_y:=\dot\varphi_y+\nabla U(\varphi_y)$ and let $X^y$ have the
additional deterministic drift $g_y$ under the controlled law. Choose
$r>0$ so that the $r$-neighborhood of $\{U\le u+2\}$ lies inside the
ball and $|U(z)-U(z')|<\delta_{\rm end}$ for points in this neighborhood with
$|z-z'|\le r$. Let $\tau$ be the first time $|X^y_s-\varphi_y(s)|\ge r$.
Reflection is inactive for $0\le s\le T\wedge\tau$. On this interval the
controlled diffusion and the path from \eqref{eq:action} satisfy
\begin{equation}\label{eq:controlled-path-pair}
 \begin{aligned}
 X_s^y &=y+\int_0^s [g_y(w)-\nabla U(X_w^y)]\dd w+\sqrt{2/b}\,W_s,\\
 \varphi_y(s)&=y+\int_0^s[g_y(w)-\nabla U(\varphi_y(w))]\dd w .
 \end{aligned}
\end{equation}
Subtracting the second line of \eqref{eq:controlled-path-pair} from the first gives
\begin{equation}\label{eq:controlled-path-error}
 X_s^y-\varphi_y(s)=\sqrt{2/b}\,W_s
    -\int_0^s\left(\nabla U(X_w^y)-\nabla U(\varphi_y(w))\right)\dd w .
\end{equation}
On the ball, $|\nabla U(x)-\nabla U(z)|\le L|x-z|$ with
$L=\sup_{\overline\Omega}\|\nabla^2 U\|_{\rm op}$. Gr\"onwall's inequality
applied to the running supremum in \eqref{eq:controlled-path-error} gives
\[
 \sup_{0\le s\le T\wedge\tau}\left|X^y_s-\varphi_y(s)\right|
 \le e^{LT}\sqrt{2/b}\sup_{0\le s\le T}|W_s|.
\]
Writing $\Prob_y^{\rm ctrl}$ for the controlled law, we obtain
\[
 \sup_{y\in G}\Prob_y^{\rm ctrl}(\tau\le T)
 \le\Prob\!\left(\sup_{0\le s\le T}|W_s|\ge r e^{-LT}\sqrt{b/2}\right)
 \longrightarrow0 .
\]
On $\{\tau>T\}$ the endpoint margin in \eqref{eq:action} gives $U(X^y_T)>u$.
By Girsanov's theorem, the log density for removing the added drift is
\[
 -M_y-\frac b4\int_0^T |g_y(s)|^2\dd s,\qquad
 M_y:=\sqrt{b/2}\int_0^T g_y(s)\cdot\mathrm dW_s .
\]
It\^o's isometry, \eqref{eq:action} and Chebyshev's inequality give
\begin{align*}
 \Exp_y^{\rm ctrl}\left[M_y^2\right]
 =\frac b2\int_0^T|g_y(s)|^2\dd s\le 2b(u+\zeta/2),
\end{align*}
and
\begin{align*}
 \sup_{y\in G}\Prob_y^{\rm ctrl}\left(|M_y|>b\zeta/2\right)
 \le \frac{4}{b^2\zeta^2}\sup_{y\in G}\Exp_y^{\rm ctrl}\left[M_y^2\right]
 \le\frac{8(u+\zeta/2)}{b\zeta^2}.
\end{align*}
On $\{\tau>T,\ |M_y|\le b\zeta/2\}$ the change of measure has density
at least $e^{-b(u+\zeta)}$. The two probability estimates therefore give
\[
 \inf_{y\in G}P_T^b\one_{\{U>u\}}(y)
       \ge (1-o(1))e^{-b(u+\zeta)} .
\]
Let $d_G:=\min_{x\in\overline\Omega\setminus G}U(x)>0$. For $v\ge e^{\sigma b}$
and sufficiently large $b$ we have $v-T\ge e^{\sigma b}/2$. Since
$\one_{\overline\Omega\setminus G}\le U/d_G$, the moment estimate in Step~4 gives
\[
 \inf_{x\in\overline\Omega}P_{v-T}^b\one_G(x)
 \ge 1-d_G^{-1}\sup_{x\in\overline\Omega}P_{v-T}^b U(x)
 \ge 1-C_G b^{-1}.
\]
By the semigroup property,
\[
 \inf_{x\in\overline\Omega}P_v^b\one_{\{U>u\}}(x)
 \ge \left(\inf_{x\in\overline\Omega}P_{v-T}^b\one_G(x)\right)
     \left(\inf_{y\in G}P_T^b\one_{\{U>u\}}(y)\right)
 \ge (1-o(1))e^{-b(u+\zeta)} .
\]
The bound is uniform in $v\ge e^{\sigma b}$. Taking logarithms, dividing
by $b$ and then letting $\zeta\downarrow0$ gives the required lower exponent.
\end{proof}

\subsection{Transfer to continuous and discrete annealing}\label{sub:transfer}
Both the terminal loss estimates and the passage estimates use the
following comparison after a deterministic change of clock. The error
depends on the integrated squared drift difference in units of the
common noise coefficient.

\begin{lemma}[Comparison under a change of drift]\label{lem:likelihood}
Let $W^Q$ be Brownian motion under $Q$ on $[0,S]$, and let $\theta$ be
progressively measurable with $A=\int_0^S|\theta_w|^2\dd w\le B$
almost surely for a deterministic $B>0$. Define
$\mathrm dP/\mathrm dQ=\exp\left(\int_0^S\theta_w\cdot\mathrm dW_w^Q-A/2\right)$.
For every bounded nonnegative $\mathcal F_S$-measurable $F$ and
$\epsilon\ge B$,
\begin{equation}\label{eq:likelihood-comparison}
 e^{-\epsilon}\Exp_Q[F]-\delta_B\|F\|_\infty
 \le \Exp_P[F]\le e^\epsilon\Exp_Q [F]+\delta_B\|F\|_\infty,
 \qquad \delta_B=2e^{-\epsilon^2/(8B)} .
\end{equation}
\end{lemma}
\begin{proof}
The deterministic bound on $A$ implies Novikov's condition.
Girsanov's theorem \cite[Theorem~3.5.1 and Corollary~3.5.13]{KaratzasShreve1991}
gives the $P$-Brownian motion $W^P_u=W^Q_u-\int_0^u\theta_w\dd w$.
For $\nu=P,Q$, let $M^\nu_u:=\int_0^u\theta_w\cdot\mathrm dW^\nu_w$.
Then 
\[
\Lambda=\log\left(\mathrm dP/\mathrm dQ\right)=M^Q_S-A/2=M^P_S+A/2.
\]
Under either law the exponential martingale for $\pm\lambda M^\nu$
gives
\[
 \nu(|\Lambda|>\epsilon)
 \le \nu(|M^\nu_S|>\epsilon/2)
 \le 2e^{-\lambda\epsilon/2+\lambda^2 B/2}
 =\delta_B,\qquad \lambda=\epsilon/(2B).
\]
On $\{|\Lambda|\le\epsilon\}$ the density lies between $e^{-\epsilon}$
and $e^\epsilon$. Bounding the contribution of its complement under
$Q$ in the lower estimate and under $P$ in the upper estimate proves
\eqref{eq:likelihood-comparison}.
\end{proof}

Write $Z_t=X_t$ for the diffusion and $Z_{s_k}=Y_k$ for the scheme.
We apply Lemma~\ref{lem:likelihood} on a final interval whose length
is long enough for the frozen estimates.

\begin{lemma}[Comparison on the final time interval]\label{lem:transfer}
Assume \ref{hyp:tail} and \eqref{eq:coolgeneral} and fix a deterministic
initial state $x_0\in\R^d$. Take $X_0=x_0$ for the diffusion, or $Y_0=x_0$
for the scheme \eqref{eq:algorithm} under its Hessian and step-size
conditions. Let $0<q<2/3$, with $q<a$ in the discrete case, and write
$b=\beta(t)$. For every $m>0$ and each sufficiently large $R$, there
exist deterministic $v_t\sim t^q$ and $\epsilon_t=\mathcal O(t^{-\kappa})$
for some $\kappa>0$ such that for
every bounded measurable $f\ge0$ on $\R^d$,
\begin{align}
 \Exp[f(Z_t)]&\le e^{\epsilon_t}\sup_{x\in\overline B(0,R)} P_{v_t}^b f(x)
                         +C_m t^{-m}\|f\|_\infty,\nonumber\\
 \Exp[f(Z_t)]&\ge e^{-\epsilon_t}\inf_{x\in\overline B(0,R)} P_{v_t}^b f(x)
                         -C_m t^{-m}\|f\|_\infty .\label{eq:transfer}
\end{align}
Here $P^b$ uses reflection on this ball and the restriction of $f$ to it.
For every $l>0$, the diffusion and the scheme, under their respective
assumptions, satisfy
\begin{equation}\label{eq:spatial-moments}
 \sup_{t\ge0}\Exp\left[|X_t|^l\right]<\infty,\qquad
 \sup_{k\ge0}\Exp\left[|Y_k|^l\right]<\infty .
\end{equation}
\end{lemma}

\begin{proof}
We divide the proof into several steps.

\noindent\textbf{Step 1. Confinement of the diffusion on the final interval.}\enspace
We apply \eqref{eq:moment} and \eqref{eq:unit} from Lemma~\ref{lem:confine}.
Fix $s$ so large that \eqref{eq:coolgeneral} holds for $v\ge s$ and
\[
 E\beta'(v)=\frac1v\left(1+\frac{\gamma}{\log v}
                +\frac{\eta}{\log v\,\log\log v}\right)>0,\qquad
 \frac{\beta'(v)}{\beta(v)}\le a_0/2\quad(v\ge s).
\]
Such an $s$ exists since $\beta(v)\sim(\log v)/E$. Thus $\beta$ and
$G$ in \eqref{eq:moment} are increasing on $[s,\infty)$. To initialize
that estimate, choose $A>0$ so that
$4A/\min_{0\le v\le s}\beta(v)<2a_0$ and decrease $\theta$ in
\eqref{eq:lyap} so that $\theta\beta(s)\le A$. With this $\theta$,
\eqref{eq:lyap} still gives the required bound outside a sufficiently
large ball for $v\ge s$. On the initial interval $0\le v\le s$,
\[
 \frac{\mathcal L_v e^{A|x|^2}}{e^{A|x|^2}}
 =\frac{2Ad+4A^2|x|^2}{\beta(v)}-2A x\cdot\nabla U(x)\le C_{s,A},
\]
by \ref{hyp:tail} outside a ball and continuity on its closure. Apply It\^o's formula with
localization as in \eqref{eq:moment}. Averaging \eqref{eq:moment} over
$X_s$ and using the definition of $G$ gives
\begin{equation}\label{eq:continuous-exp-moment}
 \log\Exp\left[e^{\theta\beta(t)|X_t|^2}\right]
 \le \log\!\left(e^{-(t-s)}\Exp[F(s,X_s)]+G(t)\right)
 \le C\beta(t),\qquad t\ge s .
\end{equation}
Let $\mathcal N_t:=\left\{\lfloor t-2t^q\rfloor,\ldots,\lfloor t\rfloor\right\}$.
The intervals $[n,n+1]$, $n\in\mathcal N_t$, cover $[t-2t^q,t]$ and
\[
 |\mathcal N_t|=\lfloor t\rfloor-\lfloor t-2t^q\rfloor+1\le 2t^q+2.
\]
For large $t$, all these $n$ exceed $s$. Set $r:=R/2>R_0$ and
$\alpha_r:=\theta(r^2-R_0^2)/E$ as in Lemma~\ref{lem:confine}.
Averaging \eqref{eq:unit} over $X_s$ gives, for $n\in\mathcal N_t$,
\begin{align*}
 \Prob\!\left(\sup_{n\le v\le n+1}|X_v|\ge r\right)
 &\le e^{-\theta r^2\beta(n)}
      \left(e^{-(n-s)}\Exp[F(s,X_s)]+2G(n+1)\right)\\
 &\le \exp\!\left(-\alpha_r\log t+C_R\log\log t\right).
\end{align*}
Indeed $\beta(n)=E^{-1}\log t+\mathcal O(\log\log t)$ and
$\beta(n+1)-\beta(n)=\mathcal O(t^{-1})$ uniformly over $\mathcal N_t$
by \eqref{eq:coolgeneral}. Choosing $R$ so that $\alpha_{R/2}>m+q$,
the union bound gives
\begin{equation}\label{eq:contlocal}
 \Prob\!\left(\sup_{t-2t^q\le v\le t}|X_v|\ge R/2\right)
 \le \left(2t^q+2\right)\exp\!\left(-\alpha_{R/2}\log t+C_R\log\log t\right)
 \le C_m t^{-m}.
\end{equation}

\noindent\textbf{Step 2. Discrete tail bound and uniform moments.}\enspace
For the scheme let $b_j=\beta(s_j)$ and write $z=F_{\Delta_j}(y)$ for
the implicit stage with $Y_j=y$. Dissipativity gives
$z\cdot\nabla U(z)\ge\alpha |z|^2-C$ with $\alpha>0$, so
\begin{equation}\label{eq:proxbound}
 |y|^2=|z|^2+2\Delta_j z\cdot\nabla U(z)+\Delta_j^2|\nabla U(z)|^2
 \ge\left(1+2\alpha\Delta_j\right)|z|^2-C'\Delta_j .
\end{equation}
For fixed small $\theta>0$ let $H_j(y)=e^{\theta b_j|y|^2}$ and
$\chi_j=1-4\theta\Delta_j b_{j+1}/b_j$. Gaussian integration in
\eqref{eq:algorithm} gives, for large $j$,
\[
 \Exp\left[H_{j+1}(Y_{j+1})\mid Y_j=y\right]
   =\chi_j^{-d/2}\exp\!\left(\frac{\theta b_{j+1}|F_{\Delta_j}(y)|^2}{\chi_j}\right).
\]
Here $b_{j+1}/b_j=1+o(\Delta_j)$ by \eqref{eq:coolgeneral}.
Choose $4\theta<\alpha$. Then, for some $\alpha'>0$,
\[
 \frac{b_{j+1}}{b_j \chi_j(1+2\alpha\Delta_j)}\le 1-\alpha'\Delta_j,
 \qquad \chi_j^{-d/2}\le e^{C\Delta_j}.
\]
By \eqref{eq:proxbound} and Jensen's inequality,
$A_j=\log\Exp[H_j(Y_j)]$ satisfies
\[
 A_{j+1}\le\left(1-\alpha'\Delta_j\right)A_j+C b_j\Delta_j .
\]
Fix $J\ge1$ large enough that these inequalities hold for $j\ge J$.
Decreasing $\theta$ only increases $\chi_j$ and thus preserves the
upper bounds used in the recursion. For $j<J$, \eqref{eq:proxbound}
gives $|z_j|\le |Y_j|+\sqrt{C'\Delta_j}$. Iterating \eqref{eq:algorithm}
and applying the Cauchy--Schwarz inequality yields
\[
 |Y_J|\le d_J+\sum_{j=0}^{J-1}\sqrt{2\Delta_j/b_j}\,|\xi_{j+1}|,
 \qquad |Y_J|^2\le 2d_J^2+2V_J\sum_{j=0}^{J-1}|\xi_{j+1}|^2 ,
\]
where $d_J:=|Y_0|+\sum_{j=0}^{J-1}\sqrt{C'\Delta_j}$ and
$V_J:=\sum_{j=0}^{J-1}2\Delta_j/b_j$. Choose $\theta>0$ small enough
that $4\theta b_J V_J<1$. Gaussian integration and independence give
\[
 e^{A_J}=\Exp\left[e^{\theta b_J|Y_J|^2}\right]
 \le e^{2\theta b_Jd_J^2}\left(1-4\theta b_JV_J\right)^{-dJ/2}<\infty .
\]
Since $b_j$ is eventually increasing, induction
gives $A_j\le C_0 b_j$ by taking $C_0\ge C/\alpha'$ and increasing it
for the starting index. Thus
\begin{equation}\label{eq:gridtail}
 \Prob(|Y_j|\ge r)\le \exp\left[-b_j\left(\theta r^2-C_0\right)\right] .
\end{equation}
By Markov's inequality and \eqref{eq:continuous-exp-moment},
$\Prob(|X_t|\ge r)\le e^{-\beta(t)(\theta r^2-C_0)}$ for $t\ge s$,
taking the smaller $\theta$ and the larger $C_0$ of the continuous
and discrete estimates. With $r_*^2=2C_0/\theta$ and $r\ge r_*$, this
bound and \eqref{eq:gridtail} are at most $e^{-\theta r^2/2}$ once $b\ge1$.
For either terminal state at these times, integrating the tail gives
\[
 \Exp\left[|Z_t|^l\right]=l\int_0^\infty r^{l-1}\Prob(|Z_t|>r)\dd r
 \le r_*^l+l\int_{r_*}^\infty r^{l-1}e^{-\theta r^2/2}\dd r<\infty .
\]
On the initial time interval, the infinitesimal generator bound in Step~1 gives
\[
 \sup_{0\le v\le s}\Exp\left[e^{A|X_v|^2}\right]
 \le e^{C_{s,A}s+A|x_0|^2}.
\]
The finitely many initial grid values
have finite moments by \eqref{eq:proxbound} and \eqref{eq:algorithm}.
Together these estimates prove \eqref{eq:spatial-moments} over all
$t\ge0$ for $X_t$ and all grid indices $k\ge0$ for $Y_k$.

\noindent\textbf{Step 3. Localization of the interpolated scheme.}\enspace
In the continuous case start the comparison at $s=t-t^q$.
In the discrete case let $s=s_j$ be the last grid point at or before
$t-t^q$. Then $t-s\sim t^q$ and all steps on $[s,t]$ are
$\asymp t^{-a}$. For $j\le i<k$ and $0\le h\le\Delta_i$ define the interpolation
\begin{equation}\label{eq:step-interpolation}
 Z_{s_i+h}:=Y_i-h\nabla U\left(F_{\Delta_i}(Y_i)\right)
                  +\sqrt{2/b_i}\,\left(W_{s_i+h}-W_{s_i}\right).
\end{equation}
Taking the Gaussian increments in \eqref{eq:algorithm} from $W$ gives
$Z_{s_{i+1}}=Y_{i+1}$.
Choose $q/2<\lambda<a/2$. On $|Y_i|<R/4$,
\eqref{eq:proxbound} places $F_{\Delta_i}(Y_i)$ in a fixed compact set, so
\[
 |F_{\Delta_i}(Y_i)-Y_i|=\Delta_i|\nabla U(F_{\Delta_i}(Y_i))|
\le C_R\Delta_i.
\]
Let $D_{i,t}:=\sup_{0\le h\le\Delta_i}|Z_{s_i+h}-Y_i|$.
On $\{|Y_i|<R/4\}$ the drift displacement is at most $C_R\Delta_i\le t^{-\lambda}/2$
for all large $t$. By \eqref{eq:step-interpolation}, the Brownian reflection
principle in each coordinate, and the Gaussian tail bound,
\begin{align}
 \Prob\left(D_{i,t}\ge t^{-\lambda}\mid\cF_{s_i}\right)
 &\le \Prob\!\left(\sup_{0\le h\le\Delta_i}\left|W_{s_i+h}-W_{s_i}\right|
       \ge \sqrt{b_i/8}\,t^{-\lambda}\ \middle|\ \cF_{s_i}\right)\nonumber\\
 &\le 4d\exp\!\left(-\frac{b_i t^{-2\lambda}}{16d\Delta_i}\right)
 \le 4d\exp\left(-c b t^{a-2\lambda}\right).\label{eq:step-displacement}
\end{align}
Here $b_i/b\to1$ uniformly on the final interval by \eqref{eq:coolgeneral}.
Since $t-s=\sum_{i=j}^{k-1}\Delta_i$ and $\min_{j\le i<k}\Delta_i\ge c' t^{-a}$,
we have $k-j\le C t^{a+q}$. Define the event
\[
 \mathcal G_t:=\bigcap_{i=j}^{k-1}\left\{|Y_i|<R/4,\ D_{i,t}<t^{-\lambda}\right\}.
\]
By \eqref{eq:gridtail} and \eqref{eq:step-displacement},
\begin{align}
 \Prob(\mathcal G_t^c)
 &\le \sum_{i=j}^{k-1}\left[\Prob\left(|Y_i|\ge R/4\right)
          +\Prob\left(|Y_i|<R/4,\ D_{i,t}\ge t^{-\lambda}\right)\right]\nonumber\\
 &\le C t^{a+q}\left[
     e^{-(\min_{j\le i<k}b_i)(\theta R^2/16-C_0)}
           +4d e^{-c b t^{a-2\lambda}}\right]\le C_m t^{-m}.\label{eq:interpolation-failure}
\end{align}
The last inequality holds for $(\theta R^2/16-C_0)/E>m+a+q$, since
$\min_{j\le i<k}b_i\sim(\log t)/E$ and $a-2\lambda>0$. On $\mathcal G_t$,
\begin{equation}\label{eq:interpolation-local}
 \sup_{s\le v\le t}|Z_v|
 \le \max_{j\le i<k}(|Y_i|+D_{i,t})<R/4+t^{-\lambda}<R/2,
\end{equation}
for all sufficiently large $t$.

\noindent\textbf{Step 4. Time change and coupling on the reflecting ball.}\enspace
For the diffusion $Z=X$ of \eqref{eq:sde}, set $b_*(w)=\beta(w)$.
For the interpolation $Z$ of the split-step backward Euler scheme in
\eqref{eq:step-interpolation}, set $b_*(w)=b_i=\beta(s_i)$ on
$[s_i,s_{i+1})$. In either case define
\[
 u(v):=\int_s^v b/b_*(w)\dd w,\qquad v_t:=u(t),\qquad
 \rho_u:=b_*(v(u))/b ,
\]
where $v(u)$ denotes the inverse clock. Equation~\eqref{eq:coolgeneral}
gives $\sup_{0\le u<v_t}|\rho_u-1|\le C t^{q-1}/\log t$, so $v_t\sim t^q$.
The process $\widehat W_u:=\int_s^{v(u)}\sqrt{b/b_*(w)}\,\mathrm dW_w$ is Brownian
motion in the new clock, since its increments are independent centered
Gaussians with covariance $(u'-u)I_d$ on $[u,u']$.
For a path $z$ in this clock write $\xi_u(z)=z_u$ in the diffusion case.
In the discrete case, with $u_i=u(s_i)$, write
$\xi_u(z)=F_{\Delta_i}(z_{u_i})$ for $u_i\le u<u_{i+1}$.
Writing $\widehat Z_u=Z_{v(u)}$, the change of variables in
\eqref{eq:sde} or \eqref{eq:step-interpolation} gives
\begin{equation}\label{eq:terminal-clock-path}
 \widehat Z_u=Z_s-\int_0^u\rho_w\nabla U\left(\xi_w(\widehat Z)\right)\dd w
                         +\sqrt{2/b}\,\widehat W_u .
\end{equation}

Let $\tau_{R/2}(z):=\inf\{u\in[0,v_t]:|z_u|\ge R/2\}$. For the interpolation let
\[
 \tau_\Delta(z):=\min_{j\le i<k}\inf\left\{u\in[u_i,u_{i+1}]:
                                  |z_u-z_{u_i}|\ge t^{-\lambda}\right\},
\]
with $\inf\varnothing=\infty$, and set $\tau_\Delta(z)=\infty$ for the diffusion.
Write $\tau(z)=\tau_{R/2}(z)\wedge\tau_\Delta(z)$ and
$y=Z_s\one_{\{|Z_s|<R/2\}}$. On $\overline\Omega=\overline B(0,R)$ take
$\widetilde X_0=y$ and use the same $\widehat W$ to solve
\begin{equation}\label{eq:auxiliary-reflected}
 \begin{aligned}
 \mathrm d\widetilde X_u
 &=-\left[\one_{\{u<\tau\}}\rho_u\nabla U(\xi_u(\widetilde X))
          +\one_{\{u\ge\tau\}}\nabla U(\widetilde X_u)\right]\dd u\\
 &\qquad\qquad+\sqrt{2/b}\,\mathrm d\widehat W_u-\mathbf n(\widetilde X_u)\dd\ell_u,
 \qquad \tau=\tau(\widetilde X).
 \end{aligned}
\end{equation}
Here $\mathbf n$ is the outward unit normal and the nondecreasing local time
$\ell$ starts at zero and increases only on $\partial\Omega$.
Before $\tau$, the reflection term in \eqref{eq:auxiliary-reflected}
vanishes, so its integral equation is \eqref{eq:terminal-clock-path}
with initial value $y$. For $\xi_u(z)=z_u$, its drift
$-\rho_u\nabla U(z_u)$ is Lipschitz on $\overline B(0,R/2)$ uniformly
in $u$. For $\xi_u(z)=F_{\Delta_i}(z_{u_i})$, the integral on each
$[u_i,u_{i+1}]$ is determined by the value at $u_i$ and the deterministic
function $\rho$. This gives pathwise uniqueness up to $\tau$ in both
cases. Continuing from $\widetilde X_\tau$ with the frozen reflected
equation of Lemma~\ref{lem:reflected} constructs
\eqref{eq:auxiliary-reflected} when $\tau\le v_t$. In particular, on
$\{|Z_s|<R/2\}$ we have $\widetilde X_u=Z_{v(u)}$ for $0\le u\le\tau\wedge v_t$.
By \eqref{eq:contlocal} in the diffusion case, or by
\eqref{eq:interpolation-failure} and \eqref{eq:interpolation-local}
in the discrete case, $\Prob(\widetilde X_{v_t}\ne Z_t)\le C_m t^{-m}$. Hence, for every
bounded measurable $f$,
\[
 \left|\Exp\left[f(\widetilde X_{v_t})\right]-\Exp[f(Z_t)]\right|
 \le 2\|f\|_\infty\,\Prob\left(\widetilde X_{v_t}\ne Z_t\right)
 \le 2C_m t^{-m}\|f\|_\infty .
\]

\noindent\textbf{Step 5. Comparison with the frozen law.}\enspace
Subtracting the frozen drift $-\nabla U(z_u)$ from the drift in
\eqref{eq:auxiliary-reflected} gives, on a path $z$,
\begin{equation}\label{eq:auxiliary-drift-difference}
 \Delta\mathfrak b_u(z)=\one_{\{u<\tau(z)\}}
       \left[\nabla U(z_u)-\rho_u\nabla U(\xi_u(z))\right].
\end{equation}
For $u<\tau(z)$ the diffusion has
$\Delta\mathfrak b_u(z)=(1-\rho_u)\nabla U(z_u)$.
For the interpolation, $|z_{u_i}|<R/2$ and \eqref{eq:proxbound} keeps
$F_{\Delta_i}(z_{u_i})$ in a fixed ball. The implicit step then gives
\[
 \left|z_u-\xi_u(z)\right|\le \left|z_u-z_{u_i}\right|+
        \Delta_i\left|\nabla U(F_{\Delta_i}(z_{u_i}))\right|
 \le t^{-\lambda}+C_R t^{-a},\quad u_i\le u<u_{i+1},\quad u<\tau(z).
\]
Bounding $\nabla U$ and $\nabla^2 U$ on that ball and using
\eqref{eq:auxiliary-drift-difference} gives
$|\Delta\mathfrak b_u(z)|\le C_R(|1-\rho_u|+|z_u-\xi_u(z)|)$
before $\tau(z)$, and $\Delta\mathfrak b_u(z)=0$ thereafter. Thus
\begin{equation}\label{eq:auxiliary-bracket}
 \frac b2\int_0^{v_t}|\Delta\mathfrak b_u(z)|^2\dd u\le B_t,\qquad
 B_t=C_R b t^q
 \begin{cases}
 (t^{q-1}/\log t)^2, & Z_t=X_t,\\
 (t^{q-1}/\log t+t^{-a}+t^{-\lambda})^2, & Z_t=Y_k .
 \end{cases}
\end{equation}
Since $b\asymp\log t$, the diffusion bound in
\eqref{eq:auxiliary-bracket} is $\mathcal O(t^{3q-2}/\log t)$.
For the scheme the additional terms are bounded by
$C(\log t)(t^{q-2a}+t^{q-2\lambda})$. Thus $q<2/3$ and, for the scheme,
$q<2\lambda<a$, give $B_t=\mathcal O(t^{-c_1})$ for some $c_1>0$.

Condition on the starting point $y$ in the reflecting ball. Under
the frozen law $Q_y$, use
$\theta_u=\sqrt{b/2}\,\Delta\mathfrak b_u(z)$ for the reflected
path $z$. Under the changed law $P_y$ its drift increases by
$\sqrt{2/b}\,\theta_u$, so $z$ solves \eqref{eq:auxiliary-reflected}.
The pathwise construction in Step~4 identifies its law. In
\eqref{eq:likelihood-comparison} take $F=f(z_{v_t})$, $B=B_t$ and
$\epsilon=\epsilon_t=t^{-c_1/4}$. Then
$\delta_{B_t}=\mathcal O_m(t^{-m})$ for every $m>0$, uniformly in $y$,
and $\Exp_{Q_y}F=P_{v_t}^b f(y)$. Averaging over $y$, which is
independent of the future Brownian increments, and using the coupling
error in Step~4 gives \eqref{eq:transfer}.
\end{proof}

\subsection{Occupation probabilities under slow cooling}\label{sub:selproof}
We compare the relaxation time on a reflecting ball to the length of
the final interval in Lemma~\ref{lem:transfer}.

\begin{proof}[\hypertarget{proof:selection}{Proof} of Theorem~\ref{thm:selection}]
For the overdamped Langevin diffusion \eqref{eq:sde} choose $H/E<q<2/3$.
For the split-step backward Euler scheme \eqref{eq:algorithm} choose
$H/E<q<\min(2/3,a)$. Fix $\delta>0$ small enough for the anchor
condition and such that $H+\delta<qE$. Apply Lemma~\ref{lem:transfer}
with $m=1$ and choose a fixed ball $\Omega$ large enough for that
lemma, the anchor condition and all the $V_i$. Write
$\bar f_b=\mu_b(\Omega)^{-1}\int_\Omega f\dd\mu_b$.
We first prove the bound
\begin{equation}\label{eq:connected-gap}
 \int_\Omega |f-\bar f_b|^2\dd\mu_b
 \le C_{R,\delta} b e^{(H+\delta)b}\cE_b(f),\qquad f\in H^1(\Omega).
\end{equation}
Fix $i_0\in\mathcal I$. For each $i$, a path between the centers of
$J_i$ and $J_{i_0}$ in the open set $\Omega\cap\{U<H+\delta\}$ has
compact image. Cover it by a finite chain of balls in this open set,
with consecutive balls overlapping in positive volume, and append the
two anchor balls. They lie in $\{U<\delta\}$ by \ref{hyp:anchor}.
For a chain from $J_i$ to $J_{i_0}$, the telescoping estimate
\eqref{eq:anchor-chain} bounds $\int_{J_i}|f-a_{i_0}(f)|^2\dd x$
by a constant times the integral of $|\nabla f|^2$ over the chain.
Jensen's inequality on $J_i$ therefore gives
\[
 |a_i(f)-a_{i_0}(f)|^2
 \le C_{R,\delta}\int_{\Omega\cap\{U<H+\delta\}}|\nabla f|^2\dd x
 \le C_{R,\delta} b e^{(H+\delta)b}\cE_b(f).
\]
The weighted mean minimizes the squared error over constants. Hence
\[
 \int_\Omega |f-\bar f_b|^2\dd\mu_b
 \le 2\sum_{i\in\mathcal I}\int_{E_i}|f-a_i(f)|^2\dd\mu_b
   +2\sum_{i\in\mathcal I}\mu_b(E_i)\left|a_i(f)-a_{i_0}(f)\right|^2 .
\]
Apply \eqref{eq:anchor} to the first sum and use $\mu_b(\Omega)\le|\Omega|$
in the second sum to obtain \eqref{eq:connected-gap}.

Let $\pi_b:=\mu_b/\mu_b(\Omega)$ on $\Omega$ and
$g_i:=\one_{V_i}-\pi_b(V_i)$. The Neumann spectral gap is at least
$k_b=(C_{R,\delta}b)^{-1}e^{-(H+\delta)b}$ by
\eqref{eq:connected-gap}. Since $g_i$ is orthogonal to the constants
in $L^2(\mu_b)$, the spectral theorem \cite[Theorem~3.6]{Teschl2014} gives
$\left\|P_{v_t-1}^b g_i\right\|_2\le e^{-(v_t-1)k_b}\|g_i\|_2$ for all large $t$.
Apply \eqref{eq:smoothing} for the remaining unit of time.
Since $\|g_i\|_{L^2(\mu_b)}\le|\Omega|^{1/2}$,
\begin{equation}\label{eq:weightmix}
 \sup_{x\in\overline\Omega}\left|P_{v_t}^b\one_{V_i}(x)-\pi_b(V_i)\right|
 \le |\Omega|^{1/2}\exp\left\{C_R b-(v_t-1)k_b\right\}.
\end{equation}
Here $b=\beta(t)\sim(\log t)/E$ and $v_t\sim t^q$. Thus
$(v_t-1)k_b=t^{q-(H+\delta)/E+o(1)}$, so the right-hand side of
\eqref{eq:weightmix} is $\mathcal O_M(t^{-M})$ for each $M>0$.

The compact set $\overline\Omega\setminus\bigcup_{i\in\mathcal I}V_i^\circ$
is disjoint from $U^{-1}(0)$, so its Gibbs mass is at most
$|\Omega|e^{-u_0b}$ for some $u_0>0$. Finiteness of $\mathcal I$ and
\eqref{eq:localweights} give
\[
 \pi_b(V_i)\sim L_i(b)\big/\sum_{j\in\mathcal I}L_j(b).
\]
In particular $t^{-1}=o(\pi_b(V_i))$ for each $i$. Apply
\eqref{eq:transfer} to $\one_{V_i}$ and use \eqref{eq:weightmix} to
obtain \eqref{eq:selection}. Division by $b^{-\lambda_*}(\log b)^{m_*-1}$
in the denominator gives \eqref{eq:selection-rate}. For a given
$\varepsilon>0$ intersect each $V_i$ with
$\{x:\dist(x,K_i)\le\varepsilon/2\}$. The removed part has closure
disjoint from every zero, so its Gibbs mass is exponentially small in
$b$ and \eqref{eq:localweights} persists. Summing \eqref{eq:selection-rate}
for these neighborhoods over $\mathcal I_*$ proves the distance assertion.
\end{proof}

\subsection{Deducing the terminal rates and the leading mean}\label{sub:objectivededuction}

\begin{proof}[\hypertarget{proof:terminalrates}{Proof} of Theorems~\ref{thm:objective} and~\ref{thm:discrete}]
Choose $q$ as in Lemma~\ref{lem:transfer} and $0<\sigma<qE$.
Since $b=\beta(t)\sim(\log t)/E$, the time $v_t\sim t^q$ in \eqref{eq:transfer} satisfies
$v_t\ge e^{\sigma b}$. For $f=\one_{\{U>u\}}$ take $m>(u+1)/E+1$
and then $R$ large enough for Proposition~\ref{prop:terminal} and
Lemma~\ref{lem:transfer}. By \eqref{eq:frozenenergy} and
\eqref{eq:transfer}, for every $0<\zeta<1$ and all large $t$,
\[
\Prob(U(Z_t)>u)\le e\,e^{-b(u-\zeta)}+C_m t^{-m}.
\]
Here $t^{-m}e^{b(u+\zeta)}=t^{-m+(u+\zeta)/E+o(1)}\to0$, so
$\limsup_{t\to\infty}b^{-1}\log\Prob(U(Z_t)>u)\le-(u-\zeta)$.
For accessible $u$, the lower bounds in Proposition~\ref{prop:terminal}
and \eqref{eq:transfer} give
\[
 \Prob(U(Z_t)>u)\ge e^{-1-b(u+\zeta)}-C_m t^{-m}
                 \ge \frac12 e^{-1-b(u+\zeta)},
\]
for all sufficiently large $t$. Letting $\zeta\downarrow0$ and using
$b/\log t\to 1/E$ gives the claimed upper exponent and equality at
accessible levels, along $t=s_k$ for the scheme.

For the moments take $m>2$ and $R$ sufficiently large in \eqref{eq:transfer}.
The indicator of $\{|z|>R\}$ vanishes on the reflecting ball, so the
upper bound gives $\Prob(|Z_t|>R)=\mathcal O(t^{-m})$.
Use $f=\min(U^p,\max_{\overline B(0,R)}U^p)$
in \eqref{eq:transfer}. The Cauchy--Schwarz inequality gives
\[
 0\le\Exp[(U(Z_t))^p]-\Exp[f(Z_t)]
 \le \left(\Exp\left[(U(Z_t))^{2p}\right]\right)^{1/2}\left(\Prob(|Z_t|>R)\right)^{1/2}
 =\mathcal O\left(t^{-m/2}\right),
\]
since $U$ has polynomial growth by \ref{hyp:objective} and Lemma~\ref{lem:transfer} bounds all
spatial moments. Equation \eqref{eq:frozenenergy} now gives
$\Exp[(U(Z_t))^p]\asymp b^{-p}$. In the discrete case
$\log s_k/\log k\to1/(1+a)$ by \eqref{eq:grid-clock}, which gives the
stated iteration rates.
\end{proof}

\begin{proof}[\hypertarget{proof:coefficient}{Proof} of Corollary~\ref{cor:coefficient}]
Let $q$ satisfy Lemma~\ref{lem:transfer}, choose $0<\sigma<qE$ and fix
$R$ large enough for that lemma with $m=1$ and for
Proposition~\ref{prop:terminal}. On the fixed ball $\Omega=B(0,R)$ let
$E_i=E_i^*\cap\Omega$. For fixed $v>0$ the mass equivalents in
Corollary~\ref{cor:coefficient} give the conditional Gibbs Laplace transform
\[
 m_i(b,v):=\frac{1}{M_i(b)}\int_{E_i} e^{-v b U}\dd\mu_b
     =\frac{M_i((1+v)b)}{M_i(b)}\longrightarrow (1+v)^{-\lambda_i}.
\]
On the global partition of \ref{hyp:objective}, let
\[
 f_b:=e^{-v b U}-\sum_{i\in\mathcal I}m_i(b,v)\one_{E_i^*}.
\]
Then $|f_b|\le1$ and $\int_{E_i} f_b\dd\mu_b=0$ for all $i\in\mathcal I$. With
$b=\beta(t)$ and $v_t\sim t^q$ from Lemma~\ref{lem:transfer}, we have
$v_t\ge e^{\sigma b}$ for all sufficiently large $t$. Applying
\eqref{eq:centeredfrozen} to $f_b|_{\overline\Omega}$ for the reflected
semigroup on $\Omega=B(0,R)$ yields
\[
 \left\|P_{v_t}^b f_b\right\|_\infty \le C e^{-cb}\|f_b\|_{L^2(\mu_b)}
 \le C|\Omega|^{1/2}e^{-cb}=o(1).
\]
Use \eqref{eq:transfer} with the nonnegative function $1+f_b$ and
$\epsilon_t\to0$ to obtain $\Exp[f_b(Z_t)]=o(1)$. Consequently
\[
 \Exp\left[e^{-v b U(Z_t)}\right]
  =\sum_{i\in\mathcal I}w_i(t)(1+v)^{-\lambda_i}+o(1).
\]
For $y\ge0$, $0\le y-(1-e^{-v y})/v\le v y^2/2$.
By Theorem~\ref{thm:objective} for the diffusion and
Theorem~\ref{thm:discrete} on the grid, there exists $t_0>0$ such that
$\sup_{t\ge t_0}\Exp[(\beta(t)U(Z_t))^2]<\infty$, with the supremum
taken over grid times in the discrete case.
Apply the scalar inequality to $y=bU(Z_t)$ and use the Laplace transform
above at fixed $0<v\le1$. Since $\sum_{i\in\mathcal I}w_i(t)=1$ and $w_i(t)\ge0$, this gives
\[
 \limsup_{t\to\infty}
 \left|b\Exp[U(Z_t)]-\sum_{i\in\mathcal I}\lambda_i w_i(t)\right|
 \le C v+
 \max_{i\in\mathcal I}\left|\frac{1-(1+v)^{-\lambda_i}}{v}-\lambda_i\right|.
\]
Sending $v\downarrow0$ proves \eqref{eq:weightedmean}.
For the last assertion choose smaller disjoint neighborhoods of the
$K_i$ in $(E_i^*)^\circ$. By Theorem~\ref{thm:selection}, their union
over $i\in\mathcal I_*$ has occupation probability tending to one.
Thus $\sum_{i\in\mathcal I}\lambda_i w_i(t)\to\lambda_*$.
\end{proof}

\section{Geometry of the Polynomial Landscapes}\label{sub:geometry}

\subsection{The sphere and point wells}

Write $\alpha_\nu=h/H_\nu$. The mass of the point well has an ordinary Gaussian
asymptotic. The angular integral at the sphere well also detects the dimension
of the set on which the normal Hessian vanishes.
The radial and angular expansions near $r_\nu e$ give the capacity scale
in \eqref{eq:captail}.

\begin{proposition}[Mass, capacity and within-well estimate]
For either potential $U_\nu$ in \eqref{eq:model} and every sufficiently
small $\rho>0$, use the cores and radial partition of
Section~\ref{sub:example}.\label{prop:geometry}
\begin{enumerate}[label=\textup{(\roman*)},itemsep=2pt,topsep=4pt]
\item The communication height is $h$. Every path from $K_A$ to $K_B$
whose maximum loss equals $h$ passes through the index-one saddle $r_\nu e$, and the axial segment $\{re:1\le r\le2\}$ attains
height $h$ only there.
\item On each ball $B(0,R)$ with $R>4$, the capacity satisfies
\eqref{eq:captail}. The masses satisfy \eqref{eq:masstail} with
\begin{equation}\label{eq:modelmass}
 (\lambda_A,m_A)=\left(\frac12,1+\one_{\{d=2,\,\nu=1\}}\right),
 \qquad (\lambda_B,m_B)=\left(\frac d2,1\right).
\end{equation}
For each $i$ there is $c_i>0$ such that
\[
 M_i(b)\sim c_i b^{-\lambda_i}(\log b)^{m_i-1}\qquad(b\to\infty).
\]
\item The passage conditions \ref{hyp:tail}--\ref{hyp:asym} and the
objective condition \ref{hyp:objective} hold. Every $u>0$ is accessible
at cost $u$, and for some finite $K\ge0$,
\[
 \nabla^2 U_\nu(x)\succeq-K I_d\qquad(x\in\R^d).
\]
\end{enumerate}
\end{proposition}

\begin{proof}
We divide the proof into several steps.

\noindent\textbf{Step 1. Communication height and saddle in part \textup{(i)}.}\enspace
Write $x=r\omega$, $\omega\in S^{d-1}$, and let $s=|\omega-e|$.
For $a=1,2$,
\begin{equation}\label{eq:angular}
 \begin{aligned}
  |r\omega-ae|^2 &= (r-a)^2+ar s^2,\\
  w_\nu(r):=U_\nu(re) &= \alpha_\nu(r-1)^{2+2\nu}(r+1)^2(2-r)^2 .
 \end{aligned}
\end{equation}
For $r\ge0$ with $r\ne1,2$, \eqref{eq:angular} gives
\begin{equation}\label{eq:axialderivative}
 \frac{w_\nu'(r)}{w_\nu(r)}
 =\frac{2+2\nu}{r-1}+\frac{2}{r+1}-\frac{2}{2-r}.
\end{equation}
On $(1,2)$ this derivative of $\log w_\nu$ decreases strictly
from $+\infty$ to $-\infty$. Multiplying by
$(r-1)(r+1)(2-r)/2$ gives $-3r^2+4r+1$ for $\nu=0$ and
$-4r^2+5r+3$ for $\nu=1$. The respective roots in $(1,2)$ are
\[
 r_0=\frac{2+\sqrt7}{3},\qquad r_1=\frac{5+\sqrt{73}}8.
\]
At these roots $w_\nu''(r_\nu)<0$. Every joining path meets the sphere of
radius $r_\nu$, where \eqref{eq:angular} gives the unique minimum
$U_\nu(r_\nu e)=h$. By \eqref{eq:model}, the axial path from $e$ to $2e$
attains its maximum $h$ only at $r_\nu e$. Thus the communication height
is $h$, and every path achieving it passes through $r_\nu e$.
To compute the Hessian at the saddle, use local coordinates
$\omega(z)=(\sqrt{1-|z|^2},z)$, $z\in\R^{d-1}$, near $e$. Then
$s^2=2(1-\sqrt{1-|z|^2})=|z|^2+\mathcal O(|z|^4)$. Factoring out
$w_\nu(r)$ in \eqref{eq:angular} gives, for $r$ near $r_\nu$,
\[
 U_\nu(r\omega(z))=w_\nu(r)+A_\nu(r)|z|^2+\mathcal O(|z|^4),
 \qquad
 A_\nu(r)=w_\nu(r)\left(\frac{\nu r}{(r-1)^2}+\frac{2r}{(r-2)^2}\right)>0 .
\]
The angular derivative at $z=0$ is zero for every such $r$. Its
$r$-derivative is therefore zero as well. Since $w_\nu'(r_\nu)=0$,
the Hessian at the critical point in these coordinates is
$\operatorname{diag}(w_\nu''(r_\nu),2A_\nu(r_\nu)I_{d-1})$.
The coordinate map $(r,z)\mapsto r\omega(z)$ has invertible derivative
there, so this Hessian and the Euclidean Hessian have the same inertia.
The saddle has exactly one negative direction, proving part \textup{(i)}.

\noindent\textbf{Step 2. Gibbs masses in part \textup{(ii)}.}\enspace
At the point well, Taylor's formula gives
\[
 U_\nu(2e+z)=9\alpha_\nu|z|^2+\mathcal O(|z|^3)\qquad(z\to0).
\]
After rescaling $z=b^{-1/2}u$ in a small fixed ball, the integrand
is bounded by $e^{-c|u|^2}$ and converges to $e^{-9\alpha_\nu|u|^2}$.
The closure of the remainder of $E_B$ is compact and disjoint from
$U_\nu^{-1}(0)$, so $U_\nu$ has a positive lower bound there. Thus
\begin{equation}\label{eq:pointmass}
 M_B(b)\sim\left(\frac{\pi}{9\alpha_\nu b}\right)^{d/2}.
\end{equation}
In a fixed thin tube of the sphere, let $n=r-1$. Equation
\eqref{eq:angular} gives, uniformly in $\omega$,
\[
 U_0(r\omega)\asymp n^2,\qquad
 U_1(r\omega)\asymp n^2(n^2+s^2).
\]
The volume element is
$(1+n)^{d-1}\dd n\dd\omega$. For the singular tube set
$u_b(s)=\min(b^{-1/4},b^{-1/2}/s)$, interpreting the second entry as
$\infty$ at $s=0$. For fixed small $\rho_0>0$,
\begin{equation}\label{eq:normal}
 \int_{-\rho_0}^{\rho_0}e^{-bU_1((1+n)\omega)}\dd n\asymp u_b(s).
\end{equation}
Indeed $bU_1\le C$ on $|n|\le u_b(s)$, and integration of
$e^{-cbn^4}$ and $e^{-cbs^2n^2}$ separately gives the two upper bounds.
Fix $0<s_0<1$ and let $\Gamma(s_0):=\{\omega\in S^{d-1}:|\omega-e|<s_0\}$.
On this cap the angular measure for functions of $s$ has density
comparable to $s^{d-2}$, since $s=2\sin(\vartheta/2)$ for the polar
angle $\vartheta$ from $e$. For $\omega\notin\Gamma(s_0)$ the integral
in \eqref{eq:normal} is of order $b^{-1/2}$. On $\Gamma(s_0)$,
splitting \eqref{eq:normal} at $s=b^{-1/4}$ gives
\begin{align*}
 &\int_{\Gamma(s_0)}\int_{-\rho_0}^{\rho_0}
   e^{-bU_1((1+n)\omega)}(1+n)^{d-1}\dd n\dd\omega\\
 &\qquad\asymp b^{-1/4}\int_0^{b^{-1/4}}s^{d-2}\dd s
       +b^{-1/2}\int_{b^{-1/4}}^{s_0}s^{d-3}\dd s .
\end{align*}
The first term is $\mathcal O(b^{-d/4})$. The second has order
$b^{-1/2}\log b$ if $d=2$ and $b^{-1/2}$ if $d\ge3$.
For $U_0$ the transverse Gaussian integral has order $b^{-1/2}$
uniformly on the sphere. In each partition element the mass outside
its core is $\mathcal O(e^{-cb})$, since its closure away from the core contains
no zero. These estimates prove \eqref{eq:masstail} and \eqref{eq:modelmass}.

To identify the constants up to asymptotic equivalence, first consider
$\nu=0$ or $d\ge3$. At $\omega\ne e$ the substitution $n=b^{-1/2}v$
and dominated convergence theorem give
\[
 \sqrt b\int_{-\rho_0}^{\rho_0}
 (1+n)^{d-1}e^{-bU_\nu((1+n)\omega)}\dd n
 \longrightarrow \sqrt{\pi}\,
 \left[4\alpha_\nu|\omega-e|^{2\nu}|\omega-2e|^2\right]^{-1/2}.
\]
The left side is bounded by $C$ for $\nu=0$ and by $C/s$ for $\nu=1$
by \eqref{eq:normal}. In the latter case $s^{-1}$ is integrable for
$d\ge3$. Integrating on the sphere yields $M_A(b)\sim c_A b^{-1/2}$.

For $d=2$, $\nu=1$, the two angular branches give
$\mathrm d\omega=2(1-s^2/4)^{-1/2}\dd s$ when integrating functions of
$s$. Fix small $\tau>0$. On $|n|,s\le\tau$ the volume element is
$2(1+\mathcal O(\tau))\dd n\dd s$ and, by \eqref{eq:angular},
\[
 U_1((1+n)\omega)=4\alpha_1(1+\mathcal O(\tau))\,n^2\left(n^2+s^2\right).
\]
The rest of the tube has integral $\mathcal O_\tau(b^{-1/2})$ by
\eqref{eq:normal} for $s\ge\tau$ and by exponential decay for
$|n|\ge\tau$. For $k>0$ fixed and
$b^{-1/4}\log b\le s\le\tau$, substitution $y=\sqrt b\,s n$ gives
\[
 \sqrt b\,s\int_{-\tau}^{\tau} e^{-bk n^2(n^2+s^2)}\dd n
 =\int_{-\tau\sqrt b\,s}^{\tau\sqrt b\,s}
   e^{-k y^2-k y^4/(b s^4)}\dd y \longrightarrow\sqrt{\pi/k},
\]
uniformly in $s$, since $bs^4\ge(\log b)^4$ and the integration limits
tend uniformly to infinity in absolute value. Below this range
\eqref{eq:normal} gives $\mathcal O(b^{-1/2}(1+\log\log b))$ after integration.
The integral of $s^{-1}$ over the stated range is
$(\log b)/4+o(\log b)$. Squeezing between the two values
$k=4\alpha_1(1\pm C\tau)$ and sending $\tau\downarrow0$ yields
$M_A(b)\sim [\sqrt{\pi}/(4\sqrt{\alpha_1})]b^{-1/2}\log b$.
Together with \eqref{eq:pointmass} this proves the mass equivalences.
In the planar case $\nu=1$, for $0<\varepsilon<\min(r_1-1,1)/2$, we also have
\begin{equation}\label{eq:regular-arc-mass}
 \int_{E_A^*\cap\{|x-e|>\varepsilon\}}e^{-bU_1(x)}\dd x
       \asymp_\varepsilon b^{-1/2}.
\end{equation}
Indeed, fix $0<\delta<\min(r_1-1,1/2)$. On $|r-1|<\delta$ and
$|r\omega-e|>\varepsilon$, the factorization in \eqref{eq:model} gives
$c_\varepsilon(r-1)^2\le U_1(r\omega)\le C(r-1)^2$ since
$|r\omega-2e|\ge1-\delta$. The Gaussian integral in $r$ gives the
upper bound, and the compact remainder $\{|x|\le r_1,\ ||x|-1|\ge\delta\}$
has a positive minimum loss. For the lower bound restrict to the arc
$|\omega+e|\le1/2$ and $|r-1|\le b^{-1/2}$. There
$|r\omega-e|\ge2-1/2-b^{-1/2}>\varepsilon$ and $bU_1\le C$, so the
integral is bounded below by a constant times $b^{-1/2}$.

\noindent\textbf{Step 3. Capacity in part \textup{(ii)}.}\enspace
For the capacity upper bound let $f$ be one below $r_\nu-b^{-1/2}$,
zero above $r_\nu+b^{-1/2}$, and linear between these radii.
For all large $b$ this test function has the prescribed values on both
cores. Its gradient has magnitude $\sqrt b/2$ almost everywhere on
the annulus $\{x:\left||x|-r_\nu\right|<b^{-1/2}\}$ and vanishes outside it.
For $|r-r_\nu|<b^{-1/2}$, Taylor's theorem at the axial maximum and
\eqref{eq:angular} give
\[
 w_\nu(r)\ge h-C/b,\qquad U_\nu(r\omega)\ge w_\nu(r)+c s^2 .
\]
Here the angular coefficient can be bounded below uniformly by using
the $2rs^2$ term of $|r\omega-2e|^2$ and $r_\nu\in(1,2)$.
The angular integral satisfies
\[
 \int_{S^{d-1}}e^{-cb|\omega-e|^2}\dd\omega=\mathcal O(b^{-(d-1)/2}).
\]
Consequently
\[
 \cE_b(f)\le C b^{-1}\,b\,b^{-1/2}\,b^{-(d-1)/2}e^{-bh}.
\]
For the reverse bound use the shrinking cap
$\Gamma_b=\left\{\omega\in S^{d-1}:|\omega-e|\le b^{-1/2}\right\}$.
For $\omega\in\Gamma_b$ the endpoints $\omega,2\omega$ of the radial segment lie in the interiors of
the respective cores for large $b$. For any admissible $f$ the one-dimensional
Sobolev restriction and the Cauchy--Schwarz inequality give, for almost
every such $\omega$,
\begin{equation}\label{eq:ray}
 1\le
 \left(\int_1^2|\partial_r f|^2e^{-bU_\nu(r\omega)}r^{d-1}\dd r\right)
 \left(\int_1^2e^{bU_\nu(r\omega)}r^{1-d}\dd r\right).
\end{equation}
For $\omega\in\Gamma_b$ and $1\le r\le2$, the two factors in
\eqref{eq:angular} are polynomials in $s^2$ with bounded coefficients.
Thus $0\le U_\nu(r\omega)-w_\nu(r)\le C|\omega-e|^2\le C/b$.
The nondegenerate unique maximum gives $w_\nu(r)\le h-c(r-r_\nu)^2$
on $[1,2]$, after decreasing $c$. Hence the second integral in
\eqref{eq:ray} is at most $C b^{-1/2}e^{bh}$, uniformly on $\Gamma_b$.
For polar angle $\vartheta$ from $e$, $|\omega-e|=2\sin(\vartheta/2)$.
Thus, with $\vartheta_b=2\arcsin(b^{-1/2}/2)\asymp b^{-1/2}$,
\[
 |\Gamma_b|=\left|S^{d-2}\right|\int_0^{\vartheta_b}(\sin\vartheta)^{d-2}\dd\vartheta
 \asymp \vartheta_b^{d-1}\asymp b^{-(d-1)/2}.
\]
Integrating the lower bound on the first factor of \eqref{eq:ray}
over $\Gamma_b$ gives, for every admissible $f$,
\[
 \cE_b(f)\ge b^{-1}\int_{\Gamma_b}\int_1^2
 |\partial_r f|^2e^{-bU_\nu(r\omega)}r^{d-1}\dd r\dd\omega
 \ge c b^{-1/2} e^{-bh}|\Gamma_b|\ge c' b^{-d/2}e^{-bh}.
\]
Taking the infimum over $f$ and using the upper bound proves
\eqref{eq:captail} and completes part \textup{(ii)}.

\noindent\textbf{Step 4. Growth and anchor conditions in part \textup{(iii)}.}\enspace
At infinity, the leading homogeneous term is $\alpha_\nu|x|^{k_\nu}$ with
$k_\nu=6+2\nu$, so
\[
 x\cdot\nabla U_\nu(x)=k_\nu \alpha_\nu |x|^{k_\nu}+\mathcal O\left(|x|^{k_\nu-1}\right).
\]
Consequently $x\cdot\nabla U_\nu(x)\ge(k_\nu \alpha_\nu/2)|x|^{k_\nu}$
for sufficiently large $|x|$, which implies \ref{hyp:tail}. The
polynomial also satisfies $U_\nu(x)\le C(1+|x|)^{k_\nu}$. For $k=k_\nu$,
\[
 \nabla^2 |x|^k=k|x|^{k-2}I_d+k(k-2)|x|^{k-4}xx^\top .
\]
The Hessian of $U_\nu-\alpha_\nu|x|^k$ has norm at most $C|x|^{k-3}$ for
$|x|\ge1$. Thus 
\[
\nabla^2U_\nu(x)\succeq
\left(\alpha_\nu k |x|^{k-2}-C|x|^{k-3}\right)I_d\succeq0,
\]
outside a fixed ball.
On its closure the smallest eigenvalue has a finite minimum, yielding
the global lower Hessian bound in part \textup{(iii)}.

To verify \eqref{eq:anchor}, choose anchors at $e$ and $2e$.
Every $x\in\overline E_i$ has a path to its anchor on which $U_\nu\le
U_\nu(x)$. For $x\ne0$, we first rotate on the sphere of radius $|x|$
toward $|x|e$, decreasing $|\omega-e|$ in \eqref{eq:angular}. The
subsequent axial segment ends at $e$ for $E_A$ and at $2e$ for $E_B$.
On $[0,1)$ the sum of the first two terms in \eqref{eq:axialderivative}
is at most $4r/(r^2-1)\le0$ and the third is negative. On $(2,\infty)$
all three terms are positive. Together with the sign change at $r_\nu$
on $(1,2)$, this shows that $U_\nu$ decreases along each axial segment.
At $x=0$ only the axial segment is needed, and at $r=r_\nu$ either
descent is available. For each sufficiently small core we choose an open
neighborhood $G_i$ with $\overline{G_i}\subset E_i^\circ$ and
$\sup_{x\in G_i}U_\nu(x)<\delta$. Choose a ball $J_i$ about the anchor with
$\overline{J_i}\subset D_i^\circ$ and $\sup_{x\in J_i}U_\nu(x)<\delta/4$.

For each such path, continuity gives a finite chain of intersecting balls,
intersected with $\Omega$ at the outer boundary, connecting a neighborhood
$P_x$ of $x$ to $J_i$. The balls can be chosen so that their union $S_x$
satisfies 
\[
\sup_{y\in S_x}U_\nu(y)-\inf_{y\in P_x}U_\nu(y)<\delta.
\]
Indeed, the path lies in
$\{U_\nu\le U_\nu(x)\}$, so its compact image has a neighborhood on which
$U_\nu<U_\nu(x)+\delta/4$. Choose the chain in this neighborhood with
$U_\nu>U_\nu(x)-\delta/4$ on $P_x$, and append $J_i$, where $U_\nu<\delta/4$.
Each pair of consecutive sets has an intersection of positive volume. For adjacent sets $P,Q$ with
unweighted averages $f_P,f_Q$,
\[
 |f_P-f_Q|^2\le\frac{2}{|P\cap Q|}
  \left(\int_P|f-f_P|^2\dd x+\int_Q|f-f_Q|^2\dd x\right).
\]
For a convex ball intersection $P$, Jensen's inequality and integration
along segments give
\begin{align}
 \int_P|f-f_P|^2\dd x
 &\le\frac{(\operatorname{diam}(P))^2}{|P|}
     \int_0^1\int_P\int_P|\nabla f((1-u)x+uy)|^2\dd x\dd y\dd u\nonumber\\
 &\le 2^d\left(\operatorname{diam}(P)\right)^2\int_P|\nabla f|^2\dd x .
 \label{eq:convex-mean}
\end{align}
For the last inequality change $x$ to $(1-u)x+uy$ when $u\le1/2$ and
change $y$ when $u>1/2$. Convexity keeps the new variable in $P$ and
each Jacobian factor is at most $2^d$. Approximation by smooth functions
extends this inequality to $H^1(P)$.
Write the chain as $P_0=P_x,\ldots,P_m=J_i$ and
$S_x=\bigcup_{j=0}^{m}P_j$. For a point in $P_0$, telescope
\[
f-a_i(f)=(f-f_{P_0})+\sum_{j=0}^{m-1}\left(f_{P_j}-f_{P_{j+1}}\right).
\]
By the Cauchy--Schwarz inequality, the overlap bound and
\eqref{eq:convex-mean},
\begin{align}
 \int_{P_x}|f-a_i(f)|^2\dd x
 &\le(m+1)\left(\int_{P_0}|f-f_{P_0}|^2\dd x+
 |P_0|\sum_{j=0}^{m-1}|f_{P_j}-f_{P_{j+1}}|^2\right)\nonumber\\
 &\le C_x\int_{S_x}|\nabla f|^2\dd x .\label{eq:anchor-chain}
\end{align}
The choice $\sup_{y\in S_x}U_\nu(y)-\inf_{y\in P_x}U_\nu(y)<\delta$ then gives
\begin{equation}\label{eq:anchor-patch}
 \int_{P_x}|f-a_i(f)|^2\dd\mu_b
 \le C_x e^{b\left(\sup_{y\in S_x}U_\nu(y)-\inf_{y\in P_x}U_\nu(y)\right)}
        \int_{S_x}|\nabla f|^2\dd\mu_b
 \le C_x b e^{\delta b}\cE_b(f).
\end{equation}
For each $i\in\{A,B\}$, compactness of $\overline E_i$ gives a finite
subcover by the relative neighborhoods centered at $x_{i,1},\ldots,x_{i,N_i}$.
Their intersections $P_{i,k}:=P_{x_{i,k}}$ with $\Omega$ cover $E_i$.
By nonnegativity of the integrands and \eqref{eq:anchor-patch},
\begin{align*}
 \sum_{i\in\{A,B\}}\int_{E_i}|f-a_i(f)|^2\dd\mu_b
 &\le \sum_{i\in\{A,B\}}\sum_{k=1}^{N_i}
          \int_{P_{i,k}}|f-a_i(f)|^2\dd\mu_b\\
 &\le \left(\sum_{i\in\{A,B\}}\sum_{k=1}^{N_i}C_{x_{i,k}}\right)
            b e^{\delta b}\cE_b(f).
\end{align*}
The finite sum defines $C_{R,\delta}$ in \eqref{eq:anchor}. The chains,
their diameters and their overlap volumes were chosen before $b$, so this
constant works for every $b\ge1$. Taking $\delta=h/100$ gives the estimate
at the tolerance required for passage.

For \ref{hyp:objective}, fix any sufficiently small $\delta>0$.
Since $U_\nu=0$ on the compact set $K_i\subset E_i^\circ$, choose
$\rho>0$ small enough that 
\[
\left\{x:\dist(x,K_i)\le2\rho\right\}
\subset E_i^\circ\cap\left\{U_\nu<\delta/4\right\},
\]
for both wells.
Take 
\[
D_i:=\left\{x:\dist(x,K_i)\le\rho\right\}, 
\qquad 
G_i:=\left\{x:\dist(x,K_i)<2\rho\right\},
\]
and $J_i:=B(z_i,\rho/2)$, where $z_A=e$ and $z_B=2e$.
The downhill paths to $z_i$ then give \eqref{eq:anchor-patch} and the
finite-cover estimate at this $\delta$. The radial sets $E_i$ are fixed,
so $M_i(b)=\mu_b(E_i)$ has the asymptotic obtained in Step~2.
Moreover, $d_\rho:=\min_{x\in\overline\Omega\setminus(D_A^\circ\cup D_B^\circ)}
U_\nu(x)>0$, since the compact set in this minimum contains no zero of $U_\nu$.
By \eqref{eq:core-mass} and \eqref{eq:masstail},
\[
 0\le 1-\frac{\mu_b(D_i)}{M_i(b)}
 \le \frac{|\Omega|e^{-bd_\rho}}{M_i(b)}
 \le C e^{-bd_\rho}b^{\lambda_i}(\log b)^{1-m_i}\longrightarrow0 .
\]
Thus each such core has the mass exponents in \eqref{eq:modelmass}.
Together with the polynomial growth of $U_\nu$ and the tail bound above,
this verifies \ref{hyp:objective}.
The axial segment from $e$ to $2e$ lies in
$\{U_\nu\le h\}$ by \eqref{eq:model}, and connects the two anchor
centers in $\Omega$. Thus the connection condition of
Theorem~\ref{thm:selection} holds with $H=h$.

\noindent\textbf{Step 5. Accessibility in part \textup{(iii)}.}
Fix $u,\varepsilon>0$, let $\zeta=\min(1,\varepsilon)$ and write
$K=K_A\cup K_B$. Choose a small fixed $r_0>0$ and let
$L=\sup_{\dist(x,K)\le r_0}\|\nabla^2 U_\nu(x)\|_{\rm op}$.
For $y\in G=\{y:\dist(y,K)<r_G\}$, with $0<r_G<r_0$, choose a nearest
zero $z$. On the unit-time segment $\phi(v)=y+v(z-y)$, the gradient
vanishes at $z$ and $|\nabla U_\nu(\phi(v))|\le L|\phi(v)-z|$.
Consequently its action in \eqref{eq:action} satisfies
\[
 \frac14\int_0^1|\dot\phi(v)+\nabla U_\nu(\phi(v))|^2\dd v
 \le (1+L)^2 r_G^2/4 .
\]
If $z\in S^{d-1}$, follow a shortest great-circle arc from $z$ to
$-e$ at constant speed over time $S$. The gradient is zero along the
arc, so its action is its squared length divided by $4S$, at most
$\pi^2/(4S)$. If $z=2e$, wait there for time $S$ at zero cost.

For the remaining segments use $(a,\omega)=(1,-e)$ or $(2,e)$
according to the well, and set $V(r)=U_\nu(r\omega)$. First move from
$a\omega$ to $(a+l)\omega$ in one unit of time, where $0<l<r_0$.
The same segment estimate bounds its action by $(1+L)^2l^2/4$.
Choose $r_G,l$ small and $S$ large enough that
\[
 (1+L)^2(r_G^2+l^2)/4+\pi^2/(4S)\le\zeta/4,\qquad
 V(a+l)<u+\zeta/4
\]
on both rays. For $r>a$, the nonconstant factors of $V$ in
\eqref{eq:model} are positive with positive derivatives, so $V'(r)>0$
and $V(r)\to\infty$. There is a unique $R_a>a+l$ with
$V(R_a)=u+\zeta/4$. By axial symmetry
$\nabla U_\nu(r\omega)=V'(r)\omega$. Following $\dot r=V'(r)$ from
$a+l$ to $R_a$ therefore takes time $T_a$ and costs
\[
 T_a=\int_{a+l}^{R_a}\frac{\dd r}{V'(r)}<\infty,\qquad
 \frac14\int_0^{T_a}|2\nabla U_\nu(r(v)\omega)|^2\dd v
 =\int_{a+l}^{R_a} V'(r)\dd r=u+\zeta/4-V(a+l).
\]
Here $V'$ has a positive minimum on the compact interval of integration.
Wait an additional $\max(T_1,T_2)-T_a$ at the respective zero before
leaving it. Every path then has the same duration $2+S+\max(T_1,T_2)$,
terminal energy $u+\zeta/4$ and action at most $u+\zeta/2$.
This verifies \eqref{eq:action} with $\delta_{\rm end}=\zeta/4$ and
completes part \textup{(iii)}.
\end{proof}

\subsection{Verification for the three-component polynomial}\label{sub:threeproof}

For the polynomial $Q$ in \eqref{eq:three-model}, the Gibbs mass near
each of its three zero components determines the occupation rates in
\eqref{eq:three-rates}.

\begin{lemma}[Two circles and a point]\label{lem:three-polynomial}
Let $V_1,V_2,V_3$ be disjoint compact neighborhoods of $S^1$, $2S^1$ and
$\{3e\}$, respectively, each containing its component in its interior.
Write $M_i(b)=\int_{V_i} e^{-bQ(x)}\dd x$. There are constants $c_1,c_2,c_3>0$
such that, as $b\to\infty$,
\[
 M_1(b)\sim c_1 b^{-1/2}\log b,\qquad
 M_2(b)\sim c_2 b^{-1/2},\qquad M_3(b)\sim c_3 b^{-1}.
\]
Moreover, $Q$ satisfies \ref{hyp:tail} and \ref{hyp:connect} with
$H=\max_{1\le r\le3}Q(re)$. Consequently \eqref{eq:three-rates} holds
under \eqref{eq:coolgeneral} for $E>3H/2$.
\end{lemma}

\begin{proof}
First take $V_1,V_2$ to be small closed tubes and $V_3$ a small
closed ball about $3e$. Near $S^1$ we have
$Q=F U_1$, where by \eqref{eq:model} and \eqref{eq:three-model},
\[
 F(x)=\frac{H_1}{h}\,
      \frac{(|x|^2-4)^2|x-3e|^2}{|x-2e|^2}>0 .
\]
Take the first tube inside $E_A^*$. For any fixed small $\varepsilon>0$,
\eqref{eq:regular-arc-mass} with $b$ replaced by $b\min_{V_1}F$ gives
$\int_{V_1\setminus B(e,\varepsilon)}e^{-bQ}\dd x
=\mathcal O_\varepsilon(b^{-1/2})$. The same estimate holds with $Q$
replaced by $U_1$. Given $0<\alpha<F(e)$ choose $B(e,\varepsilon)
\subset V_1$ so that $|F-F(e)|\le\alpha$ on the ball. Integrating
$e^{-b(F(e)+\alpha)U_1}\le e^{-bQ}\le e^{-b(F(e)-\alpha)U_1}$ there
and using Proposition~\ref{prop:geometry}(ii) gives
\[
 \frac{c_A}{\sqrt{F(e)+\alpha}}
 \le\liminf_{b\to\infty}\frac{\sqrt b\,M_1(b)}{\log b}
 \le\limsup_{b\to\infty}\frac{\sqrt b\,M_1(b)}{\log b}
 \le\frac{c_A}{\sqrt{F(e)-\alpha}},
\]
where $c_A$ is the circle coefficient for $U_1$. Letting $\alpha\downarrow0$
gives $c_1=c_A/\sqrt{F(e)}=\sqrt{\pi}/24$, since $F(e)=36/\alpha_1$
and $c_A=\sqrt{\pi}/(4\sqrt{\alpha_1})$ for the planar $U_1$.

Near $2S^1$ write $Q(r\omega)=(r-2)^2 F_2(r,\omega)$, where
$F_2>0$ is smooth. Near $3e$ write $Q(x)=|x-3e|^2 F_3(x)$ with
$F_3(3e)>0$. In polar coordinates on the second tube set
$v:=\sqrt b(r-2)$, and in the ball set $y:=\sqrt b(x-3e)$.
Uniform positive lower bounds on $F_2,F_3$ give integrable Gaussian
majorants after these substitutions. Dominated convergence theorem gives
\[
 \sqrt b\,M_2(b)\longrightarrow
 2\int_{S^1}\sqrt{\pi/F_2(2,\omega)}\dd\omega,\qquad
 b M_3(b)\longrightarrow \pi/F_3(3e)=\pi/6400.
\]
The integrals outside smaller fixed neighborhoods of the respective
zeros are exponentially small on compact sets. Thus the three
equivalents hold for any disjoint compact neighborhoods as in
\eqref{eq:localweights}.

The leading term of $Q$ at infinity is $|x|^{12}$, so
$x\cdot\nabla Q(x)=12|x|^{12}+\mathcal O(|x|^{11})$ verifies
\ref{hyp:tail}. For $x=r\omega$ and $a\in\{1,3\}$,
\[
 |r\omega-ae|^2=(r-a)^2+ar|\omega-e|^2.
\]
Thus $Q$ is nonincreasing along a shortest arc from $r\omega$ to $re$.
On the positive axis let
\[
 q(r):=Q(re)=(r+1)^2(r-1)^4(r+2)^2(r-2)^2(r-3)^2 .
\]
For $r\ge0$ with $q(r)>0$ its logarithmic derivative satisfies
\begin{align*}
 D(r):=\frac{q'(r)}{q(r)}
 &=\frac{2}{r+1}+\frac{4}{r-1}+\frac{2}{r+2}
                      +\frac{2}{r-2}+\frac{2}{r-3},\\
 D'(r)&=-\frac{2}{(r+1)^2}-\frac{4}{(r-1)^2}
        -\frac{2}{(r+2)^2}-\frac{2}{(r-2)^2}-\frac{2}{(r-3)^2}<0.
\end{align*}
For $i=1,2$ we have $D(i+)=+\infty$ and $D((i+1)-)=-\infty$.
There is therefore a unique $r_i\in(i,i+1)$ with $D(r_i)=0$, and
$q'$ is positive on $(i,r_i)$ and negative on $(r_i,i+1)$.
Also $D(r)\le D(0)=-8/3$ on $[0,1)$ and $D(r)>0$ for $r>3$.
For $\Omega=B(0,R)$ with $R>3$, let
\[
 E_1:=\Omega\cap\{|x|<r_1\},\qquad
 E_2:=\Omega\cap\{r_1\le |x|<r_2\},\qquad
 E_3:=\Omega\cap\{|x|\ge r_2\}.
\]
Writing $z_i=ie$ for $1\le i\le3$, these signs give, for every
$x\in\overline E_i$,
\[
 \max_{\min(|x|,i)\le r\le\max(|x|,i)}q(r)=q(|x|)\le Q(x).
\]
The rotation followed by this radial segment therefore joins $x$ to
$z_i$ inside $\overline\Omega$ with maximum loss $Q(x)$.

Fix $\delta>0$. Choose small smooth cores and open neighborhoods with
$K_i\subset D_i^\circ$, $D_i\subset G_i$, $\overline G_i\subset E_i^\circ$,
and $\sup_{y\in G_i}Q(y)<\delta/4$, and choose a ball $J_i$ about $z_i$ in $D_i^\circ$.
The downhill paths just constructed satisfy \eqref{eq:downhill-path}. In the proof of \eqref{eq:anchor-chain},
the only property of the potential used in weighting the chain is
$\sup_{y\in S_x}Q(y)-\inf_{y\in P_x}Q(y)<\delta$, which follows by continuity along
each such path. Thus \eqref{eq:anchor} holds for $U=Q$.
The three centers belong to
$\{re:1\le r\le3\}\subset\Omega\cap\{Q<H+\delta\}$, since
$\max_{1\le r\le3}q(r)=H$. Thus \ref{hyp:connect} holds.
Substituting the three mass equivalents into \eqref{eq:selection-rate}
gives \eqref{eq:three-rates}.
\end{proof}

\section{Proofs of the Passage Criterion and Well Selection}\label{sub:pathproof}

\subsection{The spectrum for absorption at the opposite core}\label{sub:frozen}
Fix $\delta=h/100$ and a reflecting ball as in \ref{hyp:anchor}.
For the short crossing windows used below we need the first eigenvalue
and its pointwise coefficient when the opposite core is absorbing.

\begin{proposition}[Killed spectrum and survival]\label{prop:frozen}
Assume \ref{hyp:anchor}--\ref{hyp:asym} and fix $i\ne j$. For large $b$,
let $\kappa_1,\kappa_2$ be the first two eigenvalues, counted with
multiplicity, of the operator $H_{D_j}$ for absorption at $D_j$, and let $\phi\ge0$ be an $L^2(\mu_b)$-normalized ground state.
The eigenvalues satisfy
\begin{equation}\label{eq:eig}
 \kappa_1\sim\frac{C_b}{M_i(b)},\qquad
 \kappa_2\ge c b^{-1}e^{-\delta b}.
\end{equation}
With $\mathbf e_j=\one_{\Omega\setminus D_j}$, the ground state satisfies
\begin{equation}\label{eq:coef}
 \sup_{x\in D_i}\left|\phi(x)\langle\phi,\mathbf e_j\rangle-1\right|
 \le C e^{-9hb/20}.
\end{equation}
For all $s\ge2$,
\begin{equation}\label{eq:survival}
 \sup_{x\in D_i}\left|\Prob_x^b\left(\tau_{D_j}>s\right)
     -e^{-s\kappa_1}\phi(x)\langle\phi,\mathbf e_j\rangle\right|
 \le e^{C_R b-(s-1)\kappa_2}.
\end{equation}
\end{proposition}

\begin{proof}
For $0\ne f\in\mathcal V_{D_j}$ let $\mathcal R_b(f):=\cE_b(f)/\|f\|_2^2$.
The min--max principle for this nonnegative operator with compact resolvent
\cite[Section~4.4, Theorem~4.14]{Teschl2014} gives
\[
 \kappa_1=\inf_{0\ne f\in\mathcal V_{D_j}}\mathcal R_b(f),\qquad
 \kappa_2=\inf_{S\subset\mathcal V_{D_j},\dim S=2}
                  \ \sup_{0\ne f\in S}\mathcal R_b(f).
\]
Every admissible capacity test function has $f=1$ on $D_i$ and
$\|f\|_2^2\ge\mu_b(D_i)$, so that
$\kappa_1\le\cE_b(f)/\mu_b(D_i)$. Taking the infimum over these
functions gives the first inequality below. For the second, every
two-dimensional $S$ contains a nonzero $f$ with $a_i(f)=0$, since
$a_i$ is one linear functional. Also $a_j(f)=0$ because $f=0$ on $D_j$.
Equation~\eqref{eq:anchor} therefore gives
$\|f\|_2^2\le C_R b e^{\delta b}\cE_b(f)$ for this $f$.
Taking first the supremum over $S\setminus\{0\}$ and then the infimum
over $S$ yields
\begin{equation}\label{eq:rayleigh}
 \kappa_1\le C_b/\mu_b(D_i),\qquad
 \kappa_2\ge \left(C_R b e^{\delta b}\right)^{-1}.
\end{equation}
In particular $\kappa_1<\kappa_2$ for large $b$ by
\eqref{eq:masstail} and \eqref{eq:captail}. Choose a real, normalized
minimizer $u$ for $\kappa_1$. The Sobolev chain rule gives
$\cE_b(|u|)=\cE_b(u)$, and $\||u|\|_2=\|u\|_2=1$.
Hence $\phi=|u|$ is a nonnegative normalized minimizer.
Set $a_i:=a_i(\phi)$ and use zero extensions throughout. Let $d_b:=(C_R b e^{\delta b}\kappa_1)^{1/2}$.
By \eqref{eq:anchor} and the reverse triangle inequality,
\begin{equation}\label{eq:phiL}
 \left\|\phi-a_i\one_{E_i}\right\|_2\le d_b,\qquad
 \left|a_i\sqrt{M_i(b)}-1\right|\le d_b .
\end{equation}
By \eqref{eq:rayleigh}, \eqref{eq:masstail} and \eqref{eq:captail},
$d_b\le C b^N e^{-(h-\delta)b/2}$ for some fixed $N$.
Both $a_i$ and $1/a_i$ are bounded by powers of $b$ for all large $b$.

Apply \eqref{eq:corepoint} with $\ell=\kappa_1$ and $a=a_i$.
By \eqref{eq:phiL} and $G_i\subset E_i$, this gives
\begin{equation}\label{eq:phiinf}
 \sup_{x\in D_i}|\phi(x)-a_i|\le C b^{d/2}e^{\delta b/2}d_b+
                                 C b^{-1}\kappa_1 a_i .
\end{equation}
Now $u=\min(1,\phi/\inf_{D_i}\phi)$ is admissible for the capacity, since
$\inf_{x\in D_i}\phi(x)=(1+o(1))a_i>0$. Consequently
$C_b(\inf_{x\in D_i}\phi(x))^2\le\cE_b(\phi)=\kappa_1$.
Since $a_i^2M_i(b)\to1$ by \eqref{eq:phiL}, the two Rayleigh bounds
and \eqref{eq:core-mass} give
\[
 1+o(1)=M_i(b)\left(\inf_{x\in D_i}\phi(x)\right)^2
 \le \frac{\kappa_1 M_i(b)}{C_b}
 \le \frac{M_i(b)}{\mu_b(D_i)}=1+o(1).
\]
This proves the first assertion of \eqref{eq:eig}. Moreover
\[
 |\langle\phi,\mathbf e_j\rangle-a_i M_i(b)|
       \le |\Omega|^{1/2}d_b,\qquad
 \left|a_i^2M_i(b)-1\right|\le (2+d_b)d_b .
\]
Let $J:=\langle\phi,\mathbf e_j\rangle$. Since
$|J|\le|\Omega|^{1/2}$, the triangle inequality gives
\[
 \sup_{x\in D_i}|\phi(x)J-1|
 \le |J|\sup_{x\in D_i}|\phi(x)-a_i|
      + a_i|J-a_i M_i(b)|+\left|a_i^2M_i(b)-1\right|.
\]
Using $|J|\le|\Omega|^{1/2}$ and \eqref{eq:phiL}--\eqref{eq:phiinf},
we obtain
\begin{align*}
 \sup_{x\in D_i}\left|\phi(x)J-1\right|
 &\le C_R\left(b^{d/2}e^{\delta b/2}d_b+b^{-1}\kappa_1 a_i
                      +a_i d_b+(2+d_b)d_b\right)\\
 &\le C b^N\left(e^{-(h-2\delta)b/2}+e^{-hb}
                           +e^{-(h-\delta)b/2}\right)
 \le C' b^N e^{-(h-2\delta)b/2}.
\end{align*}
Here \eqref{eq:rayleigh}, \eqref{eq:masstail} and \eqref{eq:captail}
bound $\kappa_1$ by a polynomial in $b$ times $e^{-hb}$.
Since $(h-2\delta)/2=0.49h>9h/20$, the polynomial is absorbed in
\eqref{eq:coef}.

Let $\Pi_\phi f=\phi\langle\phi,f\rangle$. On $\{\phi\}^\perp$ the spectrum of $H_{D_j}$ lies in $[\kappa_2,\infty)$.
The spectral theorem \cite[Theorem~3.6]{Teschl2014} and \eqref{eq:smoothing}
therefore give
\[
 \left\|e^{-sH_{D_j}}(I-\Pi_\phi)\mathbf e_j\right\|_\infty
 \le e^{C_R b-(s-1)\kappa_2}\|\mathbf e_j\|_2 .
\]
Use $\|\mathbf e_j\|_2\le|\Omega|^{1/2}$, increase $C_R$ and apply
\eqref{eq:probsemi} to obtain \eqref{eq:survival}.
\end{proof}

\subsection{Passage probabilities during cooling}\label{sub:windows}
Under \ref{hyp:tail}--\ref{hyp:asym}, take $E=h$ as in
\eqref{eq:beta}. Fix a reflecting ball $\Omega$ and denote the annealing law by
$\Prob^R_{t,x}$. Let $L(t):=t^{3/5}$ and define
\begin{equation}\label{eq:rates}
 r_i(t):=\frac{C_{\beta(t)}}{M_i(\beta(t))},\qquad
 \varrho_i(t):=\frac{1}{t(\log t)^{p_i}(\log\log t)^{q_i}} .
\end{equation}
By \eqref{eq:masstail}, \eqref{eq:captail} and \eqref{eq:beta},
\begin{align*}
 r_i(t) &\asymp (\beta(t))^{\lambda_i-d/2}
       (\log\beta(t))^{1-m_i}e^{-h\beta(t)},\\
 e^{-h\beta(t)} &= t^{-1}(\log t)^{-\gamma}(\log\log t)^{-\eta}.
\end{align*}
Since $\beta(t)\sim(\log t)/h$, it follows that $r_i\asymp\varrho_i$
with the exponents of \eqref{eq:indices}.
In particular $L(t)r_i(t)=t^{-2/5+o(1)}$. For $t\le v\le t+4L(t)$
we have $1\le v/t\le1+4t^{-2/5}$. Thus $v/t$, $\log v/\log t$ and
$\log\log v/\log\log t$ all converge to one uniformly on this interval.
By \eqref{eq:rates},
\[
 \frac{\varrho_i(v)}{\varrho_i(t)}
 =\frac{t}{v}\left(\frac{\log t}{\log v}\right)^{p_i}
       \left(\frac{\log\log t}{\log\log v}\right)^{q_i}=1+o(1)
\]
uniformly there. Using $r_i\asymp\varrho_i$ and $L(v)/L(t)=(v/t)^{3/5}$
gives constants independent of the starting time such that
\begin{equation}\label{eq:window-rate-comparison}
 c L(t)r_i(t)\le L(v)r_i(v)\le C L(t)r_i(t)
 \qquad(t\le v\le t+4L(t))
\end{equation}
for all sufficiently large $t$.
To estimate passages during cooling, we compare the process on each
window with the diffusion frozen at inverse temperature $\beta(t)$ and
use the survival bounds \eqref{eq:survival} and \eqref{eq:both}.

\begin{lemma}[Annealing window]\label{lem:window}
Assume \ref{hyp:anchor}--\ref{hyp:asym} and \eqref{eq:beta}. Fix a reflecting ball on which
\eqref{eq:anchor}, \eqref{eq:masstail} and \eqref{eq:captail} hold. Uniformly for $x\in D_i$ and $L(t)/2\le s\le4L(t)$,
\begin{equation}\label{eq:window}
 \Prob^R_{t,x}(\tau_{D_j}\le s)\asymp L(t) r_i(t)\qquad(i\ne j).
\end{equation}
For every $m>0$ we also have
\begin{equation}\label{eq:quick}
 \sup_{x\in\overline\Omega}
 \Prob^R_{t,x}\left(\tau_{D_A\cup D_B}> L(t)/2\right)=\mathcal O_m(t^{-m}).
\end{equation}
\end{lemma}
\begin{proof}
First freeze the inverse temperature at $b=\beta(t)$, and take
$L(t)/3\le u\le5L(t)$. Equation \eqref{eq:eig} gives
$u\kappa_1\asymp L(t) r_i(t)=o(1)$ and
$u\kappa_2\ge t^{3/5-1/100+o(1)}$.
The error in \eqref{eq:coef} is $\mathcal O\left(t^{-9/20+o(1)}\right)=o(L(t)r_i(t))$.
The right-hand side of \eqref{eq:survival} is smaller than any negative
power of $t$ since $b=\mathcal O(\log t)$. Subtracting the survival probability
from one and using $1-e^{-u\kappa_1}\sim u\kappa_1$ yields
\begin{equation}\label{eq:frozenwindow}
 \Prob_x^{\beta(t)}\left(\tau_{D_j}\le u\right)\asymp L(t)r_i(t)
 \qquad(x\in D_i).
\end{equation}
Equation \eqref{eq:both} likewise bounds the frozen avoidance probability
of both cores by $\mathcal O_m(t^{-m})$ throughout this range.

For the reflected process started from $x$ at time $t$, let
$u(v):=\int_t^v b/\beta(w)\dd w$ and let $v(u)$ be its inverse.
Set $Y_u:=X_{v(u)}$, $\widetilde\ell_u:=\ell^\partial_{v(u)}-\ell^\partial_t$ and
\[
 B_u:=\int_t^{v(u)}\sqrt{b/\beta(w)}\dd W_w,\qquad
 \left\langle B^k,B^l\right\rangle_u
 =\delta_{kl}\int_t^{v(u)} b/\beta(w)\dd w=\delta_{kl}u .
\]
The deterministic integrand gives $B$ independent Gaussian increments,
so $B$ is a standard $d$-dimensional Brownian motion. Since
$v'(u)=\beta(v(u))/b$, changing variables in the reflected equation gives
\begin{equation}\label{eq:window-clock}
 Y_u=x-\int_0^u\frac{\beta(v(w))}{b}\nabla U(Y_w)\dd w
       +\sqrt{2/b}\,B_u-\int_0^u\mathbf n(Y_w)\dd\widetilde\ell_w .
\end{equation}
The outward unit normal is $\mathbf n$. The process $\widetilde\ell$ is
nondecreasing and
\[
 \int_0^u\one_{\{Y_w\notin\partial\Omega\}}\dd\widetilde\ell_w
 =\int_t^{v(u)}\one_{\{X_z\notin\partial\Omega\}}\dd\ell^\partial_z=0 .
\]
Differentiating \eqref{eq:beta} gives $|\beta'(w)|\le C/w$ for large $w$. For $t\le v\le
t+4L(t)$,
\begin{equation}\label{eq:window-clock-bound}
 \left|\beta(v)/b-1\right|\le C\,L(t)/(t\log t),\qquad
 u(t+s)=s\left(1+\mathcal O(L(t)/(t\log t))\right).
\end{equation}
Thus $L(t)/3\le u(t+s)\le5L(t)$ in the range of \eqref{eq:window}.

Let $S=u(t+s)$. Under the frozen law $Q$, write $Y$ for the solution of
\eqref{eq:reflected-sde} on $[0,S]$, driven by a $Q$-Brownian motion $W^Q$.
Its drift at $y$ is $-\nabla U(y)$, and the drift in
\eqref{eq:window-clock} is $-(\beta(v(w))/b)\nabla U(y)$. Both equations
have diffusion matrix $\sqrt{2/b}\,I_d$ and normal reflection.
For the change of measure in Lemma~\ref{lem:likelihood}, the substitution
$\mathrm dW^Q_w=\mathrm dW^P_w+\theta_w\dd w$ adds
$\sqrt{2/b}\,\theta_w$ to the frozen drift. Matching the two drifts at
$Y_w$ gives
\begin{align*}
 \sqrt{2/b}\,\theta_w
 &= -\frac{\beta(v(w))}{b}\nabla U(Y_w)-\bigl(-\nabla U(Y_w)\bigr)\\
 &= \left(1-\frac{\beta(v(w))}{b}\right)\nabla U(Y_w),
 \qquad\qquad 0\le w\le S .
\end{align*}
Thus 
$\theta_w=\sqrt{b/2}\,(1-\beta(v(w))/b)\nabla U(Y_w)$.
By \eqref{eq:window-clock-bound}, $S\le5L(t)$ and
$t\le v(w)\le t+s\le t+4L(t)$ for $0\le w\le S$. Hence
\begin{equation}\label{eq:bracket}
 \begin{aligned}
 \int_0^S|\theta_w|^2\dd w
 &\le \frac{bS}{2}\sup_{y\in\overline\Omega}|\nabla U(y)|^2
         \sup_{t\le v\le t+s}\left|1-\frac{\beta(v)}{b}\right|^2\\
 &\le C_R b L(t)\left(\frac{L(t)}{t\log t}\right)^2
 \le B_t:=C'_R\,t^{-1/5}/\log t .
 \end{aligned}
\end{equation}
Apply Lemma~\ref{lem:likelihood} on the frozen driving filtration with
this $\theta$, $B=B_t$ and $\epsilon=1$ for large $t$. Under the
resulting law $P$, $W^P_u=W^Q_u-\int_0^u\theta_w\dd w$ is Brownian
motion. The reflected path therefore solves \eqref{eq:window-clock}
under $P$, and uniqueness identifies its law with that of the
time-changed annealing process. For every path event $F$ in the common clock,
\begin{equation}\label{eq:compare}
 e^{-1}Q(F)-2e^{-1/(8B_t)}\le P(F)\le e\,Q(F)+2e^{-1/(8B_t)} .
\end{equation}
The error in \eqref{eq:compare} is $o(t^{-m})$ for every $m>0$.
Apply \eqref{eq:frozenwindow} to the hitting event, and \eqref{eq:both}
to the avoidance event at $u(t+L(t)/2)$. This proves
\eqref{eq:window}--\eqref{eq:quick}.
\end{proof}

\subsection{Counting complete crossings}\label{sub:count}
A deterministic window can end while the path is outside both cores. To
retain a well label at each restart, we wait for the first return to their
union after the prescribed window length.
The resulting intervals allow us to compare the sum of the window bounds
with the directional integrals $I_i$ in \eqref{eq:indices}.

\begin{lemma}[Summation of window probabilities]\label{lem:count}
Under the hypotheses of Lemma~\ref{lem:window}, the reflected annealing
diffusion on each ball satisfying those hypotheses obeys the visit and crossing conclusions
of Theorem~\ref{thm:general} from every initial point of the closed ball.
In particular, if $I_i<\infty$, then
\begin{equation}\label{eq:retention}
 \sup_{x\in D_i}\Prob^R_{t,x}(\tau_{D_j}<\infty)
 \le C\int_t^\infty\varrho_i(v)\dd v+C_m t^{1-m}
 \quad (m>1,\ i\ne j)
\end{equation}
for all sufficiently large $t$.
\end{lemma}

\begin{proof}
We divide the proof into several steps.

\noindent\textbf{Step 1. Return times and the directional integrals.}\enspace
Let $D=D_A\cup D_B$. Almost surely $D$ is hit at arbitrarily large times.
Indeed, for any fixed integer $N$ and all sufficiently large integers
$n>N$, the event of avoiding $D$ after $N$ implies avoidance on
$[n,n+L(n)/2]$. Its probability is at most $C_m n^{-m}$ by
\eqref{eq:quick} and the Markov property at $n$. Let $n\to\infty$
and take the countable union over $N$. For a sufficiently large
deterministic time $t_0$, let $T_0:=\inf\{v\ge t_0:X_v\in D\}$ and set
\begin{equation}\label{eq:stops}
 S_n:=T_n+L(T_n),\qquad T_{n+1}:=\inf\{v\ge S_n:X_v\in D\},\qquad n\ge0.
\end{equation}
These are stopping times since $t\mapsto t+L(t)$ is continuous,
increasing and at least $t$, the paths are continuous, and $D$ is
closed. The arbitrarily late visits to $D$ proved above imply by
induction that all $T_n$ are finite almost surely. Let $t=T_n$. By the
strong Markov property at $S_n$, \eqref{eq:quick} and $L(S_n)/2\le L(t)$ give
\begin{equation}\label{eq:wait}
 \Prob^R\left(T_{n+1}>t+2L(t)\mid\cF_{T_n}\right)\le C_m t^{-m}.
\end{equation}
Since $T_n\ge t_0+n$, the upper bounds in \eqref{eq:wait} are summable
for $m>1$. By the Borel--Cantelli lemma and \eqref{eq:stops}, almost surely
$L(T_n)\le T_{n+1}-T_n\le2L(T_n)$ for all sufficiently large $n$.
On each such interval, the rate comparison following \eqref{eq:rates} gives
\[
 \int_{T_n}^{T_{n+1}}\varrho_i(v)\dd v\asymp L(T_n)r_i(T_n).
\]
Summing over $n$ and using \eqref{eq:indices}, we obtain
\begin{equation}\label{eq:randomsum}
 \sum_{n=0}^\infty L(T_n)r_i(T_n)<\infty
 \quad\text{if and only if }\quad I_i<\infty
 \quad\text{almost surely}.
\end{equation}

\noindent\textbf{Step 2. Crossings between successive return times.}\enspace
Let $F_n^i$ be the event of at least one completed $i\to j$ crossing
during $(T_n,T_{n+1}]$.
When $X_t\in D_i$, such a crossing by $t+2L(t)$ requires hitting
$D_j$ within $2L(t)$. When $X_t\in D_j$, let
$v:=\inf\{w\ge t:X_w\in D_i\}$. If $v\le t+2L(t)$, the remaining time until
$t+2L(t)$ is at most $2L(v)$. At this first hit, the strong Markov
property, the upper bound in \eqref{eq:window} with duration $2L(v)$,
and \eqref{eq:window-rate-comparison} give
\[
 \Prob^R_{v,X_v}(\tau_{D_j}\le t+2L(t)-v)
 \le \Prob^R_{v,X_v}(\tau_{D_j}\le 2L(v))
 \le C L(v)r_i(v)\le C' L(t)r_i(t).
\]
When $X_t\in D_i$ the same window bound applies directly at $t$.
Accounting for $T_{n+1}>t+2L(t)$ by \eqref{eq:wait} gives
\begin{equation}\label{eq:cross-per-restart}
 \Prob^R\left(F_n^i\mid\cF_{T_n}\right)
 \le C L(T_n)r_i(T_n)+C_m T_n^{-m},
\end{equation}
with constants independent of the stopping time $T_n$.
If $I_i<\infty$,
\eqref{eq:randomsum} and the conditional Borel--Cantelli lemma imply
that only finitely many $F_n^i$ occur. Each interval contains only
finitely many crossings by the positive separation of the cores.

Conversely, let $G_n^i$ be the event that $X_{T_n}\in D_i$ and $D_j$
is hit by $S_n$. The lower bound in \eqref{eq:window} gives
\[
 \Prob^R\left(G_n^i\mid\cF_{T_n}\right)
 \ge c\,\one_{\{X_{T_n}\in D_i\}}L(T_n)r_i(T_n).
\]
On the event that $i$ is the last label, eventually $X_{T_n}\in D_i$, and only finitely many
$G_n^i$ occur. If $I_i=\infty$, the conditional probability sum on that
event diverges by \eqref{eq:randomsum}. The conditional Borel--Cantelli
lemma therefore rules out $i$ as the last label almost surely.
For either choice $F_n=F_n^i$ or $F_n=G_n^i$, the event $F_n$ is
$\cF_{T_{n+1}}$-measurable.
Write $p_n=\Prob^R(F_n\mid\cF_{T_n})$
and $A_n=\sum_{k=0}^n p_k$. The martingale with increments
$(\one_{F_n}-p_n)/(1+A_n)$ converges almost surely, since its summed
conditional variances are at most
\[
 \sum_{n=0}^\infty \frac{p_n}{(1+A_n)^2}\le\int_0^\infty\frac{\dd u}{(1+u)^2}.
\]
Summation by parts yields convergence of $\sum_{n\ge0}(\one_{F_n}-p_n)$
when $A_\infty<\infty$ and
$\sum_{k=0}^n(\one_{F_k}-p_k)=o(A_n)$ when $A_n\to\infty$.

\noindent\textbf{Step 3. Probability of a further crossing.}\enspace
Suppose $I_i<\infty$ and start at $T_0=t$ in $D_i$. By \eqref{eq:stops},
the intervals $[T_n,S_n)$ are disjoint on every path. The rate comparison
following \eqref{eq:rates} therefore gives
\begin{align*}
 \sum_{n=0}^\infty L(T_n)r_i(T_n)
 \le C\sum_{n=0}^\infty\int_{T_n}^{S_n}\varrho_i(v)\dd v
 \le C\int_t^\infty\varrho_i(v)\dd v,
\end{align*}
and
\begin{align*}
 \sum_{n=0}^\infty T_n^{-m}\le \sum_{n=0}^\infty(t+n)^{-m}\le C_m t^{1-m}.
\end{align*}
Starting from $x\in D_i$, a first hit of $D_j$ belongs to some $F_n^i$.
The union bound, the tower property and \eqref{eq:cross-per-restart} give
\begin{align*}
 \Prob^R_{t,x}\left(\tau_{D_j}<\infty\right)
 \le \Exp^R_{t,x}\!\left[\sum_{n=0}^\infty
                      \Prob^R\left(F_n^i\mid\cF_{T_n}\right)\right]
 \le C\int_t^\infty\varrho_i(v)\dd v+C_m t^{1-m},
\end{align*}
uniformly over $x\in D_i$. This proves \eqref{eq:retention}.

\noindent\textbf{Step 4. Classification of crossings and last labels.}\enspace
Let $N_{ij}(v)$ be the number of completed $i\to j$ crossings by time $v$,
$N_{ij}=\lim_{v\to\infty}N_{ij}(v)$, and $\mathcal H_i$ the event that $i$
is the last label. Successive labels alternate, so
$|N_{AB}(v)-N_{BA}(v)|\le1$ for each $v$. Since $D$ is visited at
arbitrarily large times almost surely, we have, up to a null set,
\[
 \{N_{AB}<\infty\}=\{N_{BA}<\infty\}=\mathcal H_A\cup\mathcal H_B .
\]
If $I_A=I_B=\infty$, Step~2
gives $\Prob^R(\mathcal H_A)=\Prob^R(\mathcal H_B)=0$, hence both counts
are infinite almost surely. If $I_i<\infty$, \eqref{eq:randomsum} and
\eqref{eq:cross-per-restart} give $\Prob^R(N_{ij}<\infty)=1$.
When also $I_j=\infty$, $\Prob^R(\mathcal H_j)=0$, so $\Prob^R(\mathcal H_i)=1$.

\noindent\textbf{Step 5. Positive probability for each last label.}\enspace
Suppose now $I_A,I_B<\infty$. For $i\ne j$ set
$\epsilon_i(t):=\sup_{y\in D_i}\Prob^R_{t,y}(\tau_{D_j}<\infty)$.
By \eqref{eq:retention} with $m=2$ we can fix $t$ so large that
$\max_{i\in\{A,B\}}\epsilon_i(t)<1/2$. We show that
$\Prob^R_{0,x}(X_t\in D_i^\circ)>0$ for every $x\in\overline\Omega$.
Let $s=t/2$. On $[0,s]$ change clock as in \eqref{eq:window-clock} with
frozen inverse temperature $1$. Let $u(v)=\int_0^v\beta(w)^{-1}\dd w$,
$u_s=u(s)$ and let $v(u)$ denote the inverse. In \eqref{eq:window-clock}
the transformed drift is $-\beta(v(u))\nabla U(y)$ and the frozen drift
is $-\nabla U(y)$. Their difference divided by the common noise
coefficient $\sqrt2$ is $\theta(u,y)=(1-\beta(v(u)))\nabla U(y)/\sqrt2$.
Along every reflected path $Y$,
\[
 \int_0^{u_s}|\theta(u,Y_u)|^2\dd u
 \le \frac{u_s}{2}\max_{0\le w\le s}|1-\beta(w)|^2
                   \max_{y\in\overline\Omega}|\nabla U(y)|^2<\infty .
\]
This deterministic bound implies Novikov's condition. Girsanov's theorem
therefore makes the transformed annealing law and the frozen reflected
law mutually absolutely continuous on $[0,u_s]$. By \eqref{eq:probsemi} and
Lemma~\ref{lem:reflected}, the frozen transition law at $u_s$ has a
density with respect to $\mu_1$. Thus for every $x\in\overline\Omega$,
\[
 \mu_1(\partial\Omega)=0
 \ \Longrightarrow\ \Prob_x^1(X_{u_s}\in\partial\Omega)=0
 \ \Longrightarrow\ \Prob^R_{0,x}(X_s\in\Omega)=1 .
\]

For any $0\le s<t$, let $G$ denote either the reflecting ball $\Omega$
or $\R^d$. From $y\in G$ to $z_i\in D_i^\circ$ take the segment
$\phi(w)=y+(w-s)(z_i-y)/(t-s)$. Choose
$0<r<\dist(z_i,(D_i^\circ)^c)$, also smaller than the distance from the
segment to $\partial\Omega$ in the reflected case. Define
\[
 \mathcal T:=\{(w,z):s\le w\le t,\ |z-\phi(w)|<r\},\qquad
 \sigma:=\inf\{w\in[s,t]:|X_w-\phi(w)|\ge r\},
\]
with $\inf\varnothing=\infty$. Up to $t\wedge\sigma$ the squared drift
difference in units of the noise coefficient has integral bounded by
\[
 \frac12(t-s)\max_{[s,t]}\beta\,
      \sup_{(w,z)\in\overline{\mathcal T}}\left|\dot\phi+\nabla U(z)\right|^2<\infty .
\]
Girsanov's theorem therefore makes the stopped annealing law and the
stopped law with constant drift $\dot\phi$ mutually absolutely continuous.
Under the latter the path up to exit has the law of $\phi(w)+B_{a(w)}$,
where $a(w)=\int_s^w2/\beta(v)\dd v$ and $B$ is standard Brownian motion.
The event $\sup_{u\le a(t)}|B_u|<r$ has positive probability. Indeed,
for one coordinate stopped on leaving $(-l,l)$, It\^o's formula for
$e^{\pi^2 u/(8l^2)}\cos(\pi B_u/(2l))$ gives survival probability at
least $e^{-\pi^2 a(t)/(8l^2)}$ up to $a(t)$. Take $l=r/\sqrt d$ and
use independence of the coordinates. There is no reflection inside the
tube. Writing $\Prob^G_{s,y}$ for the annealing law in $G$, we obtain
\begin{equation}\label{eq:interior-core-access}
 \Prob^G_{s,y}\left(X_t\in D_i^\circ\right)\ge\Prob^G_{s,y}(\sigma>t)>0 .
\end{equation}
Taking $G=\Omega$ and $s=t/2$, the Markov property at $s$ and at $t$ gives
\begin{align*}
 \Prob^R_{0,x}\left(X_t\in D_i^\circ\right)
 =\int_\Omega \Prob^R_{s,y}(X_t\in D_i^\circ)\,\Prob^R_{0,x}(X_s\in\mathrm dy)>0,
\end{align*}
and
\begin{align*}
 \Prob^R_{0,x}(\mathcal H_i)
 \ge\Exp^R_{0,x}\!\left[
   \one_{\{X_t\in D_i^\circ\}}\Prob^R_{t,X_t}(\tau_{D_j}=\infty)\right]
 \ge (1-\epsilon_i(t))\Prob^R_{0,x}(X_t\in D_i^\circ)>0 .
\end{align*}
This completes the proof.
\end{proof}

\subsection{From the reflected process to the Euclidean classification}\label{sub:euclideanproof}

\begin{proof}[\hypertarget{proof:general}{Proof} of Theorem~\ref{thm:general}]
Fix the deterministic start $x$ and an integer $R_1>|x|$ large enough
for Lemma~\ref{lem:count}. On the Brownian space of $X$, let $X^R$
be the diffusion driven by the same Brownian motion with normal
reflection at radius $R$, for each integer $R\ge R_1$. Define
\[
 \tau_R:=\inf\left\{v\ge0:|X_v|\ge R\right\},\qquad
 \tau_R^{\rm ref}:=\inf\left\{v\ge0:\left|X^R_v\right|\ge R\right\}.
\]
Up to $\tau_R\wedge\tau_R^{\rm ref}$ the reflecting local time is zero.
Local pathwise uniqueness for \eqref{eq:sde} and continuity therefore give
$\tau_R^{\rm ref}=\tau_R$ and $X^R_{v\wedge\tau_R}=X_{v\wedge\tau_R}$
for all $v\ge0$ almost surely. By Lemma~\ref{lem:confine},
\[
 \Prob\!\left(\bigcup_{R=R_1}^\infty\{\tau_R=\infty\}\right)
 =\Prob\!\left(\sup_{v\ge0}|X_v|<\infty\right)=1 .
\]

Let $\mathcal A$ be the path event consisting of arbitrarily late visits
to $D_A\cup D_B$ and the almost-sure conclusions of
Lemma~\ref{lem:count} for the two passage counts and the last label.
For each $R\ge R_1$ this lemma gives $\Prob(X^R\notin\mathcal A)=0$.
Since the two paths agree on $\{\tau_R=\infty\}$,
\[
 \Prob(X\notin\mathcal A)
 \le \Prob\!\left(\bigcap_{R=R_1}^\infty\{\tau_R<\infty\}\right)
    +\sum_{R=R_1}^\infty\Prob\left(X^R\notin\mathcal A\right)=0 .
\]

When both $I_i$ are finite, choose one large $R$ for which
\eqref{eq:lateescape} holds with $K=D_A\cup D_B$. For $i\ne j$, coupling
from $(t,x)$ at the same absolute time gives
\begin{align*}
 \sup_{x\in D_i}\Prob_{t,x}\left(\tau_{D_j}<\infty\right)
 \le \sup_{x\in D_i}\Prob^R_{t,x}\left(\tau_{D_j}<\infty\right)
 +\sup_{x\in D_i}\Prob_{t,x}\!\left(\sup_{v\ge t}|X_v|\ge R\right)
 \longrightarrow 0,
\end{align*}
by \eqref{eq:retention} and \eqref{eq:lateescape}. For $G=\R^d$ and $s=0$, the tube in \eqref{eq:interior-core-access}
is centered on $\phi(v)=x+v(z_i-x)/t$ and ends in $B(z_i,r)\subset D_i^\circ$.
Hence $\Prob_{0,x}(X_t\in D_i^\circ)>0$ for every deterministic start.
Choose $t$ large enough that the preceding uniform bound on a future
hit of $D_j$ from $D_i$ is below $1/2$. The Markov property at $t$
then gives probability at least $\Prob_{0,x}(X_t\in D_i^\circ)/2$
for last label $i$.
Finally, substituting $u=\log t$ in \eqref{eq:indices} gives
\[
 I_i=\int_{\log t_*}^\infty \frac{\dd u}{u^{p_i}(\log u)^{q_i}}.
\]
For $p_i\ne1$, comparison with $u^{-p_i\pm\delta}$ for
$0<\delta<|1-p_i|$ gives divergence exactly when $p_i<1$.
When $p_i=1$, a second substitution $v=\log u$ gives
\[
 I_i=\int_{\log\log t_*}^\infty v^{-q_i}\dd v.
\]
These test functions give
\eqref{eq:divset}, including $q_i=1$.
\end{proof}

\begin{proof}[\hypertarget{proof:modelclass}{Proof} of Corollary~\ref{cor:modelclass}]
Proposition~\ref{prop:geometry} verifies all hypotheses of
Theorem~\ref{thm:general}. Substitution of \eqref{eq:modelmass} into
\eqref{eq:indices} gives
\begin{equation}\label{eq:modelindices}
 \begin{aligned}
  (p_A,q_A)&=\left(\gamma+\frac{d-1}{2},\,\eta+\one_{\{d=2,\,\nu=1\}}\right),\\
  (p_B,q_B)&=(\gamma,\eta).
 \end{aligned}
\end{equation}
By \eqref{eq:divset}, condition \textup{(i)} is equivalent to $I_A=\infty$
and condition \textup{(ii)} to $I_B<\infty$. Since $p_A>p_B$, divergence
of $I_A$ implies divergence of $I_B$, and convergence of $I_B$ implies
convergence of $I_A$. Thus the remaining case has $I_A<\infty$ and
$I_B=\infty$, giving last label $A$ almost surely.

Under condition \textup{(iii)}, the last label is $A$ almost surely,
so $\one_{D_B}(X_t)\to0$ almost surely.
The coercivity of $U_\nu$ and its zero set give
\[
 u_0=\inf_{x\in E_B^*\setminus D_B} U_\nu(x)>0.
\]
Consequently,
\[
 w_t\le\Prob(X_t\in D_B)+\Prob\left(U_\nu(X_t)>u_0/2\right)\to0
\]
by dominated convergence theorem and Theorem~\ref{thm:objective}.
Equation \eqref{eq:weightedmean} with $\lambda_A=1/2$ from
\eqref{eq:modelmass} gives the asymptotic mean in \textup{(iii)}.
\end{proof}

\subsection{Critical concentration at the degenerate point}\label{sub:planarproof}
For the potential $U_1$ in the plane we first bound the time-$t$
probability of the isolated well. We then use equilibration within the
circle well to determine the contribution from its regular arcs.

\begin{proof}[\hypertarget{proof:planar-selection}{Proof} of Theorem~\ref{thm:planar-selection}]
We divide the proof into several steps.

\noindent\textbf{Step 1. Passage rates and probability outside the cores.}\enspace
Use the fixed disjoint cores in Section~\ref{sub:example}, with radius
small enough that $D_i\subset (E_i^*)^\circ$. Let $D=D_A\cup D_B$ and
write
\begin{equation}\label{eq:planar-rates}
 g(s)=\frac{1}{\sqrt{\log s}\,\log\log s},\qquad
 r_A(s)\asymp \frac{g(s)}{s},\qquad r_B(s)\asymp \frac{1}{s}.
\end{equation}
Indeed \eqref{eq:rates}, \eqref{eq:captail} and \eqref{eq:modelmass}
give these comparisons at $\beta(s)=(\log s)/h$, since
$(\lambda_A,m_A)=(1/2,2)$ and $(\lambda_B,m_B)=(1,1)$.
By coercivity and $U_1^{-1}(0)\subset D^\circ$ there is $u_0>0$
with $U_1>u_0$ off $D$. Theorem~\ref{thm:objective} then gives,
for any fixed $0<\xi<u_0/h$,
\begin{equation}\label{eq:planar-offcore}
 \Prob(X_s\notin D)\le \Prob(U_1(X_s)>u_0)=\mathcal O\left(s^{-\xi}\right).
\end{equation}

\noindent\textbf{Step 2. Crossing probabilities on a dyadic interval.}
Fix a reflecting ball large enough for \eqref{eq:lateescape} with
$K=D$ and $m=2$. For $s\le v\le w\le2s$ start the reflected process
from $x\in D_i$ at time $T_0=v$, and use \eqref{eq:stops}.
If $D_j$ is reached by $w$, some $F_n^i$ occurs with $T_n\le w$.
Since $T_n\ge v+nL(s)$, at most $1+(w-v)/L(s)$ restart times can
contribute. Moreover \eqref{eq:planar-rates} gives $r_i(u)\asymp r_i(s)$
on $[s,2s]$, since $g(2s)/g(s)\to1$. By conditioning at $T_n$ and
using \eqref{eq:cross-per-restart},
\begin{align}
 \Prob^R_{v,x}(\tau_{D_j}\le w-v)
 &\le \Exp^R_{v,x}\!\left[\sum_{n=0}^{\infty}\one_{\{T_n\le w\}}
            \Prob^R\left(F_n^i\mid\cF_{T_n}\right)\right]\nonumber\\
 &\le C\left(1+\frac{w-v}{L(s)}\right)
       \left(L(s)r_i(s)+s^{-2}\right).\label{eq:planar-restart-upper}
\end{align}
In particular, $r_A(s)\asymp g(s)/s$, so taking $w=2s$ gives
\begin{equation}\label{eq:planar-outward}
 \sup_{\substack{s\le v\le2s\\x\in D_A}}
 \Prob^R_{v,x}(\tau_{D_B}\le 2s-v)\le C g(s).
\end{equation}

For a lower bound on reaching either target $D_j$, take a full block
$[u,u+\ell_s]\subset[s,2s]$ of length $\ell_s=3L(2s)$. Let
$V=u+\tau_D$ be the absolute time of the first hit of $D$ after the
block starts. By \eqref{eq:quick},
\[
\Prob^R_{u,x}\left(V\le u+L(u)/2\right)\ge1-Cs^{-2},
\]
uniformly in $x$.
On this event, 
\[
V+L(V)\le u+\frac32 L(2s)<u+\ell_s.
\]
If $X_V\in D_j$ the target has been hit. If $X_V\in D_i$, the strong
Markov property and \eqref{eq:window} give probability at least
$cL(V)r_i(V)\ge c' L(s)r_i(s)$ of reaching $D_j$ in the next $L(V)$
units of time. Thus for $i\ne j$ and all large $s$,
\begin{equation}\label{eq:planar-block-hit}
 \inf_{x\in\overline\Omega}\Prob^R_{u,x}(\tau_{D_j}\le\ell_s)
 \ge \left(1-Cs^{-2}\right)\min\left\{1,c'L(s)r_i(s)\right\}
 \ge c''L(s)r_i(s) .
\end{equation}
For target $D_A$, let $k_s=\lfloor s/\ell_s\rfloor$. Conditioning
successively at the starts of the $k_s$ full blocks and applying
\eqref{eq:planar-block-hit} with $r_B(s)\asymp1/s$ gives
\begin{equation}\label{eq:planar-inward}
 \sup_{x\in\overline\Omega}\Prob^R_{s,x}(\tau_{D_A}>s)
 \le (1-cL(s)/s)^{k_s}\le e^{-c k_s L(s)/s}\le\rho_0<1 .
\end{equation}
Here $\rho_0$ can be fixed independently of $s$ because
$k_sL(s)/s\to 1/(3\cdot2^{3/5})$.

\noindent\textbf{Step 3. Upper bound on occupation of the point well.}
When the Euclidean and reflected paths start from $x\in D$ at $v$ and
use the same Brownian motion, they coincide until the first boundary
hit. For any path event $F$ up to $w$ with $s\le v\le w\le2s$,
\begin{equation}\label{eq:planar-coupling}
 \left|\Prob_{v,x}(F)-\Prob^R_{v,x}(F)\right|
 \le\Prob_{v,x}\!\left(\sup_{a\ge v}|X_a|\ge R\right)
 \le C s^{-2}
\end{equation}
by \eqref{eq:lateescape}. Since $s^{-2}=o(g(s))$,
\eqref{eq:planar-outward} and \eqref{eq:planar-inward} give
\[
 \sup_{\substack{s\le v\le2s\\y\in D_A}}\Prob_{v,y}\left(\tau_{D_B}\le2s-v\right)
 \le Cg(s),\qquad
 \sup_{x\in D_B}\Prob_{s,x}\left(\tau_{D_A}>s\right)\le\rho,
\]
for any fixed $\rho\in(\rho_0,1)$ and all sufficiently large $s$.
For $x\in D_B$, let $V=s+\tau_{D_A}$. A path in $D_B$ at $2s$ that
has hit $D_A$ must hit $D_B$ again after $V$. Hence
\[
 \Prob_{s,x}(X_{2s}\in D_B)
 \le \Prob_{s,x}(V>2s)
   +\Exp_{s,x}\!\left[\one_{\{V\le2s\}}
              \Prob_{V,X_V}\left(\tau_{D_B}\le2s-V\right)\right]\le\rho+Cg(s).
\]
For $x\in D_A$ the corresponding bound is $Cg(s)$. Set
$p(s)=\Prob(X_s\in D_B)$. Conditioning on the position at $s$ and
using \eqref{eq:planar-offcore} on the remaining set $D^c$ gives
\[
 p(2s)\le(\rho+Cg(s))p(s)+Cg(s)\Prob(X_s\in D_A)
               +\Prob(X_s\notin D)\le\rho p(s)+C'g(s).
\]
Fix $\rho<\rho'<1$ and choose $s_0$ so that $\rho g(s)/g(2s)\le\rho'$
for $s\ge s_0$. With $q(s)=p(s)/g(s)$ the recursion reads
$q(2s)\le\rho'q(s)+C''$. For $t=2^k v$ with $s_0\le v<2s_0$,
\[
 q(t)\le(\rho')^k q(v)+C''\sum_{j=0}^{k-1}(\rho')^j
 \le\frac{1}{\inf_{s_0\le a\le2s_0}g(a)}+\frac{C''}{1-\rho'} .
\]
Thus $p(t)=\mathcal O(g(t))$. Since $E_B^*\setminus D_B\subset D^c$,
\eqref{eq:planar-offcore} gives the same upper bound on
$\Prob(X_t\in E_B^*)$.

\noindent\textbf{Step 4. Lower bound on occupation of the point well.}
Let $0<\theta<1/2$ and $t=(1+\theta)s$. For $s\le v\le t$, apply
\eqref{eq:planar-restart-upper} with $i=B$, $w=t$, and then
\eqref{eq:planar-coupling}. Since $r_B(s)\asymp1/s$,
\[
 \sup_{\substack{s\le v\le t\\x\in D_B}}
 \Prob_{v,x}(\tau_{D_A}\le t-v)
 \le C(1+\theta s/L(s))\left(L(s)/s+s^{-2}\right)+Cs^{-2}
 \le C'(\theta+L(s)/s).
\]
The constants are uniform for $\theta\in(0,1/2)$ since the original
bounds hold on $[s,2s]$. Fix $\theta$ with $C'\theta<1/4$. Then, for
large $s$, the probability of returning to $D_A$ before $t$ from
any such $(v,x)$ is at most $1/2$.

For the incoming passage, take $k=\lfloor\theta s/\ell_s\rfloor$ full
blocks on $[s,t]$. By \eqref{eq:planar-block-hit} with $i=A$, each block
hits $D_B$ with probability at least $a_s=cL(s)g(s)/s$, conditionally
on its starting state. Iterating over the block endpoints gives
\[
 \inf_{x\in\overline\Omega}\Prob^R_{s,x}(\tau_{D_B}\le t-s)
 \ge 1-(1-a_s)^k\ge1-e^{-ka_s}.
\]
Since $\ell_s=3\cdot2^{3/5}L(s)$ and $s/L(s)\to\infty$,
$ka_s/g(s)\to c\theta/(3\cdot2^{3/5})>0$. In particular $ka_s\to0$,
and $1-e^{-ka_s}\ge ka_s/2$ for all large $s$.
Passing back to the Euclidean process requires subtracting the probability
that the coupled paths reach the reflecting boundary. Specifically,
\eqref{eq:planar-coupling} gives
\[
 \inf_{x\in D}\Prob_{s,x}\left(\tau_{D_B}\le t-s\right)
 \ge \inf_{x\in D}\Prob^R_{s,x}\left(\tau_{D_B}\le t-s\right)-Cs^{-2}
 \ge c_\theta g(s),
\]
since $s^{-2}=o(g(s))$. For the process from its original initial point,
let $V=\inf\{v\ge s:X_v\in D_B\}$. On $\{V\le t\}$ the probability,
given $\cF_V$, of avoiding $D_A$ from $V$ to $t$ is at least $1/2$.
If the path also ends in $D$, then $X_t\in D_B$. The strong Markov
property at $V$ and conditioning at $s$ therefore give
\begin{align*}
 \Prob(X_t\in D_B)
 &\ge \frac12\Prob(X_s\in D,\ V\le t)-\Prob(X_t\notin D)\\
 &\ge \frac12\Prob(X_s\in D)c_\theta g(s)-C t^{-\xi}
 \ge c'_\theta g(t).
\end{align*}
Here \eqref{eq:planar-offcore} gives $\Prob(X_s\in D)\to1$, and
$g((1+\theta)s)/g(s)\to1$. Since $D_B\subset E_B^*$, this proves
the lower bound in \eqref{eq:planar-point-well}.

\noindent\textbf{Step 5. Mass on the regular arcs and concentration at $e$.}\enspace
Fix $0<\varepsilon<\min(r_1-1,1)/2$ and let
$F_\varepsilon:=E_A^*\cap\{x:|x-e|>\varepsilon\}$.
For $b>0$ define
\[
 a_\varepsilon(b):=
 \frac{\int_{F_\varepsilon}e^{-bU_1(x)}\dd x}
      {\int_{E_A^*}e^{-bU_1(x)}\dd x}.
\]
The numerator has order $b^{-1/2}$ by \eqref{eq:regular-arc-mass}, and
the denominator has order $b^{-1/2}\log b$ by Proposition~\ref{prop:geometry}. Hence
\begin{equation}\label{eq:arc-fraction}
 a_\varepsilon(b)\asymp_\varepsilon(\log b)^{-1}.
\end{equation}

Let $f_b:=\one_{F_\varepsilon}-a_\varepsilon(b)\one_{E_A^*}$.
On every ball containing $\overline{E_A^*}$ and $D_B$, the integral
of $f_b$ against $\mu_b$ on each $E_i$ is zero, and $|f_b|\le1$.
Take $0<q<2/3$ in Lemma~\ref{lem:transfer} and $0<\sigma<qh$ in
Proposition~\ref{prop:terminal}. Fix a ball large enough for both
results. With $b=\beta(t)$ and $v_t\sim t^q$, we have
$v_t\ge e^{\sigma b}/2$ eventually. By
\eqref{eq:centeredfrozen},
$\|P_{v_t}^b f_b\|_\infty\le C e^{-cb}|\Omega|^{1/2}$.
Apply \eqref{eq:transfer} with $m=1$ to $1+f_b$. Using
$\epsilon_t=\mathcal O(t^{-\kappa})$ from Lemma~\ref{lem:transfer}
and $b=(\log t)/h$ gives, for some $\kappa'>0$,
\[
 \left|\Prob\left(X_t\in F_\varepsilon\right)
       -a_\varepsilon(b)\Prob\left(X_t\in E_A^*\right)\right|
 \le C\left(e^{-cb}+\epsilon_t+t^{-1}\right)=\mathcal O\left(t^{-\kappa'}\right).
\]
Now $E_B^*\subset\{|x-e|>\varepsilon\}$, and
\eqref{eq:planar-point-well} gives
$\Prob(X_t\in E_B^*)\asymp g(t)=o(1/\log b)$.
Adding this probability to $\Prob(X_t\in F_\varepsilon)$ and applying
\eqref{eq:arc-fraction} proves \eqref{eq:planar-selection}.
Finally $\gamma=\eta=0$ and $q_2=1/2$ in
Corollary~\ref{cor:modelclass}(i), which gives infinitely many complete
crossings almost surely.
\end{proof}

\section{Numerical Experiments}\label{sec:numerics}

\subsection{Sphere and point wells in Euclidean space}\label{sub:numerics-sphere}

\begin{figure}[!htb]
 \centering
 \includegraphics[width=\linewidth]{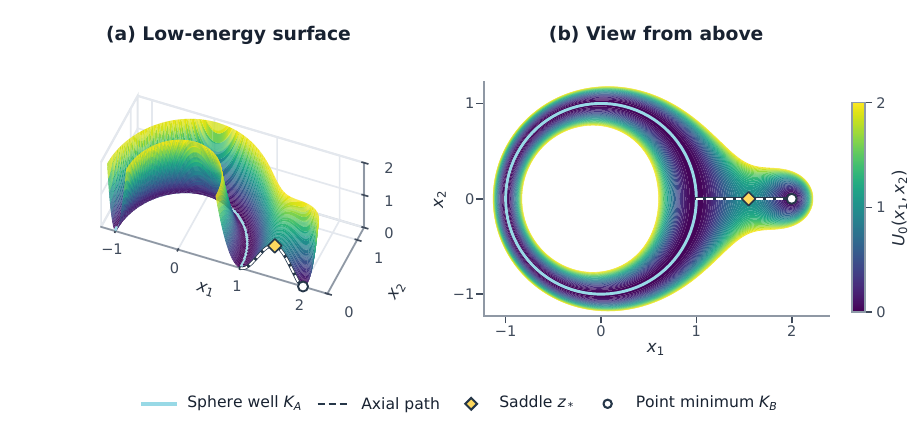}
 \caption{The landscape $U_0$ on the plane $(x_1,x_2,0,\ldots,0)$.
 Both panels show $U_0\le2$. Panel (a) shows the energy surface for
 $x_2\ge0$, exposing the axial path along $x_2=0$. Panel (b) shows the
 full circular trace of the sphere well $K_A$. The dashed path joins
 $e$ to the point minimum $K_B=\{2e\}$ through the saddle $z_*=r_0e$
 of height $1$.}
 \label{fig:sphere-landscape}
\end{figure}

\paragraph{Simulation setup.}
We simulate the sphere--point landscape $U_0$ from \eqref{eq:model} in
dimensions $d=3$ and $d=4$, with barrier height $h=1$.
Figure~\ref{fig:sphere-landscape} shows the axial section common to both
dimensions. We compare the split-step backward Euler update \eqref{eq:algorithm}
and the explicit Euler--Maruyama update \eqref{eq:explicit-experiment}.
Both use $U=U_0$, $\beta(s_k)=\log s_k$, and
\[
 s_0=4,\qquad \Delta_k=\Delta_0(4/s_k)^{1/8},
 \qquad s_{k+1}=s_k+\Delta_k,\qquad \Delta_0\in\{0.004,0.002,0.001\}.
\]
For the split-step backward Euler scheme, we solve the implicit drift equation by damped
Newton iteration in the span of $e$ and the current state, which contains
the unique implicit point by rotational symmetry. For each dimension and
initial step size we use $4096$ independent pairs of trajectories. The two
methods in each pair use the same initial state, drawn uniformly from
$\{e,2e\}$, and the same Gaussian vectors $\xi_{k+1}$. For each of $13$ prescribed output
times $T$ from $8$ to $512$, let $s(T):=\min\{s_k:s_k\ge T\}$.
At $t=s(T)$ we record the sample mean loss $\widehat m(t)$ and the proportion
$\widehat w(t)$ of trajectories whose current iterate has norm at least
$r_0$. We record a change of label at a grid point on first
entering the opposite core, using the observational radius $\rho=0.1$.
Corollary~\ref{cor:modelclass} concerns the continuous path and sufficiently
small cores with $\sup_{x\in D_i}U_0(x)<h/100$.

\begin{figure}[!htb]
 \centering
 \includegraphics[width=\linewidth]{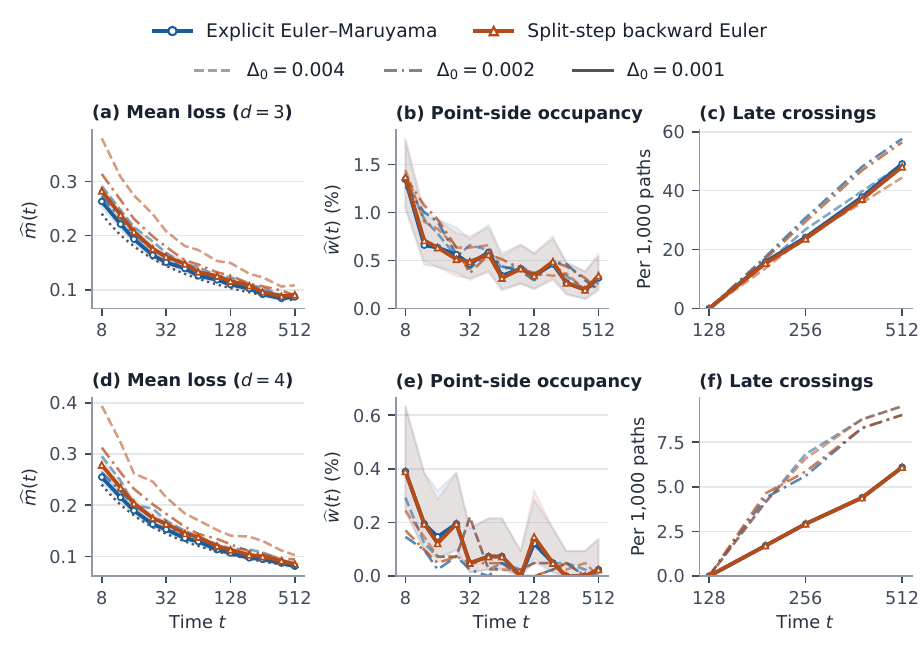}
 \caption{Explicit Euler--Maruyama and split-step backward Euler schemes on
 the same grids in the sphere--point landscape. The top row is $d=3$
 and the bottom row is $d=4$. The dotted curves in the first column are
 $1/(2\log t)$. The middle column uses the threshold $r_0$ for the norm
 of the current iterate.
 Shading gives approximate pointwise $95\%$ confidence intervals at
 $\Delta_0=0.001$, using the normal approximation for mean loss and
 Wilson intervals for occupancy. The last column counts complete
 $A\to B$ crossings in $(s(128),t]$ per $1000$ simulated trajectories.}
 \label{fig:annealing-summary}
\end{figure}

\paragraph{Mean loss.}
Panels (a) and (d) of Figure~\ref{fig:annealing-summary} show similar
decay for the two methods in both dimensions.
For $\Delta_0=0.001$, least-squares fits of $\log\widehat m(t)$ against
$\log\log t$ across the output times give slopes of $-1.04$ for explicit
Euler--Maruyama and $-1.07$ for split-step backward Euler schemes in both
dimensions. The slopes are close to $-1$, the slope corresponding to the
$1/\log t$ rate for split-step backward Euler scheme in Theorem~\ref{thm:discrete}.
At $t=s(512)$, the scaled means $(\log t)\widehat m(t)$ in $d=3,4$ are
$0.540$ and $0.503$ for explicit Euler--Maruyama scheme, and $0.565$ and $0.529$
for split-step backward Euler scheme. Evaluating the leading term in
\eqref{eq:weightedmean} for the split-step backward Euler iterates at the observed
occupancy gives the reference
\[
 \frac12(1-\widehat w(t))+\frac d2\widehat w(t),
\]
which evaluates to $0.503$ and $0.500$, respectively. The explicit scheme
produces a lower terminal sample mean in both dimensions on all three
tested grids.

\paragraph{Well occupancy and crossings.}
The terminal proportion of trajectories on the point side is lower in $d=4$
(Figure~\ref{fig:annealing-summary}, panels (b) and (e)). To measure passages, we count an
$A\to B$ crossing when a trajectory enters $D_B$ with most recent core
label $A$. In $(s(128),s(512)]$, on the grid with $\Delta_0=0.001$,
the explicit Euler-Maruyama and split-step backward Euler schemes give $201$ and $197$ such crossings
in $d=3$, respectively, and $25$ each in $d=4$. The difference between
the dimensions persists for both methods on all three grids
(Figure~\ref{fig:annealing-summary}, panels (c) and (f)). These counts quantify a finite-time
difference in passage frequency. A dimension-dependent rate prefactor
could also produce a difference in the counts. The long-time distinction
in Corollary~\ref{cor:modelclass} follows from the time integral of
\[
 \frac{C_{\beta(t)}}{M_A(\beta(t))}\asymp
 \begin{cases}
  \dfrac{1}{t\log t}, & d=3,\\[4pt]
  \dfrac{1}{t(\log t)^{3/2}}, & d=4.
 \end{cases}
\]
It diverges in $d=3$ and converges in $d=4$.

\subsection{Intersecting wells on the torus}\label{sub:numerics-torus}

\paragraph{Landscapes.}
It is asked in \cite{MAISO74} (see Problem MAIS-O74 therein) how a singular well changes the Eyring--Kramers
prefactor for passage through a Morse saddle.
Motivated by its product-type example, we define two potentials on
$\mathbb T^2=(\R/2\pi\mathbb Z)^2$ by
\begin{equation}\label{eq:torus-landscapes}
  V_k(x,y)=\frac{(1-\cos x)(1-\cos y)^k}{H_k}
            \left[1-\sin x+c_k(1+\cos y)\right],
\end{equation}
where $H_k=2^k(1-\cos(\pi/4))^2$ with $k\in\{1,2\}$, $c_1=3$, and $c_2=9$. The zero set consists of the
two intersecting circles $K_A=\{x=0\}\cup\{y=0\}$ and the isolated point
$K_B=\{(\pi/2,\pi)\}$. Near the intersection, $V_k\asymp x^2y^{2k}$.
In a fixed small square about the origin, the area with $V_k\le v$ is
comparable, up to fixed rescalings of the square and of $v$, to
\[
 \int_0^1 \min\left\{1,\sqrt v\,y^{-k}\right\}\dd y
 \asymp
 \begin{cases}
   v^{1/2}\log(1/v), & k=1,\\
   v^{1/4}, & k=2 .
 \end{cases}
\]
This follows by splitting the integral at $y=v^{1/(2k)}$.
Away from the intersection, the two branches contribute areas of orders
$v^{1/2}$ and $v^{1/(2k)}$, respectively. Integrating the sublevel areas
against $b e^{-bv}\dd v$ on $(0,\infty)$ gives the Gibbs mass exponents
$(\lambda_A,m_A)=(1/2,2)$ for $k=1$ and $(1/4,1)$ for $k=2$.
At the point well the bracket in \eqref{eq:torus-landscapes} is
$\frac12[(x-\pi/2)^2+c_k(y-\pi)^2]+\mathcal O(|(x-\pi/2,y-\pi)|^4)$.
The other factors are positive there, giving $(\lambda_B,m_B)=(1,1)$.

\begin{figure}[!htb]
 \centering
 \includegraphics[width=\linewidth]{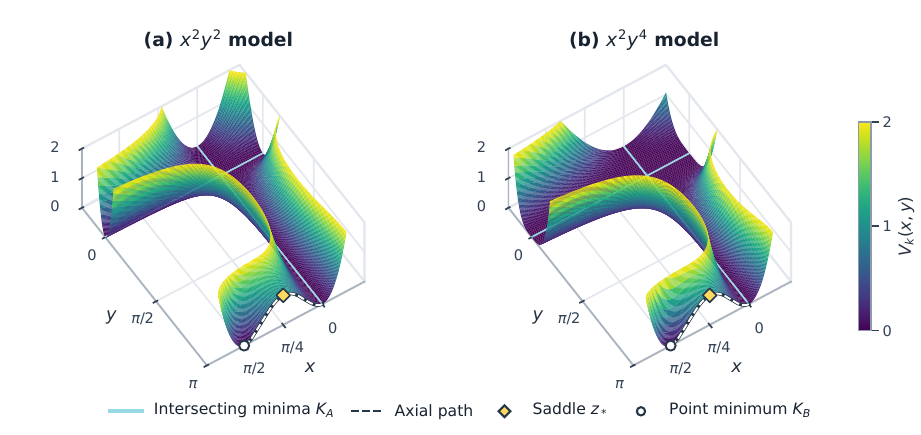}
 \caption{Low-energy portions $V_k\le 2$ of the torus landscapes in
 \eqref{eq:torus-landscapes}. Both panels use the same height and color
 scales. The light blue curves mark the intersecting minima $K_A$.
 The window ends at $y=\pi$ to expose the dashed axial path, which
 passes through the saddle $z_*$ of height $1$ and reaches the point
 minimum $K_B$.}
 \label{fig:o74-landscapes}
\end{figure}

With coordinates taken modulo $2\pi$, define
\[
 E_B^*:=[\pi/4,5\pi/4]\times[\pi/2,3\pi/2],\qquad
 E_A^*:=\mathbb T^2\setminus E_B^*.
\]
On either vertical side let $a=1-\sin x>0$ and $z=1+\cos y\in[0,1]$.
The $y$-dependent factor $(2-z)^k(a+c_k z)$ is log-concave in $z$
and takes endpoint values $2^ka$ and $a+c_k\ge2^ka$. Thus
$V_k(x,y)\ge V_k(x,\pi)$. On the horizontal sides,
$V_k\ge c_k(1-\cos(\pi/4))/H_k>1$. Along $y=\pi$ we have
$(1-\cos x)(1-\sin x)=(\sin x+\cos x-1)^2/2$, which is maximal
on $[0,\pi/2]$ at $x=\pi/4$. The value on the other vertical side
at $(5\pi/4,\pi)$ is larger. Consequently,
\[
 \min_{\partial E_B^*}V_k=\max_{0\le x\le\pi/2}V_k(x,\pi)=V_k(z_*)=1,
 \qquad z_*=(\pi/4,\pi).
\]
At $z_*$ the axial maximum is nondegenerate. The transverse curvature
is positive since the derivative of $(2-z)^k(a+c_k z)$ at $z=0$ is
$2^{k-1}(2c_k-ka)>0$ and $1+\cos y$ has a quadratic minimum at $\pi$.
The mixed derivative vanishes by symmetry about $y=\pi$. Every path
from $K_A$ to $K_B$ meets $\partial E_B^*$, so the axial path
through this saddle attains the communication height $h=1$
(Figure~\ref{fig:o74-landscapes}).

\paragraph{Annealing and mean loss.}
We compare the updates \eqref{eq:algorithm} and \eqref{eq:explicit-experiment}
on the same grids as in Section~\ref{sub:numerics-sphere}, with the
periodic lift of $V_k$ in place of $U_0$. For the split-step backward Euler scheme we
solve the implicit drift equation by damped Newton iteration on $\R^2$.
On a $256\times256$ grid, the Hessian eigenvalues are
bounded below by $-73$ for $k=1$ and by $-187$ for $k=2$. For a unit vector
$v$, the gradient of $v^\top\nabla^2 V_k\,v$ vanishes at its minimum.
Taylor's formula between the minimum and its nearest grid point
bounds the possible decrease from the grid minimum by
\[
 \frac{4\cdot 2^k(1+c_k)}{H_k}
 \left(4+(k+1)^2\right)^2\left(\frac{\pi}{256}\right)^2 .
\]
Here the first factor bounds the sum of absolute Fourier coefficients of
$V_k$ in \eqref{eq:torus-landscapes}, and $4+(k+1)^2$ bounds the squared
frequency. This gives $\nabla^2V_k\succeq-200I_2$ and hence strict
convexity of the implicit minimization for $\Delta_0\le0.004$.
If $y$ is replaced by $y+2\pi j$ for $j\in\mathbb Z^2$,
the unique implicit point is translated by $2\pi j$ because $\nabla V_k$
is periodic. The explicit drift update has the same translation
property. In both updates we add the Gaussian increment and then reduce
both coordinates modulo $2\pi$. For each $k$ and initial step $\Delta_0$,
we simulate $3072$ independent pairs of trajectories with common Gaussian
increments and a common initial point, chosen uniformly from
$\{(0,0),(\pi/2,\pi)\}$. We use the output times of
Section~\ref{sub:numerics-sphere}.
Here $\widehat m(t)$ denotes the sample mean of $V_k$ and $\widehat w(t)$
the fraction of trajectories in $E_B^*$.

\begin{figure}[!htb]
 \centering
 \includegraphics[width=\linewidth]{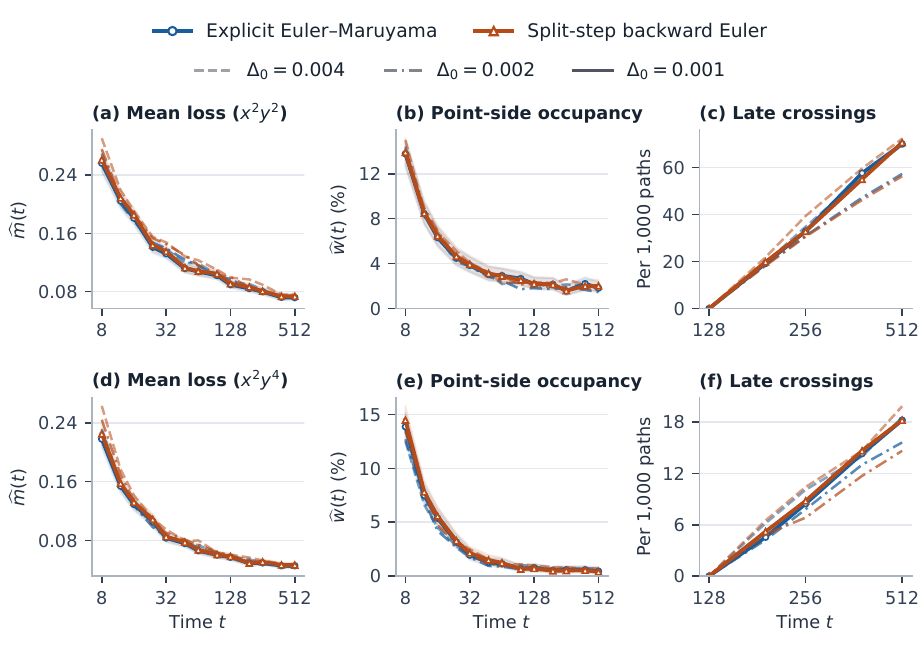}
 \caption{Explicit Euler--Maruyama and split-step backward Euler schemes on the
 same grids for the two torus landscapes in \eqref{eq:torus-landscapes}.
 The top row is $k=1$ and the bottom row is $k=2$. Shading gives approximate
 pointwise $95\%$ confidence intervals at $\Delta_0=0.001$, using the
 normal approximation for mean loss and Wilson intervals for occupancy.
 The last column counts complete $A\to B$ crossings in $(s(128),t]$
 per $1000$ simulated trajectories.}
 \label{fig:o74-annealing}
\end{figure}

For $\Delta_0=0.001$, least-squares fits of $\log\widehat m(t)$ against
$\log\log t$ at the checkpoints from $64$ to $512$ give slopes $-1.07$
and $-0.98$ for the explicit Euler-Maruyama scheme and $-1.05$ and $-0.95$ for the
split-step backward Euler scheme, in order of $k=1,2$ (Figure~\ref{fig:o74-annealing},
panels (a) and (d)). The slope $-1$ associated with the $1/\log t$ rate
in the Euclidean Theorem~\ref{thm:discrete} serves as a reference for
these finite-time torus results.

To compare the scaled means at the observed temperatures, let
\begin{equation}\label{eq:torus-gibbs-reference}
 \begin{aligned}
  g_{i,k}(b)&:=\frac{b\int_{E_i^*}V_k(z)e^{-bV_k(z)}\dd z}
                    {\int_{E_i^*}e^{-bV_k(z)}\dd z},\\
  g_k(t)&:=(1-\widehat w(t))g_{A,k}(\beta(t))+\widehat w(t)g_{B,k}(\beta(t)).
 \end{aligned}
\end{equation}
We evaluate the integrals in \eqref{eq:torus-gibbs-reference} on a
$768\times768$ periodic grid. At $t=s(512)$, for $\Delta_0=0.001$, the
explicit sample means are $0.0718$ and $0.0455$ and the split-step
backward Euler sample means are $0.0736$ and $0.0465$ for $k=1,2$, respectively.
The scaled means are $0.448$ and $0.284$ for the explicit scheme and
$0.459$ and $0.290$ for the split-step backward Euler scheme. The corresponding
occupancy-weighted Gibbs references are $0.443$ and $0.275$ for the
explicit scheme and $0.444$ and $0.274$ for the split-step backward Euler scheme.
For both methods, the $x^2y^4$ model has a lower terminal sample mean
on all three grids.

At $t=s(512)$, the point-side fractions for $\Delta_0=0.001$ are
$1.82\%$ and $0.46\%$ for the explicit scheme and $2.02\%$ and $0.39\%$
for the split-step backward Euler scheme (Figure~\ref{fig:o74-annealing}, panels (b)
and (e)). Using torus distance to define the cores of radius $1/8$, we
record $215$ and $56$ complete $A\to B$ crossings in $(s(128),s(512)]$
for the explicit scheme and $217$ and $56$ for the split-step backward Euler scheme
(Figure~\ref{fig:o74-annealing}, panels (c) and (f)).

\section{Conclusion}\label{sec:conclusion}

Under sufficiently slow logarithmic cooling, the probability of finding
the Langevin diffusion near each of finitely many separated components
of global minimizers is asymptotic to that component's share of the
Gibbs mass. This gives the decay rate for each less favored component.
The limiting mass goes to the components with the smallest
local learning coefficient and, among those, the largest multiplicity.
Components tied in both share the limiting mass in proportion to the
leading coefficients of their local Gibbs masses. The same asymptotic
occupation probabilities hold for the split-step backward Euler scheme
under its curvature and step-size conditions.

For both processes the mean loss is of the same order as the temperature,
and the positive moments of the loss decay at the corresponding powers
of the temperature. When the local Gibbs masses have asymptotic
equivalents, the leading coefficient of the mean loss is the average
of the local learning coefficients weighted by the well occupation
probabilities. We also bound the probability of exceeding a fixed loss
level. The bound gives the exact decay exponent when that level can be
reached from every well at a cost arbitrarily close to its height.

For two wells at critical cooling, a directional integral test classifies
the crossings. If both escape integrals diverge, crossings continue
almost surely. If just one is finite, its departure well is almost
surely the last one visited. If both are finite, crossings cease almost
surely and either well has positive probability of being last.

In the sphere--point model, take the temperature to be the barrier height
divided by the logarithm of time. In dimensions two and three, almost
every path visits both wells at arbitrarily late times. In dimensions
four and higher, almost every path eventually stops visiting the point
well and keeps returning to the sphere.
In the planar example with a degenerate point on the circle, the diffusion
converges in probability to that point even though almost every path keeps
returning to the isolated well. The degeneracy also changes which
logarithmic corrections to the cooling schedule allow repeated crossings.

On the polynomial sphere--point landscape, the explicit Euler--Maruyama
scheme can escape to infinity with positive probability. Over the
simulated time intervals, the explicit Euler--Maruyama and split-step backward Euler schemes showed
similar mean-loss decay, and both recorded fewer late crossings from
the sphere to the point in dimension four than in dimension three.
On the torus, both schemes gave a lower terminal mean loss and fewer
late crossings to the isolated well when the loss vanished to higher
order along one of the intersecting branches.

\bibliographystyle{alpha}
\bibliography{bibtex}
\end{document}